\documentclass[a4paper,reqno,11pt]{amsart}
\usepackage{mathrsfs}
\usepackage[all]{xy}
\usepackage{txfonts}
\usepackage{amsfonts}
\usepackage{amssymb}
\usepackage{amsfonts,amsmath,amsthm,amssymb,stmaryrd}
\usepackage{hyperref}
\usepackage[numbers,sort&compress]{natbib}

\usepackage{xcolor}
\newtheorem{Theorem}{Theorem}[section]
\newtheorem{Lemma}{Lemma}[section]
\newtheorem{Proposition}{Proposition}[section]
\newtheorem{Remark}{Remark}[section]

\numberwithin{equation}{section}
\usepackage[left=1 in, right=1 in,top=1 in, bottom=1 in]{geometry}

\def\XXint#1#2#3{{\setbox0=\hbox{$#1{#2#3}{\int}$ }
\vcenter{\hbox{$#2#3$ }}\kern-.6\wd0}}

\def\r3{\mathbb{R}^3}

\usepackage{hyperref}
\hypersetup{
    bookmarksnumbered=true,
    colorlinks=false,
    pdfborder={0 0 1},
    linkcolor=blue,
    citecolor=green,
    urlcolor=magenta,
}
\usepackage{bookmark}

\makeatletter
\@namedef{subjclassname@2020}{\textup{2020} Mathematics Subject Classification}
\makeatother

\allowdisplaybreaks
\begin{document}
\bibliographystyle{plain}

\title[C\MakeLowercase{ompressible }H\MakeLowercase{all-}MHD]{D\MakeLowercase{iffusion} \MakeLowercase{wave phenomena and} $L^p$ \MakeLowercase{estimates for the compressible }H\MakeLowercase{all-}MHD \MakeLowercase{equations in} $\mathbb{R}^3$}

\author{Shenghan Li}

\address{Shenghan Li \newline School of Mathematical Sciences, and Key Laboratory of Mathematical Foundation and Computation in Nonlinear Sciences of Guangdong Higher Education Institutes, South China Normal University, Guangzhou, Guangdong 510631, China.}
\email{shenghanliscnu@163.com}

\author{Yong Wang$^\ast$}
\address{Yong Wang \newline School of Mathematical Sciences, and Key Laboratory of Mathematical Foundation and Computation in Nonlinear Sciences of Guangdong Higher Education Institutes, South China Normal University, Guangzhou, Guangdong 510631, China.}
\email{wangyongxmu@163.com}

\thanks{$^\ast$ Corresponding author: Yong Wang (wangyongxmu@163.com)}

\begin{abstract}
We investigate diffusion wave phenomena and the large-time
behavior of solutions for the compressible
Hall magnetohydrodynamic (Hall-MHD) equations in $\mathbb{R}^3$. For initial perturbations
that are sufficiently small in $H^3$ and belong to $L^1$,
we establish delicate $L^p$ estimates that describe
the combined effects of wave propagation and viscous diffusion.
For $2\leq p\leq\infty$, the density perturbation and the
curl-free component of the velocity satisfy diffusion-wave
estimates of order
$(1+t)^{-\frac32\left(1-\frac1p\right)
-\frac12\left(1-\frac2p\right)}$,
while the divergence-free component of the velocity and
the magnetic field satisfy heat-kernel-type estimates of order
$(1+t)^{-\frac32\left(1-\frac1p\right)}$.
In particular, for $2<p\leq\infty$, our density estimate
improves upon the heat-kernel-type $L^p$ estimates implied
by the Sobolev decay estimates of Gao and
Yao~[\textit{Discrete Contin. Dyn. Syst.}, 36 (2016),
pp.~3077--3106], gaining the additional decay factor
$(1+t)^{-\frac12\left(1-\frac2p\right)}$. For $1<p<2$, the density perturbation, the velocity, and
its curl-free component satisfy diffusion-wave estimates of order
$(1+t)^{-\frac32\left(1-\frac1p\right)
-\frac12\left(1-\frac2p\right)}$,
while the divergence-free component satisfies a heat-kernel-type
estimate of order $(1+t)^{-\frac32\left(1-\frac1p\right)}$.
The magnetic field satisfies heat-kernel-type estimates throughout
$1\leq p\leq\infty$. These estimates quantify the spreading effect of wave
propagation and reveal the hyperbolic aspect of the system
beyond the standard $L^2$ decay rates.
The results also apply to the well-known compressible MHD equations, providing a unified
$L^p$ description of diffusion wave phenomena for both systems.

\end{abstract}


\maketitle

\section{Introduction}
%%%%%%%%%%%%%%%%%%%%%%%%%%%%%%%%%%%%%%%%%%%%%%
The compressible Hall-MHD system arises in various physical applications, including magnetic reconnection in space plasmas, star formation, and neutron-star physics; see \cite{Balbus-Terquem2001,Homann-Grauer2005,Gurtin1981,Larson1995,Wardle2004} for related physical background. From a mathematical viewpoint, Acheritogaray et al. \cite{Acheritogaray-Degond-Frouvelle-Liu2011} derived the system from the two-fluid Euler-Maxwell and kinetic equations under suitable scaling and closure assumptions.

In this paper, we focus on the following compressible Hall-MHD equations in the three-dimensional whole space $\mathbb{R}^3$ (see \cite{Acheritogaray-Degond-Frouvelle-Liu2011}):
\begin{align}\label{eq:intro-hall-system}
\left\{
\begin{array}{lll}
\partial_t\rho+\operatorname{div}(\rho u)=0,\\
\partial_t(\rho u)+\operatorname{div}(\rho u\otimes u)
-\mu\Delta u-(\mu+\nu)\nabla\operatorname{div}u
+\nabla P(\rho)=(\nabla\times B)\times B,\\
\partial_t B-\nabla\times(u\times B)
+\nabla\times\left[\frac{(\nabla\times B)\times B}{\rho}\right]
=\Delta B,\qquad \operatorname{div}B=0.
\end{array}
\right.
\end{align}
Here, $\rho$, $u$, and $B$ denote the density, the velocity, and the magnetic field, respectively. The pressure function $P(\rho)$ is assumed to be smooth and to satisfy $P'(\rho)>0$ for $\rho>0$. For convenience, we normalize the pressure by setting $P'(1)=1$. Furthermore, $\mu$ and $\nu$ represent the viscosity coefficients of the fluid, which are subject to the following physical conditions:
\begin{align*}
\mu>0,\qquad 2\mu+3\nu\geq0.
\end{align*}
We supplement system \eqref{eq:intro-hall-system} with the initial data
\begin{align}\label{eq:intro-initial}
\left.(\rho,u,B)(x,t)\right|_{t=0}
=(\rho_0(x),u_0(x),B_0(x)),
\end{align}
and the far-field behavior
\begin{align}\label{eq:intro-farfield}
\lim_{|x|\rightarrow\infty}(\rho,u,B)(x,t)=(1,0,0).
\end{align}
It is worth noting that, when the Hall term
\begin{align}\label{Hallterm}
\nabla\times\left[
\frac{(\nabla\times B)\times B}{\rho}
\right]
\end{align}
is omitted, the compressible Hall-MHD equations \eqref{eq:intro-hall-system} reduce to the well-known compressible magnetohydrodynamics (MHD) equations. This classical model can be derived as a singular limit of the fully coupled Navier-Stokes-Maxwell equations in the vanishing dielectric constant limit \cite{Kawashima-Shizuta1986}. In the following, we briefly review some existing mathematical results concerning the Hall-MHD and MHD equations.

For the three-dimensional compressible MHD equations, global existence and temporal decay of classical solutions have been extensively investigated. Under the framework of $H^3$-regularity, Chen and Tan \cite{Chen-Tan2010} and Li and Yu \cite{Li-Yu2011} established the global existence of classical solutions and derived corresponding time-decay estimates, under the additional assumptions that the initial perturbations belong to $L^1$ and $L^q$, with $q\in[1,6/5)$, respectively. These results were subsequently extended to the compressible Hall-MHD system by Fan et al.
\cite{Fan-Alsaedi-Hayat-Nakamura-Zhou2015}. Building on the global existence and decay results of Fan et al.
\cite{Fan-Alsaedi-Hayat-Nakamura-Zhou2015}, Gao and Yao \cite{Gao-Yao2016} obtained improved decay estimates for higher-order spatial derivatives of solutions to the compressible Hall-MHD system \eqref{eq:intro-hall-system}-\eqref{eq:intro-farfield}. Their analysis combines energy estimates with Green function estimates for the linearized system and the Fourier splitting method. More precisely, if the initial perturbation
$(\rho_0-1,u_0,B_0)$ is sufficiently small in $H^3$ and additionally belongs to $L^1$, the corresponding global classical solution satisfies
\begin{align}\label{eq:Gao-Yao-decay}
\left\|\nabla^k(\rho-1)(t)\right\|_{H^{3-k}}
+
\left\|\nabla^k u(t)\right\|_{H^{3-k}}
&\leq
C(1+t)^{-\frac{3+2k}{4}},
\qquad k=0,1,2,
\nonumber\\
\left\|\nabla^k B(t)\right\|_{L^2}
&\leq
C(1+t)^{-\frac{3+2k}{4}},
\qquad k=0,1,2,3,
\end{align}
where $C$ is independent of time. These estimates refine the earlier decay results by capturing the additional temporal decay associated with spatial differentiation.

More recently, Gao, Lyu, and Yao \cite{Gao-Lyu-Yao2025} investigated lower bounds for the $L^2$ decay of solutions and their derivatives, as well as space-time decay estimates, for the compressible Hall-MHD equations. Their work also treats decay in spatially weighted Sobolev spaces, extending the analysis of large-time behavior beyond unweighted energy estimates. Sun, Guo, and Wang \cite{Sun-Guo-Wang2022} established decay
estimates up to the second spatial derivatives in the $H^2$ setting
and observed that their argument extends to third-order derivatives
for $H^3$ data.
Sun and Chen \cite{Sun-Chen2024} obtained decay estimates for the
highest-order spatial derivatives in $H^M$ for $M\geq3$ under
a negative Sobolev norm assumption on the initial perturbation.
For the classical compressible MHD system, we refer to
\cite{Wang-Wang2015} for large-time behavior and linear approximation
and to \cite{Zhou2015} for pointwise and $L^p$ estimates.

The decay rates established in \eqref{eq:Gao-Yao-decay} coincide with the corresponding heat-kernel decay rates and thus reflect the parabolic aspect of the compressible Hall-MHD system. However, these estimates do not fully describe the hyperbolic aspect of the system. This motivates us to investigate the diffusion-wave phenomena and establish $L^p$ estimates that also take into account the spreading effect of the wave equation. In particular, such estimates are expected to provide further insight into the large-time behavior of solutions, especially in the range $1<p<2$, where the hyperbolic aspect plays an important role.

\medskip
\noindent
\textbf{Diffusion-wave phenomena in the compressible Hall--MHD system.}
Motivated by the diffusion-wave analysis for the compressible Navier--Stokes equations developed by Hoff and Zumbrun \cite{Hoff-Zumbrun1995,Hoff-Zumbrun1997}, as well as the decay estimates for the linearized compressible Navier-Stokes equations established by Kobayashi and Shibata \cite{Kobayashi-Shibata2002}, we investigate the diffusion-wave phenomena in the compressible Hall-MHD system.

To investigate the diffusion-wave phenomena in the compressible
Hall-MHD system, we first consider the linearized system around
the equilibrium state $(\rho,u,B)=(1,0,0)$.
Since the Lorentz force and the nonlinear terms in the magnetic
equation are at least quadratic in the perturbation variables,
they vanish in the linearized system. Under the normalization
$P'(1)=1$, the linearized system is given by
\begin{align*}
\left\{
\begin{array}{lll}
\partial_t\varrho_l+\operatorname{div}u_l=0,\\
\partial_tu_l-\mu\Delta u_l
-(\mu+\nu)\nabla\operatorname{div}u_l
+\nabla\varrho_l=0,\\
\partial_tB_l-\Delta B_l=0,\\
\operatorname{div}B_l=0.
\end{array}
\right.
\end{align*}
To distinguish the different components of the velocity,
we introduce the Helmholtz projections $\mathcal Q$ and
$\mathcal P$, defined in the Fourier space by
\begin{align}\label{Helmholtz-projection}
\widehat{\mathcal Q}(\xi)
&=\frac{\xi\otimes\xi}{|\xi|^2},
\qquad
\widehat{\mathcal P}(\xi)
=I_3-\frac{\xi\otimes\xi}{|\xi|^2},
\qquad \xi\neq0.
\end{align}
where $I_3$ is the identity matrix.
Accordingly, we decompose the velocity as
\begin{align*}
u_l=u_{c,l}+u_{s,l},
\qquad
u_{c,l}=\mathcal Q u_l,
\qquad
u_{s,l}=\mathcal P u_l,
\end{align*}
where
$\nabla\times u_{c,l}=0$ and
$\operatorname{div}u_{s,l}=0$.
For convenience, we also set
\begin{align*}
u_{c,0}
&=\mathcal Q u_0
=\mathcal F^{-1}\left(
\widehat{\mathcal Q}(\xi)\widehat u_0(\xi)
\right),\quad
u_{s,0}
=\mathcal P u_0
=\mathcal F^{-1}\left(
\widehat{\mathcal P}(\xi)\widehat u_0(\xi)
\right).
\end{align*}
Applying the Helmholtz projections to the linearized momentum
equation, we obtain the following system:
\begin{align}\label{eq:HallMHD-linearized-decomposition-intro}
\left\{
\begin{array}{lll}
\partial_t\varrho_l
+\operatorname{div}u_{c,l}=0,\\
\partial_tu_{c,l}
-\kappa\Delta u_{c,l}
+\nabla\varrho_l=0,\\
\partial_tu_{s,l}
-\mu\Delta u_{s,l}=0,\\
\partial_tB_l-\Delta B_l=0,\\
\operatorname{div}u_{s,l}=0,
\qquad
\operatorname{div}B_l=0,
\end{array}
\right.
\end{align}
where $\kappa=2\mu+\nu>0$.
Differentiating the first equation of \eqref{eq:HallMHD-linearized-decomposition-intro}
with respect to time and using the second equation, we obtain
the following damped wave equation for the density \cite{Shibata2000}:
\begin{align}\label{eq:HallMHD-density-damped-wave-intro}
\left\{
\begin{array}{lll}
\partial_t^2\varrho_l
-\kappa\Delta\partial_t\varrho_l
-\Delta\varrho_l=0,\\
\varrho_l|_{t=0}=\varrho_0,\\
\partial_t\varrho_l|_{t=0}
=-\operatorname{div}u_{c,0}.
\end{array}
\right.
\end{align}
Similarly, the curl-free component of the velocity also
satisfies a damped wave equation \cite{Shibata2000}:
\begin{align}\label{eq:HallMHD-uc-damped-wave-intro}
\left\{
\begin{array}{lll}
\partial_t^2u_{c,l}
-\kappa\Delta\partial_tu_{c,l}
-\Delta u_{c,l}=0,\\
u_{c,l}|_{t=0}=u_{c,0},\\
\partial_tu_{c,l}|_{t=0}
=\kappa\Delta u_{c,0}-\nabla\varrho_0.
\end{array}
\right.
\end{align}
The divergence-free component of the velocity satisfies the following heat equation:
\begin{align}\label{eq:HallMHD-us-heat-intro}
\left\{
\begin{array}{lll}
\partial_tu_{s,l}-\mu\Delta u_{s,l}=0,\\
u_{s,l}|_{t=0}=u_{s,0},\\
\operatorname{div}u_{s,l}=0.
\end{array}
\right.
\end{align}
Finally, the magnetic field satisfies the heat equation:
\begin{align}\label{eq:HallMHD-B-heat-intro}
\left\{
\begin{array}{lll}
\partial_tB_l-\Delta B_l=0,\\
B_l|_{t=0}=B_0,\\
\operatorname{div}B_l=0.
\end{array}
\right.
\end{align}
By Lemma \ref{Lemma-HallMHD-5.3}, the linearized density, the curl-free and divergence-free components of the linearized velocity, and the linearized magnetic field admit the following explicit representations:
\begin{align}\label{varrho1814}
\varrho_l(x,t)
=
\mathcal F^{-1}
\left\{
\frac{\lambda_1(\xi)e^{\lambda_2(\xi)t}
-\lambda_2(\xi)e^{\lambda_1(\xi)t}}
{\lambda_1(\xi)-\lambda_2(\xi)}
\widehat{\varrho}_0(\xi)
-
\frac{e^{\lambda_1(\xi)t}
-e^{\lambda_2(\xi)t}}
{\lambda_1(\xi)-\lambda_2(\xi)}
i\xi\cdot\widehat u_0(\xi)
\right\}(x),
\end{align}
\begin{align}\label{u1815}
u_{c,l}(x,t)
=
\mathcal F^{-1}
\left\{
-
\frac{e^{\lambda_1(\xi)t}
-e^{\lambda_2(\xi)t}}
{\lambda_1(\xi)-\lambda_2(\xi)}
i\xi\widehat{\varrho}_0(\xi)
+
\frac{\lambda_1(\xi)e^{\lambda_1(\xi)t}
-\lambda_2(\xi)e^{\lambda_2(\xi)t}}
{\lambda_1(\xi)-\lambda_2(\xi)}
\frac{\xi\xi^\top}{|\xi|^2}
\widehat u_0(\xi)
\right\}(x),
\end{align}
\begin{align*}
u_{s,l}(x,t)
=
\mathcal F^{-1}
\left\{
e^{-\mu|\xi|^2t}
\left(I_3-\frac{\xi\xi^\top}{|\xi|^2}\right)
\widehat u_0(\xi)
\right\}(x),
\end{align*}
\begin{align*}
B_l(x,t)
=
\mathcal F^{-1}
\left\{
e^{-|\xi|^2t}
\widehat{B_0}(\xi)
\right\}(x),
\end{align*}
where the eigenvalues can be expressed as
\begin{align*}
\lambda_{1,2}(\xi)
=
-\frac{\kappa}{2}|\xi|^2
\pm i|\xi|b(\xi), \quad
b(\xi)
:=
\frac{1}{2}
\sqrt{4-\kappa^2|\xi|^2}.
\end{align*}
By examining the above eigenvalues, we observe that the density and the curl-free component of the velocity exhibit distinct decay properties in the low- and high-frequency regimes. More precisely, the low-frequency part exhibits algebraic time decay, whereas the high-frequency part decays exponentially in time; see \cite{Shibata2000,Kobayashi-Shibata2002}.
For low frequencies, the eigenvalues satisfy
\begin{align}\label{eigenvalue}
\lambda_{1,2}(\xi)
&=
-\frac{\kappa}{2}|\xi|^2
\pm i |\xi|b(\xi)
\sim
-\frac{\kappa}{2}|\xi|^2
\pm i|\xi|,
\qquad |\xi|\ll1.
\end{align}
This indicates that diffusion-wave phenomena occur in the density and the curl-free component of the velocity, as observed by Hoff and Zumbrun \cite{Hoff-Zumbrun1995} for the compressible
Navier-Stokes equations.

By \eqref{varrho1814}, \eqref{u1815} and
\eqref{eigenvalue}, we obtain the following
explicit representations in the low-frequency regime:
\begin{align}\label{eq:HallMHD-low-frequency-exact}
\varrho_l(x,t)
=&
\mathcal F^{-1}
\left\{
e^{-\frac{\kappa}{2}|\xi|^2t}
\left[
\cos(|\xi|b(\xi)t)\widehat{\varrho}_0(\xi)
\right.\right.
\left.\left.
+
\frac{\sin(|\xi|b(\xi)t)}{|\xi|b(\xi)}
\left(
\frac{\kappa}{2}|\xi|^2\widehat{\varrho}_0(\xi)
-i\xi\cdot\widehat u_0(\xi)
\right)
\right]
\right\}(x),
\nonumber\\
u_{c,l}(x,t)
=&
\mathcal F^{-1}
\left\{
e^{-\frac{\kappa}{2}|\xi|^2t}
\left[
\cos(|\xi|b(\xi)t)
\frac{\xi(\xi\cdot\widehat u_0(\xi))}{|\xi|^2}
\right.\right.
\left.\left.
-
\frac{\sin(|\xi|b(\xi)t)}{|\xi|b(\xi)}
\left(
i\xi\widehat{\varrho}_0(\xi)
+\frac{\kappa}{2}\xi
(\xi\cdot\widehat u_0(\xi))
\right)
\right]
\right\}(x).
\end{align}
To describe the low-frequency behavior of the density and the curl-free component of the velocity in terms of the wave equation, we introduce the fundamental solution $\omega$ of the wave equation in $\mathbb R^3$, which satisfies
\begin{align*}
\left\{
\begin{array}{lll}
\partial_{tt}\omega-\Delta\omega=0,\\
\omega|_{t=0}=0,\\
\partial_t\omega|_{t=0}=\delta,
\end{array}
\right.
\end{align*}
where $\delta$ denotes the Dirac distribution.
Under the Fourier transform convention adopted here,
we have
\begin{align*}
\widehat{\omega}(\xi,t)
=
(2\pi)^{-\frac32}
\frac{\sin(|\xi|t)}{|\xi|},\quad
\widehat{\partial_t\omega}(\xi,t)
=
(2\pi)^{-\frac32}
\cos(|\xi|t).
\end{align*}

The low-frequency representation \eqref{eq:HallMHD-low-frequency-exact}
reveals how sound wave propagation and heat diffusion combine.
Since $b(\xi)=1+O(|\xi|^2)$ near the origin, the phase
$|\xi|b(\xi)t$ differs from the wave phase $|\xi|t$ by
$O(t|\xi|^3)$. On the frequency scale $|\xi|=O(t^{-1/2})$
selected by the heat kernel, this phase difference is $O(t^{-1/2})$
as $t\to\infty$. Replacing $b(\xi)$ by $1$ thus brings out the two
characteristic multipliers
\[
 e^{-\frac{\kappa}{2}|\xi|^2t}\cos(|\xi|t)
 \qquad\text{and}\qquad
 e^{-\frac{\kappa}{2}|\xi|^2t}\frac{\sin(|\xi|t)}{|\xi|}.
\]
In physical space, these correspond to convolution of the heat kernel $\mathcal F^{-1}\!\left[e^{-\frac{\kappa}{2}|\xi|^2t}\right]$ with $\partial_t\omega(t)$ and $\omega(t)$, respectively. Using the Fourier transform convention adopted here, we obtain the diffusion wave profiles
\begin{align}\label{eq:HallMHD-diffusion-wave-Lp}
 \varrho_{\mathrm{dw}}(t)
 &=(2\pi)^{-\frac32}
 \mathcal F^{-1}\!\left[e^{-\frac{\kappa}{2}|\xi|^2t}\right]
 *\biggl[
   \partial_t\omega(t)*\varrho_0
   -\omega(t)*
   \biggl(\operatorname{div}u_0+\frac{\kappa}{2}\Delta\varrho_0\biggr)
 \biggr],
 \nonumber\\
 u_{c,\mathrm{dw}}(t)
 &=(2\pi)^{-\frac32}
 \mathcal F^{-1}\!\left[e^{-\frac{\kappa}{2}|\xi|^2t}\right]
 *\biggl[
   \partial_t\omega(t)*u_{c,0}
   +\omega(t)*
   \biggl(\frac{\kappa}{2}\Delta u_{c,0}-\nabla\varrho_0\biggr)
 \biggr],
\end{align}
where $u_{c,0}=\mathcal Q u_0$.

The low-frequency error in this approximation can be quantified
directly. For $0<|\xi|\le 1/\kappa$, we have
\[
 \bigl|\cos(|\xi|b(\xi)t)-\cos(|\xi|t)\bigr|
 +\left|
   \frac{\sin(|\xi|b(\xi)t)}{b(\xi)}-\sin(|\xi|t)
  \right|
 \lesssim |\xi|^2+t|\xi|^3.
\]
Multiplying by the heat kernel factor and applying Plancherel's
theorem therefore gives
\[
 \left\|
 \bigl(\widehat{\varrho_l}-\widehat{\varrho_{\mathrm{dw}}},
       \widehat{u_{c,l}}-\widehat{u_{c,\mathrm{dw}}}\bigr)(\cdot,t)
 \right\|_{L^2(|\xi|\le 1/\kappa)}
 \lesssim (1+t)^{-5/4}
 \bigl(\|\varrho_0\|_{L^1}+\|u_0\|_{L^1}\bigr).
\]
Formula \eqref{eq:HallMHD-diffusion-wave-Lp} gives a spatial
interpretation of these profiles. The wave kernel is supported on
the sphere $|x|=t$, and convolution with the heat kernel smooths
this propagating wave front over a distance of order $\sqrt t$.
This interaction between wave propagation and heat diffusion is the
diffusion wave phenomenon studied by Hoff and Zumbrun
\cite{Hoff-Zumbrun1995,Hoff-Zumbrun1997} for the compressible
Navier--Stokes equations.

In \eqref{eq:HallMHD-low-frequency-exact}, the sine and cosine factors
describe sound wave propagation, while the heat kernel factor
$e^{-\frac{\kappa}{2}|\xi|^2t}$ describes viscous diffusion.
Their interaction gives rise to the diffusion wave phenomenon.
When estimating the $L^2$ norm by Plancherel's theorem, we may bound
the sine and cosine factors by one in absolute value. Since the factor
$|\xi|^{-1}$ in each sine term is canceled by a frequency factor in
the numerator, the heat kernel factor alone determines the time decay
in the resulting low-frequency upper bound. Thus, fixing
$0<r_0<2/\kappa$ and including the exponentially decaying contribution
from $|\xi|>r_0$, we obtain
\begin{align}\label{eq:HallMHD-diffusion-wave-L2}
 \|(\varrho_l,u_{c,l})(t)\|_{L^2}
 &\lesssim
 \left\|
 e^{-\frac{\kappa}{2}|\xi|^2t}
 \bigl(|\widehat{\varrho}_0(\xi)|+|\widehat u_0(\xi)|\bigr)
 \right\|_{L^2(|\xi|\le r_0)}
 +e^{-ct}\|(\varrho_0,u_0)\|_{L^2}
 \nonumber\\
 &\lesssim
 (1+t)^{-3/4}\|(\varrho_0,u_0)\|_{L^1}
 +e^{-ct}\|(\varrho_0,u_0)\|_{L^2}.
\end{align}
The exponent $3/4$ is precisely the $L^2$ decay exponent of the
three-dimensional heat kernel. Thus, at the level of this estimate,
the spreading effect of sound wave propagation is no longer visible.

The $L^p$ estimates for the nonlinear system reveal this spreading
effect on both sides of $p=2$. For $2<p\leq\infty$, the density
perturbation and the curl-free velocity satisfy the heat kernel bound
with the additional decay factor $(1+t)^{-\frac12(1-\frac2p)}$.
In particular, their $L^\infty$ upper bound improves from
$(1+t)^{-3/2}$ to $(1+t)^{-2}$. For $1<p<2$, wave propagation
instead contributes a growing factor relative to the heat kernel
bound. In this range, the $L^p$ upper bound for the density
perturbation and the velocity has the time factor
\[
 (1+t)^{-\frac32(1-\frac1p)}
 (1+t)^{\frac12(\frac2p-1)}
 = (1+t)^{-2+\frac{5}{2p}}.
\]
This upper bound decays for $5/4<p<2$, remains bounded at $p=5/4$,
and allows growth for $1<p<5/4$. At $p=2$, the wave-induced factor
equals one, and the diffusion wave and heat kernel exponents coincide. We observe that the resulting $L^2$-decay rates coincide
with the corresponding heat-kernel decay rates in
\eqref{eq:Gao-Yao-decay}. However, such estimates do not
capture the oscillatory behavior associated with wave
propagation. Consequently, the
contribution of the diffusion-wave phenomena to the
large-time behavior of the density and the curl-free
component of the velocity is not reflected in these
$L^2$-decay estimates.

This motivates us to establish sharper $L^p$
estimates that take into account both wave propagation
and viscous dissipation. We establish the following
$L^p$ estimates. For $2\leq p\leq\infty$, we have
\begin{align}
\|(\varrho,u_c)(t)\|_{L^p}
&\lesssim
(1+t)^{-\frac32\left(1-\frac1p\right)
-\frac12\left(1-\frac2p\right)},
\label{eq:HallMHD-Lp-high-intro-1}
\\
\|(u,u_s,B)(t)\|_{L^p}
&\lesssim
(1+t)^{-\frac32\left(1-\frac1p\right)}.
\label{eq:HallMHD-Lp-high-intro-2}
\end{align}
For $1<p<2$, we further obtain
\begin{align}
\|(\varrho,u,u_c)(t)\|_{L^p}
&\lesssim
(1+t)^{-\frac32\left(1-\frac1p\right)
+\frac12\left(\frac2p-1\right)}.
\label{eq:HallMHD-Lp-low-intro-1}
\end{align}
Moreover, for $1\leq p<2$, we obtain the following estimate:
\begin{align}
\|B(t)\|_{L^p}
&\lesssim
(1+t)^{-\frac32\left(1-\frac1p\right)}.
\label{eq:HallMHD-Lp-low-intro-2}
\end{align}

The estimates
\eqref{eq:HallMHD-Lp-high-intro-1}--\eqref{eq:HallMHD-Lp-high-intro-2}
and
\eqref{eq:HallMHD-Lp-low-intro-1}--\eqref{eq:HallMHD-Lp-low-intro-2},
together with the low-frequency representations in
\eqref{eq:HallMHD-diffusion-wave-Lp}, reveal the
distinctive diffusion-wave behavior of the density
and the curl-free component of the velocity.
To clarify the difference between diffusion-wave
and heat-kernel estimates, we write the diffusion-wave
time factor as
\begin{align*}
(1+t)^{-\frac32\left(1-\frac1p\right)
-\frac12\left(1-\frac2p\right)}
=
(1+t)^{-\frac32\left(1-\frac1p\right)}
(1+t)^{-\frac12\left(1-\frac2p\right)}.
\end{align*}
Here, the first factor represents the standard
heat-kernel decay rate, while the second factor
reflects the additional contribution of wave
propagation. Consequently, the diffusion-wave
estimate exhibits different behavior according to
the value of $p$. For $2<p\leq\infty$, the
additional factor yields a strictly faster decay
than the heat-kernel rate. At $p=2$, the two
decay rates coincide. In contrast, for
$1<p<2$, the additional factor grows in time,
yielding a weaker temporal estimate than the
corresponding heat-kernel estimate.
This comparison highlights the essential role of
wave propagation in the $L^p$ behavior of the density.

Our density estimate \eqref{eq:HallMHD-Lp-high-intro-1} improves upon the decay estimates \eqref{eq:Gao-Yao-decay}
following from Gao and Yao~\cite{Gao-Yao2016}.
Indeed, their Sobolev decay estimates imply, through
Sobolev interpolation, the heat-kernel-type estimate
$\|\varrho(t)\|_{L^p}\lesssim
(1+t)^{-\frac32\left(1-\frac1p\right)}$
for $2\leq p\leq\infty$.
For $2<p\leq\infty$, the present result \eqref{eq:HallMHD-Lp-high-intro-1} strengthens
this estimate to
$\|\varrho(t)\|_{L^p}\lesssim
(1+t)^{-\frac32\left(1-\frac1p\right)
-\frac12\left(1-\frac2p\right)}$,
gaining the additional decay factor
$(1+t)^{-\frac12\left(1-\frac2p\right)}$.
In particular, the $L^\infty$ decay estimate for the density
perturbation improves from $(1+t)^{-3/2}$ to
$(1+t)^{-2}$, while the $L^2$ decay exponent remains
unchanged. This improvement captures the spreading
effect of wave propagation and provides a quantitative
description of the hyperbolic aspect of the system.

A similar diffusion-wave structure is present
in the estimate \eqref{eq:HallMHD-Lp-high-intro-1}
for the curl-free component $u_c$ of the velocity,
which is coupled with the density through the
acoustic subsystem. In contrast, the divergence-free
component $u_s$ satisfies a heat equation at the
linearized level and exhibits the standard
heat-kernel decay rate, as shown in
\eqref{eq:HallMHD-Lp-high-intro-2}. Consequently, for
$2\leq p\leq\infty$, the curl-free component
decays faster than the divergence-free component
when $p>2$, while their decay rates coincide
at $p=2$. This explains why the overall velocity
field exhibits the heat-kernel decay rate in this
range. For $1<p<2$, the velocity $u$ and its curl-free component
$u_c$ satisfy the diffusion-wave estimate
\eqref{eq:HallMHD-Lp-low-intro-1}. In this range, the
divergence-free component $u_s$ still satisfies the heat-kernel-type
estimate \eqref{eq:HallMHD-us-low-p}.

In contrast to the density and the curl-free
component of the velocity, the magnetic field
exhibits purely diffusive behavior. Indeed, its
linearized equation is a heat equation, and the
decay estimates in \eqref{eq:HallMHD-Lp-high-intro-2}
and \eqref{eq:HallMHD-Lp-low-intro-2} agree with the
standard heat-kernel decay rate throughout the
considered range of $p$. In particular, no
additional wave-related decay factor appears
in the estimates for the magnetic field.

These results reveal the different large-time
decay mechanisms of the compressible Hall-MHD
system. The density and the curl-free velocity
component exhibit diffusion-wave behavior
arising from the coupling between the acoustic
and viscous effects, whereas the divergence-free
velocity component and the magnetic field
exhibit heat-kernel-type decay. Thus, our
$L^p$ estimates provide a more detailed
description of the coupled hyperbolic-parabolic
structure of the compressible Hall-MHD system
than the conventional $L^2$-decay estimates
alone.

The results of Theorems~\ref{Theorem-1.1} and~\ref{Theorem-1.2}
also apply to the well-known compressible MHD system,
obtained from \eqref{eq:intro-hall-system} by omitting
the Hall term \eqref{Hallterm}. Indeed, the Hall term
\eqref{Hallterm} is at least quadratic in the perturbation
around the equilibrium $(\rho,u,B)=(1,0,0)$ and therefore
does not contribute to the linearized operator.
Consequently, the two systems share the same linearized
Green matrix and the same coupling between wave propagation
and viscous diffusion. Moreover, the Hall contribution
\eqref{Hallterm} is controlled separately in the nonlinear
estimates, so the proof remains valid after its removal,
under the same assumptions on the initial perturbation.

The present work establishes $L^p$ estimates that distinguish diffusion-wave behavior from heat-kernel behavior for both the three-dimensional compressible Hall-MHD
and classical MHD systems near this equilibrium.
Specifically, our estimates reveal the diffusion-wave
phenomena in the density and the curl-free component
of the velocity, while the divergence-free component
of the velocity and the magnetic field satisfy
heat-kernel-type estimates. The $p$-dependent temporal
exponents quantify the spreading effect of wave propagation
and reveal the hyperbolic aspect of these systems,
which is not distinguished by the standard $L^2$
decay rates alone.

\vspace{1em}

\noindent{\bf Notation.}
We use the following notation. For a nonnegative integer $k$, the symbol $\nabla^k$ represents the collection of all spatial derivatives of order $k$. More precisely, for a scalar-valued function $f$, we write
\begin{align}\label{notation-1}
\nabla^k f:=\left\{\partial_x^\alpha f\,\big|\,|\alpha|=k\right\}.
\end{align}
For a vector-valued function $v=(v_1,v_2,v_3)^\top$, we similarly define
\begin{align}\label{notation-2}
\nabla^k v:=\left\{\partial_x^\alpha v_i\,\big|\,|\alpha|=k,\ i=1,2,3\right\}.
\end{align}
Here, $\alpha=(\alpha_1,\alpha_2,\alpha_3)\in(\{0\}\cup\mathbb{N})^3$ is a multi-index, and we use the abbreviations
\begin{align}\label{notation-3}
\partial_x^\alpha
:=\partial_{x_1}^{\alpha_1}
\partial_{x_2}^{\alpha_2}
\partial_{x_3}^{\alpha_3},
\qquad
\xi^\alpha:=\xi_1^{\alpha_1}\xi_2^{\alpha_2}\xi_3^{\alpha_3},
\end{align}
where $\xi=(\xi_1,\xi_2,\xi_3)^\top\in\mathbb{R}^3$.

For two functions $f=f(x)$ and $g=g(x)$, their convolution is defined by
\begin{align}\label{notation-5}
(f*g)(x):=\int_{\mathbb{R}^3}f(x-y)g(y)\,dy.
\end{align}

We denote the Fourier transform of a function $f=f(x)$ by $\mathcal{F}f$ or $\widehat{f}$, namely,
\begin{align}\label{notation-6}
\widehat{f}(\xi)
=(\mathcal{F}f)(\xi)
:=\frac{1}{(2\pi)^{\frac{3}{2}}}
\int_{\mathbb{R}^3}f(x)e^{-i\xi\cdot x}\,dx,
\qquad \xi\in\mathbb{R}^3.
\end{align}
The corresponding inverse Fourier transform is denoted by $\mathcal{F}^{-1}$ and is given by
\begin{align}\label{notation-7}
(\mathcal{F}^{-1}f)(x)
:=\frac{1}{(2\pi)^{\frac{3}{2}}}
\int_{\mathbb{R}^3}f(\xi)e^{i\xi\cdot x}\,d\xi,
\qquad x\in\mathbb{R}^3.
\end{align}
Furthermore, we introduce the pseudo-differential operator $\Lambda^s$ through the Fourier multiplier
\begin{align}\label{notation-8}
\Lambda^s f
:=\mathcal{F}^{-1}\left(|\xi|^s\widehat{f}(\xi)\right).
\end{align}

For convenience, we use the following abbreviations:
\begin{align}\label{notation-9}
\int f\,dx
:=\int_{\mathbb{R}^3}f\,dx,
\qquad
\|(A,B)\|_X
:=\|A\|_X+\|B\|_X.
\end{align}
Throughout this paper, $a\lesssim b$ means that there exists a positive constant $C$, independent of time $t$, such that $a\leq Cb$. We write $a\sim b$ if both $a\lesssim b$ and $b\lesssim a$ hold. The symbol $\overline{z}$ denotes the complex conjugate of $z$.

For simplicity, we continue to assume that $P'(1)=1$.
Introducing the density fluctuation $\varrho=\rho-1$,
we have $\rho=1+\varrho$. By using the continuity
equation, the momentum equation in
\eqref{eq:intro-hall-system} can be rewritten in
terms of the velocity field $u$. Consequently,
system \eqref{eq:intro-hall-system} can be reformulated
as the following perturbation system:
\begin{align}\label{eq:HallMHD-velocity-perturbation}
\left\{
\begin{array}{lll}
\partial_t\varrho+\operatorname{div}u=N_1,\\
\partial_tu-\mu\Delta u-(\mu+\nu)\nabla\operatorname{div}u
+\nabla\varrho=N_2,\\
\partial_tB-\Delta B=N_3,\\
\operatorname{div}B=0,
\end{array}
\right.
\end{align}
where the nonlinear terms $N_1$, $N_2$ and $N_3$
are given by
\begin{align}\label{eq:HallMHD-velocity-nonlinearities}
\left\{
\begin{array}{lll}
N_1=-\operatorname{div}(\varrho u),\\
N_2=-u\cdot\nabla u
+\mu\left(\dfrac{1}{1+\varrho}-1\right)\Delta u
+(\mu+\nu)\left(\dfrac{1}{1+\varrho}-1\right)
\nabla\operatorname{div}u
+\left(1-\dfrac{P'(1+\varrho)}{1+\varrho}\right)
\nabla\varrho
+\dfrac{(\nabla\times B)\times B}{1+\varrho},\\
N_3=\nabla\times\left(
u\times B
-\dfrac{(\nabla\times B)\times B}{1+\varrho}
\right).
\end{array}
\right.
\end{align}
The initial data are prescribed as
\begin{align}\label{eq:HallMHD-velocity-initial}
\left.(\varrho,u,B)(x,t)\right|_{t=0}
=(\varrho_0,u_0,B_0)(x),
\end{align}
where $\varrho_0=\rho_0-1$. Moreover, the initial
perturbations satisfy the far-field condition
\begin{align}\label{eq:HallMHD-velocity-farfield}
\lim_{|x|\rightarrow\infty}
(\varrho_0,u_0,B_0)(x)=0.
\end{align}
To investigate the time-decay properties of classical
solutions, we first consider the linearized system
associated with \eqref{eq:HallMHD-velocity-perturbation},
which takes the following form:
\begin{align}\label{eq:HallMHD-linear-velocity}
\left\{
\begin{array}{lll}
\partial_t\varrho_l+\operatorname{div}u_l=0,\\
\partial_tu_l-\mu\Delta u_l
-(\mu+\nu)\nabla\operatorname{div}u_l
+\nabla\varrho_l=0,\\
\partial_tB_l-\Delta B_l=0,\qquad
\operatorname{div}B_l=0.
\end{array}
\right.
\end{align}
The initial data for the linearized system are taken
to be the same as those of the original nonlinear
system, namely,
\begin{align}\label{eq:HallMHD-linear-initial}
\left.(\varrho_l,u_l,B_l)(x,t)\right|_{t=0}
=(\varrho_0,u_0,B_0)(x),
\end{align}
with
\begin{align}\label{eq:HallMHD-linear-farfield}
\lim_{|x|\rightarrow\infty}
(\varrho_0,u_0,B_0)(x)=0.
\end{align}

Before stating our main results, we recall the following global existence result and decay estimates, which provide the
starting point for our analysis.
\begin{Proposition}(\cite{Fan-Alsaedi-Hayat-Nakamura-Zhou2015,Gao-Yao2016})\label{Proposition-1.1}
Assume that the initial data
$\left(\rho_0-1,u_0,B_0\right)\in H^3$
and there exists a small constant $\delta_0>0$ such that
\begin{align}\label{HallMHD-1.5}
\left\|\left(\rho_0-1,u_0,B_0\right)\right\|_{H^3}
\leq\delta_0.
\end{align}
Then the Cauchy problem \eqref{eq:intro-hall-system}-\eqref{eq:intro-farfield} admits a unique global solution $(\rho,u,B)(t)$ satisfying for all $t\geq0$,
\begin{align}\label{HallMHD-1.6}
\|(\rho-1,u,B)(t)\|_{H^3}^2
+\int_0^t\left(
\|\nabla\rho(s)\|_{H^2}^2
+\|\nabla(u,B)(s)\|_{H^3}^2
\right)\,ds
\leq
C\left\|\left(\rho_0-1,u_0,B_0\right)\right\|_{H^3}^2.
\end{align}

If, in addition, $(\rho_0-1,u_0,B_0)\in L^1$, then the following estimates hold for all $t\geq T_*$:
\begin{align}\label{HallMHD-1.7}
\left\|\nabla^k(\rho-1)(t)\right\|_{H^{3-k}}
+\left\|\nabla^k u(t)\right\|_{H^{3-k}}
&\leq C(1+t)^{-\frac{3+2k}{4}},
\qquad k=0,1,2;
\nonumber\\
\left\|\partial_t\rho(t)\right\|_{L^2}
+\left\|\partial_tu(t)\right\|_{L^2}
&\leq C(1+t)^{-\frac54};
\nonumber\\
\left\|\nabla^kB(t)\right\|_{L^2}
&\leq C(1+t)^{-\frac{3+2k}{4}},
\qquad k=0,1,2,3;
\nonumber\\
\left\|\partial_tB(t)\right\|_{L^2}
&\leq C(1+t)^{-\frac74}.
\end{align}
Here $C$ is a positive constant independent of time, and
$T_*$ is a positive constant for the case $k\geq2$.
\end{Proposition}

\begin{Remark}\label{Remark-heat-kernel-decay}
The Sobolev decay estimates in Proposition~\ref{Proposition-1.1}
imply, through Sobolev interpolation, that
\begin{align}\label{eq:HallMHD-Prop11-Lp-heat}
\|(\varrho,u,B)(t)\|_{L^p}
\lesssim
(1+t)^{-\frac32\left(1-\frac1p\right)},
\qquad 2\leq p\leq\infty.
\end{align}
These temporal exponents coincide with those of the
standard heat-kernel estimates. Thus, these estimates
capture the parabolic aspect of the system but do not
distinguish the contribution of wave propagation.
This motivates us to establish more delicate $L^p$
estimates that reveal the diffusion-wave behavior
of the density and the curl-free component of the
velocity, while distinguishing it from the heat-kernel
behavior of the divergence-free component of the
velocity and the magnetic field.
\end{Remark}

We define the curl-free component $u_c$ and the divergence-free component $u_s$ of the velocity $u$:
\begin{align*}
u_c:=\mathcal{F}^{-1}
\left(\widehat{\mathcal Q}(\xi)\widehat u(\xi)\right),
\qquad u_s:=\mathcal{F}^{-1}
\left(\widehat{\mathcal P}(\xi)\widehat u(\xi)\right),
\end{align*}
where $\widehat{\mathcal Q}(\xi)$ and $\widehat{\mathcal P}(\xi)$ are defined in \eqref{Helmholtz-projection}.

Our first main result concerns the $L^p$-decay estimates for $2\leq p\leq\infty$.

\begin{Theorem}\label{Theorem-1.1}
Let $2\leq p\leq\infty$. There exists a constant $\epsilon>0$ such that if
\begin{align*}
\left\|(\varrho_0,u_0,B_0)\right\|_{H^3}
\leq \epsilon,
\qquad
\left\|(\varrho_0,u_0,B_0)\right\|_{L^1}<\infty,
\end{align*}
then the global solution $(\varrho,u,B)(t)$ obtained in Proposition \ref{Proposition-1.1} satisfies for all $t\geq0$,
\begin{align}\label{eq:HallMHD-Lp-high-1}
\|(\varrho,u_c)(t)\|_{L^p}
&\lesssim (1+t)^{-\frac{3}{2}\left(1-\frac{1}{p}\right)
-\frac{1}{2}\left(1-\frac{2}{p}\right)}
\left(
\|(\varrho_0,u_0,B_0)\|_{L^1}
+\|(\varrho_0,u_0,B_0)\|_{H^3}
\right),
\end{align}
and
\begin{align}\label{eq:HallMHD-Lp-high-2}
\|(u_s,u,B)(t)\|_{L^p}
&\lesssim (1+t)^{-\frac{3}{2}\left(1-\frac{1}{p}\right)}
\left(
\|(\varrho_0,u_0,B_0)\|_{L^1}
+\|(\varrho_0,u_0,B_0)\|_{H^3}\right).
\end{align}
\end{Theorem}
\begin{Remark}\label{Remark-HallMHD-diffusion-wave-decay}
Theorem~\ref{Theorem-1.1} distinguishes the diffusion-wave
behavior of the density perturbation $\varrho$ and the
curl-free velocity $u_c$ from the heat-kernel behavior
of the divergence-free velocity $u_s$ and the magnetic
field $B$. Indeed, the temporal factor in
\eqref{eq:HallMHD-Lp-high-1} can be written as
\begin{align*}
(1+t)^{-\frac32\left(1-\frac1p\right)
-\frac12\left(1-\frac2p\right)}
=
(1+t)^{-\frac32\left(1-\frac1p\right)}
(1+t)^{-\frac12\left(1-\frac2p\right)}.
\end{align*}
The first factor is the standard heat-kernel decay rate,
whereas the second reflects the additional spreading
effect of wave propagation. For $2<p\leq\infty$,
this additional factor yields a strictly faster decay
estimate for $\varrho$ and $u_c$. At $p=2$, it equals
one, so the diffusion-wave and heat-kernel decay
exponents coincide.

The divergence-free velocity $u_s$ and the magnetic
field $B$ satisfy heat equations at the linearized
level, and their estimates in
\eqref{eq:HallMHD-Lp-high-2} retain the standard
heat-kernel decay rate. Since $u=u_c+u_s$, the estimate
for the velocity also has this rate, despite
the faster decay estimate for its curl-free component
when $p>2$.

In particular, for $2<p\leq\infty$, our density estimate
improves upon the heat-kernel-type $L^p$ estimates
following from the Sobolev decay results of Gao and
Yao~\cite{Gao-Yao2016}, recalled in
Proposition~\ref{Proposition-1.1}.
The improvement is precisely the additional factor
$(1+t)^{-\frac12\left(1-\frac2p\right)}$.
For $p=\infty$, the density decay estimate improves
from $(1+t)^{-3/2}$ to $(1+t)^{-2}$, while the
$L^2$ decay exponent remains unchanged.
Thus, the present estimates reveal the contribution
of wave propagation that is not distinguished
by the standard $L^2$ decay rates alone.
\end{Remark}

Our second main result establishes the $L^p$ estimates for $1\leq p<2$, with the endpoint $p=1$ included only in the magnetic-field case.

\begin{Theorem}\label{Theorem-1.2}
There exists a constant $\epsilon>0$ such that if
\begin{align*}
\left\|(\varrho_0,u_0,B_0)\right\|_{H^3}
\leq \epsilon,
\qquad
\left\|(\varrho_0,u_0,B_0)\right\|_{L^1}<\infty,
\end{align*}
then the global solution $(\varrho,u,B)(t)$ obtained in Proposition \ref{Proposition-1.1} satisfies for all $t\geq0$,
\begin{align}
\|(\varrho,u,u_c)(t)\|_{L^p}
&\lesssim
(1+t)^{-\frac{3}{2}\left(1-\frac{1}{p}\right)
+\frac{1}{2}\left(\frac{2}{p}-1\right)}
\left(
\|(\varrho_0,u_0,B_0)\|_{L^1}
+\|(\varrho_0,u_0,B_0)\|_{H^3}
\right),
\qquad 1<p<2,
\label{eq:HallMHD-Lp-low-1}
\\
\|B(t)\|_{L^p}
&\lesssim
(1+t)^{-\frac32\left(1-\frac1p\right)}
\left(
\|(\varrho_0,u_0,B_0)\|_{L^1}
+\|(\varrho_0,u_0,B_0)\|_{H^3}
\right),
\qquad 1\leq p<2,
\label{eq:HallMHD-Lp-low-2}
\\
\|u_s(t)\|_{L^p}
&\lesssim
(1+t)^{-\frac32\left(1-\frac1p\right)}
\left(
\|(\varrho_0,u_0,B_0)\|_{L^1}
+\|(\varrho_0,u_0,B_0)\|_{H^3}
\right),
\qquad 1<p<2.
\label{eq:HallMHD-us-low-p}
\end{align}
\end{Theorem}

\begin{Remark}\label{Remark-HallMHD-low-p-diffusion-wave}
For $1<p<2$, the estimate for the density perturbation
and the velocity in \eqref{eq:HallMHD-Lp-low-1}
has the diffusion-wave temporal factor
\begin{align*}
(1+t)^{-\frac32\left(1-\frac1p\right)
+\frac12\left(\frac2p-1\right)}
=
(1+t)^{-\frac32\left(1-\frac1p\right)}
(1+t)^{\frac12\left(\frac2p-1\right)}.
\end{align*}
Compared with the standard heat-kernel rate, the
additional factor grows in time and therefore yields
a weaker temporal estimate. More precisely, this
time factor equals $(1+t)^{-2+\frac{5}{2p}}$:
it decays for $5/4<p<2$, is constant at $p=5/4$,
and grows for $1<p<5/4$. Thus, the estimate does not
assert decay throughout the entire range $1<p<2$.

The estimate \eqref{eq:HallMHD-Lp-low-1} gives the diffusion-wave
upper bound for the curl-free component $u_c$, which is coupled
with the density perturbation through the acoustic subsystem.
The divergence-free component $u_s$ satisfies the heat-kernel-type
estimate \eqref{eq:HallMHD-us-low-p}. In particular,
$\|u_s(t)\|_{L^p}$ decays for every $1<p<2$, including the range
$1<p\leq5/4$ in which \eqref{eq:HallMHD-Lp-low-1} does not
imply decay of $\|u_c(t)\|_{L^p}$.

The magnetic field satisfies the heat-kernel-type
estimate \eqref{eq:HallMHD-Lp-low-2}, with temporal
factor
\begin{align*}
(1+t)^{-\frac32\left(1-\frac1p\right)},
\qquad 1\leq p<2.
\end{align*}
No additional wave-propagation factor appears in
this estimate, and the endpoint $p=1$ is included.
\end{Remark}

\begin{Remark}
The restriction $p>1$ in the estimate for $(\varrho,u)$
in Theorem~\ref{Theorem-1.2} arises from the use of
Riesz transforms in the high-frequency analysis.
These operators are bounded on $L^p(\mathbb{R}^3)$
for $1<p<\infty$, but are not bounded on
$L^1(\mathbb{R}^3)$. Consequently, the present argument
does not yield an $L^1$ estimate for the density
perturbation and the velocity. The estimate \eqref{eq:HallMHD-us-low-p} for $u_s$ also uses the
$L^p$-boundedness of the Helmholtz projection and does not cover
the endpoint $p=1$. The magnetic-field estimate remains valid at $p=1$.
\end{Remark}

The remainder of this paper is organized as follows.
The proof of Theorem \ref{Theorem-1.1} is presented
in Section \ref{Theorem-1.1-s}, while the proof of
Theorem \ref{Theorem-1.2} is given in Section
\ref{proof}. Finally, Appendix \ref{appendix}
collects several auxiliary lemmas that are frequently
used throughout the paper.

%\tiny         size 5pt
%\scriptsize   size 7pt
%\footnotesize size 8pt
%\small        size 9pt
%\normalsize   size 10pt
%\large        size 12pt
%\Large        size 14.4pt
%\LARGE        size 17.28pt
%\huge         size 20.74pt
%\Huge         size 24.88pt

\section{Proof of Theorem \ref{Theorem-1.1}}
\label{Theorem-1.1-s}

In this section, we establish the $L^p$-decay estimates
for $2\leq p\leq\infty$. The global existence and the
$L^2$-decay estimates of the classical solutions have
already been established in Proposition
\ref{Proposition-1.1}. Therefore, it remains to derive
the corresponding $L^\infty$-decay estimates.

Moreover, recalling the Helmholtz decomposition of
the velocity field, we define
\begin{align*}
u_c
=\mathcal F^{-1}
\left(
\widehat{\mathcal Q}(\xi)\widehat u(\xi)
\right),
\quad
u_s
=\mathcal F^{-1}
\left(
\widehat{\mathcal P}(\xi)\widehat u(\xi)
\right),
\end{align*}
where
\begin{align*}
\widehat{\mathcal Q}(\xi)
=\frac{\xi\otimes\xi}{|\xi|^2},
\quad
\widehat{\mathcal P}(\xi)
=I_3-\frac{\xi\otimes\xi}{|\xi|^2},
\qquad \xi\in\mathbb R^3.
\end{align*}
In particular,
\begin{align*}
u=u_c+u_s,
\qquad
\operatorname{curl}u_c=0,
\qquad
\operatorname{div}u_s=0.
\end{align*}
Since $\widehat{\mathcal Q}(\xi)$ and
$\widehat{\mathcal P}(\xi)$ are complementary
orthogonal projections, it follows from Plancherel's
theorem that
\begin{align*}
\|u_c(t)\|_{L^2}^2
+\|u_s(t)\|_{L^2}^2
=
\|u(t)\|_{L^2}^2.
\end{align*}
Consequently, we obtain
\begin{align*}
\|u_c(t)\|_{L^2}
+\|u_s(t)\|_{L^2}
\lesssim \|u(t)\|_{L^2}.
\end{align*}
On the other hand, the interpolation inequality
\begin{align*}
\|f(t)\|_{L^p}
\leq
\|f(t)\|_{L^2}^{\frac{2}{p}}
\|f(t)\|_{L^\infty}^{1-\frac{2}{p}},
\qquad 2\leq p\leq\infty,
\end{align*}
shows that it suffices to establish the appropriate
$L^\infty$-decay estimates for the density
$\varrho$, the curl-free velocity component $u_c$,
the divergence-free velocity component $u_s$,
and the magnetic field $B$.

For this purpose, we first rewrite the nonlinear
Hall-MHD system \eqref{eq:HallMHD-velocity-perturbation}
in an abstract form. Let
\begin{align*}
\mathcal U=(\varrho,u,B),
\qquad
\mathcal N=(N_1,N_2,N_3),
\end{align*}
and define the linear operator $\mathcal L$ by
\begin{align}\label{eq:HallMHD-linear-operator}
\mathcal L
=
\left(
\begin{array}{ccc}
0 & \operatorname{div} & 0\\
\nabla & -\mu\Delta-(\mu+\nu)\nabla\operatorname{div} & 0\\
0 & 0 & -\Delta
\end{array}
\right).
\end{align}
Then system \eqref{eq:HallMHD-velocity-perturbation}
can be expressed as
\begin{align}\label{eq:HallMHD-abstract-system}
\left\{
\begin{array}{lll}
\partial_t\mathcal U+\mathcal L\mathcal U
=\mathcal N,\\
\operatorname{div}B=0,\\
\left.\mathcal U\right|_{t=0}=\mathcal U_0.
\end{array}
\right.
\end{align}

Our main objective is to establish the following
$L^\infty$-decay estimates.

\begin{Proposition}\label{Proposition-HallMHD-Linfty}
There exists a constant $\epsilon>0$ such that if
\begin{align*}
\left\|(\varrho_0,u_0,B_0)\right\|_{H^3}
\leq \epsilon,
\qquad
\left\|(\varrho_0,u_0,B_0)\right\|_{L^1}<\infty,
\end{align*}
then, the corresponding global classical solution $\mathcal U(t)=(\varrho(t),u(t),B(t))$ satisfies for $t\geq0$,
\begin{align}\label{eq:HallMHD-Linfty-decay}
\|\varrho(t)\|_{L^\infty}
&\lesssim (1+t)^{-2}
\left(
\|(\varrho_0,u_0,B_0)\|_{L^1}
+\|(\varrho_0,u_0,B_0)\|_{H^3}
\right),
\nonumber\\
\|u_c(t)\|_{L^\infty}
&\lesssim (1+t)^{-2}
\left(
\|(\varrho_0,u_0,B_0)\|_{L^1}
+\|(\varrho_0,u_0,B_0)\|_{H^3}
\right),
\nonumber\\
\|u_s(t)\|_{L^\infty}
&\lesssim (1+t)^{-\frac{3}{2}}
\left(
\|(\varrho_0,u_0,B_0)\|_{L^1}
+\|(\varrho_0,u_0,B_0)\|_{H^3}
\right),
\nonumber\\
\|u(t)\|_{L^\infty}
&\lesssim (1+t)^{-\frac{3}{2}}
\left(
\|(\varrho_0,u_0,B_0)\|_{L^1}
+\|(\varrho_0,u_0,B_0)\|_{H^3}
\right),
\nonumber\\
\|B(t)\|_{L^\infty}
&\lesssim (1+t)^{-\frac{3}{2}}
\left(
\|(\varrho_0,u_0,B_0)\|_{L^1}
+\|(\varrho_0,u_0,B_0)\|_{H^3}
\right).
\end{align}
\end{Proposition}

We first recall the $L^2$-decay estimates for the
spatial derivatives of the global classical solution.

\begin{Lemma}\label{Proposition-HallMHD-L2}
There exists a constant $\epsilon>0$ such that if
\begin{align*}
\left\|(\varrho_0,u_0,B_0)\right\|_{H^3}
\leq \epsilon,
\qquad
\left\|(\varrho_0,u_0,B_0)\right\|_{L^1}<\infty,
\end{align*}
then the following estimates hold for $t\geq0$:
\begin{align}\label{eq:HallMHD-L2-derivative}
\|\nabla^k(\varrho,u)(t)\|_{L^2}
&\lesssim
(1+t)^{-\frac34-\frac{k}{2}}
\left(
\|(\varrho_0,u_0,B_0)\|_{L^1}
+\|(\varrho_0,u_0,B_0)\|_{H^3}
\right),
\qquad k=0,1,2,
\nonumber\\
\|\nabla^kB(t)\|_{L^2}
&\lesssim
(1+t)^{-\frac34-\frac{k}{2}}
\left(
\|(\varrho_0,u_0,B_0)\|_{L^1}
+\|(\varrho_0,u_0,B_0)\|_{H^3}
\right),
\qquad k=0,1,2,3.
\end{align}

\end{Lemma}
The above estimates are an immediate consequence of
Proposition \ref{Proposition-1.1}.

We next investigate the linearized problem associated
with \eqref{eq:HallMHD-abstract-system}, which takes
the form
\begin{align}\label{eq:HallMHD-linearized-problem}
\left\{
\begin{array}{lll}
\partial_t\mathcal U+\mathcal L\mathcal U=0,\\
\operatorname{div}B=0,\\
\left.\mathcal U\right|_{t=0}=\mathcal U_0.
\end{array}
\right.
\end{align}
Let $e^{-t\mathcal L}$ denote the semigroup generated
by the operator $-\mathcal L$. Then the solution to
\eqref{eq:HallMHD-linearized-problem} can be represented
as
\begin{align*}
\mathcal U(t)=e^{-t\mathcal L}\mathcal U_0.
\end{align*}
Taking the Fourier transform with respect to the
spatial variable $x$, we obtain
\begin{align}\label{eq:HallMHD-Fourier-linearized}
\left\{
\begin{array}{lll}
\partial_t\widehat{\mathcal U}
+\widehat{\mathcal L}_{\xi}\widehat{\mathcal U}=0,\\
i\xi\cdot\widehat B=0,\\
\left.\widehat{\mathcal U}\right|_{t=0}
=\widehat{\mathcal U}_0,
\end{array}
\right.
\end{align}
where
\begin{align*}
\widehat{\mathcal U}
=(\widehat\varrho,\widehat u,\widehat B),
\qquad
\widehat{\mathcal U}_0
=(\widehat\varrho_0,\widehat u_0,\widehat B_0).
\end{align*}
The Fourier symbol of the linear operator $\mathcal L$
is explicitly given by
\begin{align}\label{eq:HallMHD-Fourier-symbol}
\widehat{\mathcal L}_{\xi}\widehat{\mathcal U}
=
\left(
\begin{array}{c}
i\xi\cdot\widehat u\\
i\xi\widehat\varrho
+\mu|\xi|^2\widehat u
+(\mu+\nu)\xi(\xi\cdot\widehat u)\\
|\xi|^2\widehat B
\end{array}
\right).
\end{align}

We first derive an explicit representation of the
solution to the linearized system.
\begin{Lemma}\label{Lemma-HallMHD-5.3}
Let $(\varrho_l,u_l,B_l)$ be the solution to
the linearized system \eqref{eq:HallMHD-linearized-problem}
with initial data $(\varrho_0,u_0,B_0)$.
For $\xi\in\mathbb R^3\setminus\{0\}$, set
\begin{align*}
r:=|\xi|,
\qquad
\kappa:=2\mu+\nu,
\end{align*}
and introduce the orthogonal projections
\begin{align*}
\widehat{\mathcal Q}(\xi)
=\frac{\xi\xi^\top}{|\xi|^2},
\quad
\widehat{\mathcal P}(\xi)
=I_3-\widehat{\mathcal Q}(\xi).
\end{align*}
Moreover, we let
\begin{align*}
\lambda_{1,2}(\xi)
=
-\frac{\kappa|\xi|^2}{2}
\pm\frac12
\sqrt{\kappa^2|\xi|^4-4|\xi|^2}.
\end{align*}
For $|\xi|\neq 2/\kappa$, we define
\begin{align*}
K_{11}(\xi,t)
&=
\frac{
\lambda_1(\xi)e^{\lambda_2(\xi)t}
-\lambda_2(\xi)e^{\lambda_1(\xi)t}
}{
\lambda_1(\xi)-\lambda_2(\xi)
},
\\
K_{12}(\xi,t)
&=
\frac{
|\xi|\left(e^{\lambda_2(\xi)t}
-e^{\lambda_1(\xi)t}\right)
}{
\lambda_1(\xi)-\lambda_2(\xi)
},
\\
K_{21}(\xi,t)
&=
\frac{
|\xi|\left(e^{\lambda_1(\xi)t}
-e^{\lambda_2(\xi)t}\right)
}{
\lambda_1(\xi)-\lambda_2(\xi)
},
\\
K_{22}(\xi,t)
&=
\frac{
\lambda_1(\xi)e^{\lambda_1(\xi)t}
-\lambda_2(\xi)e^{\lambda_2(\xi)t}
}{
\lambda_1(\xi)-\lambda_2(\xi)
}.
\end{align*}
Then the Fourier transforms of the density, the
divergence-free part of the velocity, the curl-free
part of the velocity, and the magnetic field are
respectively given by
\begin{align}\label{eq:HallMHD-Lemma53-density}
\widehat{\varrho_l}(\xi,t)
={}&
K_{11}(\xi,t)\widehat{\varrho_0}(\xi)
+K_{12}(\xi,t)a_0(\xi),
\end{align}
\begin{align}\label{eq:HallMHD-Lemma53-solenoidal}
\widehat{u_{s,l}}(\xi,t)
={}&
e^{-\mu|\xi|^2t}
\widehat{\mathcal P}(\xi)\widehat{u_0}(\xi),
\end{align}
\begin{align}\label{eq:HallMHD-Lemma53-compressible}
\widehat{u_{c,l}}(\xi,t)
={}&
-\frac{i\xi}{|\xi|}
\left[
K_{21}(\xi,t)\widehat{\varrho_0}(\xi)
+K_{22}(\xi,t)a_0(\xi)
\right],
\end{align}
and
\begin{align}\label{eq:HallMHD-Lemma53-magnetic}
\widehat{B_l}(\xi,t)
={}&
e^{-|\xi|^2t}\widehat{B_0}(\xi),
\end{align}
where
\begin{align*}
a_0(\xi)
:=
\frac{i\xi\cdot\widehat{u_0}(\xi)}{|\xi|}.
\end{align*}
Here the velocity field admits the Helmholtz
decomposition
\begin{align*}
u_l=u_{c,l}+u_{s,l},
\end{align*}
where $u_{c,l}$ and $u_{s,l}$ are respectively
curl-free and divergence-free.
At the exceptional frequency $|\xi|=2/\kappa$,
the above expressions are understood by continuity.
\end{Lemma}

\begin{proof}
Taking the Fourier transform with respect to the
spatial variable $x$ in
\eqref{eq:HallMHD-linearized-problem}, we obtain
\begin{align}\label{eq:HallMHD-Lemma53-Fourier-system}
\left\{
\begin{array}{lll}
\partial_t\widehat{\varrho_l}
+i\xi\cdot\widehat{u_l}=0,\\
\partial_t\widehat{u_l}
+\mu|\xi|^2\widehat{u_l}
+(\mu+\nu)\xi(\xi\cdot\widehat{u_l})
+i\xi\widehat{\varrho_l}=0,\\
\partial_t\widehat{B_l}
+|\xi|^2\widehat{B_l}=0,
\qquad
\xi\cdot\widehat{B_l}=0.
\end{array}
\right.
\end{align}
We first consider the velocity field. For
$\xi\neq0$, we introduce the orthogonal projections
\begin{align*}
\widehat{\mathcal Q}(\xi)
=\frac{\xi\xi^\top}{|\xi|^2},
\quad
\widehat{\mathcal P}(\xi)
=I_3-\frac{\xi\xi^\top}{|\xi|^2}.
\end{align*}
Then
\begin{align*}
\widehat{u_l}
=
\widehat{\mathcal Q}(\xi)\widehat{u_l}
+
\widehat{\mathcal P}(\xi)\widehat{u_l}.
\end{align*}
For simplicity, we denote
\begin{align*}
\widehat{u_{c,l}}
:=\widehat{\mathcal Q}(\xi)\widehat{u_l},
\quad
\widehat{u_{s,l}}
:=\widehat{\mathcal P}(\xi)\widehat{u_l}.
\end{align*}
Since $\widehat{\mathcal P}(\xi)\xi=0$,
applying $\widehat{\mathcal P}(\xi)$ to the
second equation of \eqref{eq:HallMHD-Lemma53-Fourier-system}
gives
\begin{align*}
\partial_t\widehat{u_{s,l}}
+\mu|\xi|^2\widehat{u_{s,l}}=0.
\end{align*}
Solving this ordinary differential equation with
the initial condition
\begin{align*}
\widehat{u_{s,l}}(\xi,0)
=\widehat{\mathcal P}(\xi)\widehat{u_0}(\xi),
\end{align*}
we immediately obtain
\begin{align*}
\widehat{u_{s,l}}(\xi,t)
=e^{-\mu|\xi|^2t}
\widehat{\mathcal P}(\xi)\widehat{u_0}(\xi).
\end{align*}
This proves \eqref{eq:HallMHD-Lemma53-solenoidal}.

We next investigate the coupled system for the
density and the curl-free part of the velocity.
For this purpose, we introduce
\begin{align*}
a(\xi,t)
:=\frac{i\xi\cdot\widehat{u_l}(\xi,t)}{|\xi|}.
\end{align*}
It follows from the first equation of
\eqref{eq:HallMHD-Lemma53-Fourier-system} that
\begin{align*}
\partial_t\widehat{\varrho_l}+|\xi|a=0.
\end{align*}
On the other hand, taking the inner product of the
second equation with $i\xi/|\xi|$, we arrive at
\begin{align*}
\partial_t a
+(2\mu+\nu)|\xi|^2a
-|\xi|\widehat{\varrho_l}=0.
\end{align*}
Recalling that $\kappa=2\mu+\nu$, we can rewrite
the above equations as
\begin{align}\label{eq:HallMHD-Lemma53-acoustic-system}
\partial_t
\begin{pmatrix}
\widehat{\varrho_l}\\
a
\end{pmatrix}
=
A(\xi)
\begin{pmatrix}
\widehat{\varrho_l}\\
a
\end{pmatrix},
\qquad
A(\xi)
=
\begin{pmatrix}
0&-|\xi|\\
|\xi|&-\kappa|\xi|^2
\end{pmatrix}.
\end{align}
The initial condition is given by
\begin{align*}
\left.
(\widehat{\varrho_l},a)
\right|_{t=0}
=
(\widehat{\varrho_0},a_0),
\qquad
a_0(\xi)
=
\frac{i\xi\cdot\widehat{u_0}(\xi)}{|\xi|}.
\end{align*}
We now calculate the eigenvalues of $A(\xi)$.
A direct computation yields
\begin{align*}
\det(\lambda I_2-A(\xi))
=
\begin{vmatrix}
\lambda&|\xi|\\
-|\xi|&\lambda+\kappa|\xi|^2
\end{vmatrix}
=\lambda^2+\kappa|\xi|^2\lambda+|\xi|^2.
\end{align*}
Consequently, the two eigenvalues are
\begin{align*}
\lambda_{1,2}(\xi)
=
-\frac{\kappa|\xi|^2}{2}
\pm\frac12
\sqrt{\kappa^2|\xi|^4-4|\xi|^2}.
\end{align*}
For $|\xi|\neq2/\kappa$, the two eigenvalues
are distinct. Therefore, the matrix exponential
can be expressed in terms of its spectral
decomposition as
\begin{align}\label{eq:HallMHD-Lemma53-matrix-exponential}
e^{tA(\xi)}
=
\frac{
e^{\lambda_1(\xi)t}
\left(A(\xi)-\lambda_2(\xi)I_2\right)
-
e^{\lambda_2(\xi)t}
\left(A(\xi)-\lambda_1(\xi)I_2\right)
}{
\lambda_1(\xi)-\lambda_2(\xi)
}.
\end{align}
Substituting the explicit expression of $A(\xi)$
into \eqref{eq:HallMHD-Lemma53-matrix-exponential},
we obtain
\begin{align*}
e^{tA(\xi)}
=
\begin{pmatrix}
K_{11}(\xi,t)&K_{12}(\xi,t)\\
K_{21}(\xi,t)&K_{22}(\xi,t)
\end{pmatrix},
\end{align*}
where $K_{ij}(\xi,t)$ are defined in the statement
of the lemma.
It follows from \eqref{eq:HallMHD-Lemma53-acoustic-system}
that
\begin{align*}
\begin{pmatrix}
\widehat{\varrho_l}(\xi,t)\\
a(\xi,t)
\end{pmatrix}
=
e^{tA(\xi)}
\begin{pmatrix}
\widehat{\varrho_0}(\xi)\\
a_0(\xi)
\end{pmatrix}.
\end{align*}
Thus,
\begin{align*}
\widehat{\varrho_l}(\xi,t)
&=
K_{11}(\xi,t)\widehat{\varrho_0}(\xi)
+
K_{12}(\xi,t)a_0(\xi),
\\
a(\xi,t)
&=
K_{21}(\xi,t)\widehat{\varrho_0}(\xi)
+
K_{22}(\xi,t)a_0(\xi).
\end{align*}
This establishes \eqref{eq:HallMHD-Lemma53-density}.

Furthermore, by the definition of
$\widehat{\mathcal Q}(\xi)$, we have
\begin{align*}
\widehat{u_{c,l}}(\xi,t)
=
\widehat{\mathcal Q}(\xi)\widehat{u_l}(\xi,t)
=
\frac{\xi(\xi\cdot\widehat{u_l}(\xi,t))}
{|\xi|^2}
=
-\frac{i\xi}{|\xi|}a(\xi,t).
\end{align*}
Substituting the above expression of $a(\xi,t)$
into this identity, we obtain
\begin{align*}
\widehat{u_{c,l}}(\xi,t)
=
-\frac{i\xi}{|\xi|}
\left[
K_{21}(\xi,t)\widehat{\varrho_0}(\xi)
+
K_{22}(\xi,t)a_0(\xi)
\right].
\end{align*}
Therefore, \eqref{eq:HallMHD-Lemma53-compressible}
is proved.

Finally, the third equation of
\eqref{eq:HallMHD-Lemma53-Fourier-system}
is a scalar heat equation for each Fourier mode.
Solving it with the initial condition
$\widehat{B_l}(\xi,0)=\widehat{B_0}(\xi)$,
we obtain
\begin{align*}
\widehat{B_l}(\xi,t)
=e^{-|\xi|^2t}\widehat{B_0}(\xi).
\end{align*}
This proves \eqref{eq:HallMHD-Lemma53-magnetic}.

For completeness, we also consider the case in which
the two eigenvalues coincide. When $|\xi|=2/\kappa$,
the matrix $A(\xi)$ has a double eigenvalue
$\lambda_0=-2/\kappa$. In this situation, the
representation of $e^{tA(\xi)}$ in terms of two
distinct eigenvalues cannot be directly applied,
since the denominator $\lambda_1(\xi)-\lambda_2(\xi)$
vanishes. We therefore use the Cayley--Hamilton
theorem to determine the matrix exponential at this
particular frequency.

Indeed, since the characteristic polynomial of
$A(\xi)$ is given by
\begin{align*}
p(\lambda)=(\lambda-\lambda_0)^2,
\end{align*}
the Cayley--Hamilton theorem yields
\begin{align*}
\left(A(\xi)-\lambda_0 I_2\right)^2=0.
\end{align*}
For simplicity, we set
\begin{align*}
N(\xi)=A(\xi)-\lambda_0 I_2.
\end{align*}
Then $N(\xi)^2=0$ and
$A(\xi)=\lambda_0 I_2+N(\xi)$.
Consequently, using the fact that
$\lambda_0 I_2$ commutes with $N(\xi)$, we obtain
\begin{align*}
e^{tA(\xi)}
=e^{\lambda_0t}e^{tN(\xi)}
=e^{\lambda_0t}
\left(
I_2+tN(\xi)
+\frac{t^2}{2!}N(\xi)^2+\cdots
\right)
=e^{\lambda_0t}
\left[
I_2+t\left(A(\xi)-\lambda_0I_2\right)
\right].
\end{align*}
Here, all terms of order two and higher vanish
because $N(\xi)^2=0$.

We further verify that this expression agrees with
the limit of the representation obtained for distinct
eigenvalues. Indeed, for
$\lambda_1(\xi)\neq\lambda_2(\xi)$, the matrix
exponential can be written as
\begin{align*}
e^{tA(\xi)}
=
\frac{
e^{\lambda_1(\xi)t}
\left(A(\xi)-\lambda_2(\xi)I_2\right)
-
e^{\lambda_2(\xi)t}
\left(A(\xi)-\lambda_1(\xi)I_2\right)
}{
\lambda_1(\xi)-\lambda_2(\xi)
}.
\end{align*}
As both eigenvalues approach $\lambda_0$, we have
\begin{align*}
\lim_{\lambda_1,\lambda_2\to\lambda_0}
\frac{e^{\lambda_1t}-e^{\lambda_2t}}
{\lambda_1-\lambda_2}
&=te^{\lambda_0t},\\
\lim_{\lambda_1,\lambda_2\to\lambda_0}
\frac{
\lambda_1e^{\lambda_2t}
-\lambda_2e^{\lambda_1t}
}{
\lambda_1-\lambda_2
}
&=(1-\lambda_0t)e^{\lambda_0t}.
\end{align*}
It follows that
\begin{align*}
\lim_{\lambda_1,\lambda_2\to\lambda_0}
e^{tA(\xi)}
=e^{\lambda_0t}
\left[
tA(\xi)+(1-\lambda_0t)I_2
\right]
=e^{\lambda_0t}
\left[
I_2+t\left(A(\xi)-\lambda_0I_2\right)
\right].
\end{align*}
Thus, the expression obtained from the
Cayley--Hamilton theorem is precisely the continuous
extension of the matrix exponential at the repeated
eigenvalue. In particular, the corresponding
coefficients $K_{ij}(\xi,t)$ remain well-defined
at $|\xi|=2/\kappa$. Combining the above arguments,
we complete the proof of the lemma.
\end{proof}

We now examine the spectral properties of the
linearized operator, which will be used to separate
the low- and high-frequency regimes.

Set
\begin{align*}
r=|\xi|,
\qquad
\kappa=2\mu+\nu.
\end{align*}
On the Fourier subspace satisfying
$\xi\cdot\widehat B=0$, the characteristic polynomial
of the linearized generator is
\begin{align}\label{eq:HallMHD-characteristic}
\det(\lambda I_6+\widehat{\mathcal L}(\xi))
=
\left(\lambda^2+\kappa r^2\lambda+r^2\right)
(\lambda+\mu r^2)^2
(\lambda+r^2)^2.
\end{align}
Consequently, the spectral branches of
$-\widehat{\mathcal L}(\xi)$ consist of
\begin{align}\label{eq:HallMHD-eigenvalues}
\lambda_1(\xi)
&=
-\frac{\kappa}{2}|\xi|^2
+\frac12\sqrt{\kappa^2|\xi|^4-4|\xi|^2},
\nonumber\\
\lambda_2(\xi)
&=
-\frac{\kappa}{2}|\xi|^2
-\frac12\sqrt{\kappa^2|\xi|^4-4|\xi|^2},
\nonumber\\
\lambda_3(\xi)&=-\mu|\xi|^2,\quad
\lambda_4(\xi)=-|\xi|^2.
\end{align}

The asymptotic behavior of these eigenvalues plays
an essential role in the subsequent decay analysis.
More precisely, the acoustic eigenvalues satisfy
\begin{align*}
\lambda_j(\xi)
=
-\frac{\kappa}{2}|\xi|^2
+i(-1)^{j+1}|\xi|
+O(|\xi|^3),
\qquad
|\xi|\ll1,\quad j=1,2.
\end{align*}
On the other hand, their high-frequency behavior
is characterized by
\begin{align*}
\lambda_1(\xi)\sim-\frac{1}{\kappa},
\qquad
\lambda_2(\xi)\sim-\kappa|\xi|^2,
\qquad
|\xi|\gg1.
\end{align*}
In addition, the remaining two spectral branches
are explicitly given by
\begin{align*}
\lambda_3(\xi)=-\mu|\xi|^2,
\qquad
\lambda_4(\xi)=-|\xi|^2.
\end{align*}

Thus, the solenoidal velocity component and the
magnetic field exhibit heat-type dissipation,
whereas the density and the curl-free velocity
component are governed by a damped acoustic system. We now separate the solution into two frequency
regimes in order to treat the distinct dissipative
mechanisms more efficiently.
Choose an even radial function
$\widehat{\varphi}_1\in C_0^\infty(\mathbb R^3)$
such that
\begin{align*}
\widehat{\varphi}_1(\xi)
=
\left\{
\begin{array}{ll}
1,&|\xi|\leq\dfrac{M_1}{2},\\
0,&|\xi|\geq\dfrac{M_1}{\sqrt{2}},
\end{array}
\right.
\qquad
\widehat{\varphi}_1(-\xi)
=\widehat{\varphi}_1(\xi),
\end{align*}
where
\begin{align*}
M_1=\frac{1}{2\mu+\nu}.
\end{align*}
We further define
\begin{align*}
\widehat{\varphi}_\infty(\xi)
=1-\widehat{\varphi}_1(\xi).
\end{align*}
For $f\in L^2(\mathbb R^3)$, introduce the
frequency localization operators
\begin{align}\label{eq:HallMHD-frequency-projectors}
P_1f
=
\mathcal F^{-1}
\left(
\widehat{\varphi}_1\widehat f
\right),\quad
P_\infty f
=
\mathcal F^{-1}
\left(
\widehat{\varphi}_\infty\widehat f
\right).
\end{align}
The same definitions apply to vector-valued functions.

We collect some elementary properties of these
frequency localization operators in the following lemma.

\begin{Lemma}\label{Lemma:HallMHD-frequency}
For $j=1,\infty$, the operators $P_j$ satisfy
the following properties:

\begin{itemize}
\item[(i)] The identity
$P_1+P_\infty=I$
holds on $L^2(\mathbb R^3)$.

\item[(ii)] For any multi-index
$\alpha\in(\{0\}\cup\mathbb N)^3$,
\begin{align*}
\partial_x^\alpha P_1
=P_1\partial_x^\alpha,
\qquad
\|\partial_x^\alpha P_1f\|_{L^2}
\lesssim \|f\|_{L^2}.
\end{align*}

\item[(iii)] For any multi-index $\alpha$ with
$|\alpha|=k\geq0$ and
$f\in H^{k+1}(\mathbb R^3)$,
\begin{align*}
\partial_x^\alpha P_\infty
=P_\infty\partial_x^\alpha,
\qquad
\|\partial_x^\alpha P_\infty f\|_{L^2}
\lesssim
\|\nabla\partial_x^\alpha P_\infty f\|_{L^2}.
\end{align*}
\end{itemize}
\end{Lemma}

\begin{proof}
The first assertion follows directly from
$\widehat{\varphi}_1+\widehat{\varphi}_\infty=1$.
Moreover, since both localization operators are
Fourier multipliers, they commute with spatial
derivatives. This establishes the commutation
identities in (ii) and (iii).

For (ii), Plancherel's theorem yields
\begin{align*}
\|\partial_x^\alpha P_1f\|_{L^2}^2
=
\int_{\mathbb R^3}
|\xi^\alpha|^2
|\widehat{\varphi}_1(\xi)|^2
|\widehat f(\xi)|^2\,d\xi
\lesssim
\int_{\mathbb R^3}
|\widehat f(\xi)|^2\,d\xi
=
\|f\|_{L^2}^2.
\end{align*}
The estimate follows because
$\widehat{\varphi}_1$ has compact support.

To prove (iii), we observe that
$\widehat{\varphi}_\infty(\xi)=0$ whenever
$|\xi|\leq M_1/2$. Hence, on the support of
$\widehat{\varphi}_\infty$, one has
$1\lesssim|\xi|$.
Consequently, another application of Plancherel's
theorem gives
\begin{align*}
\|\partial_x^\alpha P_\infty f\|_{L^2}^2
=
\int_{\mathbb R^3}
|\xi^\alpha|^2
|\widehat{\varphi}_\infty(\xi)|^2
|\widehat f(\xi)|^2\,d\xi
\lesssim
\int_{\mathbb R^3}
|\xi|^2|\xi^\alpha|^2
|\widehat{\varphi}_\infty(\xi)|^2
|\widehat f(\xi)|^2\,d\xi
\lesssim
\|\nabla\partial_x^\alpha
P_\infty f\|_{L^2}^2.
\end{align*}
This completes the proof.
\end{proof}

According to Lemma \ref{Lemma-HallMHD-5.3}, the solution
of the homogeneous linearized system admits explicit
Fourier representations. Using the semigroup representation of the solution to
\eqref{eq:HallMHD-abstract-system}, we decompose
$\mathcal U(t)$ into its linear and nonlinear parts:
\begin{align}\label{eq:HallMHD-linear-nonlinear}
\mathcal U(t)=\mathcal U_l(t)+\mathcal U_N(t),
\end{align}
where
\begin{align*}
\mathcal U_l(t)
=e^{-t\mathcal L}\mathcal U_0,
\mathcal U_N(t)
=
\int_0^t
e^{-(t-s)\mathcal L}\mathcal N(s)\,ds.
\end{align*}
For $\xi\in\mathbb R^3\setminus\{0\}$, we set
\begin{align*}
r=|\xi|,
\qquad
a_0(\xi)
=\frac{i\xi\cdot\widehat{u_0}(\xi)}{|\xi|},
\qquad
b_2(\xi,s)
=\frac{i\xi\cdot\widehat{N_2}(\xi,s)}{|\xi|}.
\end{align*}
By Lemma \ref{Lemma-HallMHD-5.3}, the linear components
are explicitly given by
\begin{align}\label{eq:HallMHD-linear-components}
\varrho_l(t)
&=
\mathcal F^{-1}
\left[
K_{11}(\xi,t)\widehat{\varrho_0}(\xi)
+
K_{12}(\xi,t)a_0(\xi)
\right],
\nonumber\\
u_{s,l}(t)
&=
\mathcal F^{-1}
\left[
e^{-\mu|\xi|^2t}
\widehat{\mathcal P}(\xi)\widehat{u_0}(\xi)
\right],
\nonumber\\
u_{c,l}(t)
&=
-\mathcal F^{-1}
\left[
\frac{i\xi}{|\xi|}
\left(
K_{21}(\xi,t)\widehat{\varrho_0}(\xi)
+
K_{22}(\xi,t)a_0(\xi)
\right)
\right],
\nonumber\\
B_l(t)
&=
\mathcal F^{-1}
\left[
e^{-|\xi|^2t}\widehat{B_0}(\xi)
\right].
\end{align}
Here $u_l=u_{s,l}+u_{c,l}$ denotes the Helmholtz
decomposition of the linear velocity field.

On the other hand, applying the Fourier transform to
the Duhamel integral yields the nonlinear components:
\begin{align}\label{eq:HallMHD-nonlinear-components}
\varrho_N(t)
&=
\mathcal F^{-1}
\left[
\int_0^t
\left(
K_{11}(\xi,t-s)\widehat{N_1}(\xi,s)
+
K_{12}(\xi,t-s)b_2(\xi,s)
\right)\,ds
\right],
\nonumber\\
u_{s,N}(t)
&=
\mathcal F^{-1}
\left[
\int_0^t
e^{-\mu|\xi|^2(t-s)}
\widehat{\mathcal P}(\xi)
\widehat{N_2}(\xi,s)\,ds
\right],
\nonumber\\
u_{c,N}(t)
&=
-\mathcal F^{-1}
\left[
\frac{i\xi}{|\xi|}
\int_0^t
\left(
K_{21}(\xi,t-s)\widehat{N_1}(\xi,s)
+
K_{22}(\xi,t-s)b_2(\xi,s)
\right)\,ds
\right],
\nonumber\\
B_N(t)
&=
\mathcal F^{-1}
\left[
\int_0^t
e^{-|\xi|^2(t-s)}
\widehat{N_3}(\xi,s)\,ds
\right].
\end{align}
Consequently, the original solution can be expressed as
\begin{align}\label{eq:HallMHD-component-decomposition}
\varrho(t)&=\varrho_l(t)+\varrho_N(t),
\nonumber\\
u_s(t)&=u_{s,l}(t)+u_{s,N}(t),
\nonumber\\
u_c(t)&=u_{c,l}(t)+u_{c,N}(t),
\nonumber\\
u(t)&=u_s(t)+u_c(t),
\nonumber\\
B(t)&=B_l(t)+B_N(t).
\end{align}

We first focus on the low-frequency behavior of the
density and the curl-free component of the velocity.
Recalling the definition of the frequency localization
operator $P_1$, we introduce
\begin{align*}
\varrho_1(t):=P_1\varrho(t),
\qquad
u_{c,1}(t):=P_1u_c(t).
\end{align*}

Since $P_1$ is a Fourier multiplier, the above
decompositions imply
\begin{align}\label{eq:HallMHD-low-frequency-decomposition}
\varrho_1(t)
&=\varrho_{l,1}(t)+\varrho_{N,1}(t),
\nonumber\\
u_{c,1}(t)
&=u_{c,l,1}(t)+u_{c,N,1}(t),
\end{align}
where
\begin{align}\label{eq:HallMHD-low-frequency-components}
\varrho_{l,1}(t)
&=
\mathcal F^{-1}
\left[
\widehat{\varphi}_1(\xi)
\left(
K_{11}(\xi,t)\widehat{\varrho_0}(\xi)
+
K_{12}(\xi,t)a_0(\xi)
\right)
\right],
\nonumber\\
\varrho_{N,1}(t)
&=
\mathcal F^{-1}
\left[
\widehat{\varphi}_1(\xi)
\int_0^t
\left(
K_{11}(\xi,t-s)\widehat{N_1}(\xi,s)
+
K_{12}(\xi,t-s)b_2(\xi,s)
\right)\,ds
\right],
\nonumber\\
u_{c,l,1}(t)
&=
-\mathcal F^{-1}
\left[
\widehat{\varphi}_1(\xi)\frac{i\xi}{|\xi|}
\left(
K_{21}(\xi,t)\widehat{\varrho_0}(\xi)
+
K_{22}(\xi,t)a_0(\xi)
\right)
\right],
\nonumber\\
u_{c,N,1}(t)
&=
-\mathcal F^{-1}
\left[
\widehat{\varphi}_1(\xi)\frac{i\xi}{|\xi|}
\int_0^t
\left(
K_{21}(\xi,t-s)\widehat{N_1}(\xi,s)
+
K_{22}(\xi,t-s)b_2(\xi,s)
\right)\,ds
\right].
\end{align}

Notice that the density and the curl-free velocity
component are governed by the same acoustic evolution
operator. Therefore, their low-frequency decay properties
can be investigated within a unified framework.
In particular, it suffices to establish suitable
$L^\infty$-estimates for
$\varrho_{l,1}$, $\varrho_{N,1}$,
$u_{c,l,1}$ and $u_{c,N,1}$ separately.
Indeed, we have
\begin{align}\label{eq:HallMHD-low-frequency-Linfty}
\|\varrho_1(t)\|_{L^\infty}
&\leq
\|\varrho_{l,1}(t)\|_{L^\infty}
+
\|\varrho_{N,1}(t)\|_{L^\infty},
\nonumber\\
\|u_{c,1}(t)\|_{L^\infty}
&\leq
\|u_{c,l,1}(t)\|_{L^\infty}
+
\|u_{c,N,1}(t)\|_{L^\infty}.
\end{align}

To establish the $L^\infty$ decay estimates for the
low-frequency components of the density and the
curl-free part of the velocity, we first recall the
following estimates for the corresponding Fourier
kernels.

\begin{Lemma}\label{low-Linfty-202512201649}
Under the conditions that $f \in L^1$, $\alpha \in(\{0\} \cup \mathbb{N})^3$,
$j \in\{0\} \cup \mathbb{N}$ and $t\geq0$, the following
estimates hold:
\begin{align*}
&\bigg\|
\partial_t^j\nabla_x^\alpha
\mathcal{F}^{-1}\bigg[
\frac{e^{\lambda_1(\xi)t}-e^{\lambda_2(\xi)t}}
{\lambda_1(\xi)-\lambda_2(\xi)}
\widehat{\psi}(\xi)\widehat{\varphi}_1(\xi)\widehat f(\xi)
\bigg]
\bigg\|_{L^\infty}
\lesssim
(1+t)^{-\frac32-\frac{j+\alpha}{2}},
\\[2mm]
&
\bigg\|
\partial_t^j\nabla_x^\alpha
\mathcal{F}^{-1}\bigg[
\frac{
\lambda_1(\xi)e^{\lambda_2(\xi)t}
-\lambda_2(\xi)e^{\lambda_1(\xi)t}
}{
\lambda_1(\xi)-\lambda_2(\xi)
}
\widehat{\psi}(\xi)\widehat{\varphi}_1(\xi)\widehat f(\xi)
\bigg]
\bigg\|_{L^\infty}
\lesssim
(1+t)^{-2-\frac{j+\alpha}{2}},
\end{align*}
where
$
\widehat{\psi}(\xi)
=\widetilde{\psi}\left(\frac{\xi}{|\xi|}\right),
\widetilde{\psi}\in C^\infty(S^2),
$
and
$
S^2=\{\omega\in\mathbb{R}^3:|\omega|=1\}.
$
\end{Lemma}

\begin{proof}
The Fourier symbol of the acoustic part admits two
eigenvalues of the form
\begin{align*}
\lambda_{1,2}(\xi)
=-c_1|\xi|^2
\pm i c_2|\xi|\sqrt{1-c_3|\xi|^2},
\end{align*}
where $c_1,c_2,c_3$ are positive constants.
The desired estimates can then be derived from
the Fourier representation of the corresponding
semigroup together with the standard low-frequency
kernel estimates. We refer the reader to
\cite[Theorem 3.1]{Kobayashi-Shibata2002},
\cite[Lemma 5.6]{Ishigaki2020}, and
\cite[pp. 208]{Shibata2000} for the relevant
spectral analysis and detailed estimates.
\end{proof}

We first estimate the low-frequency linear contributions
of the density and the curl-free velocity component.
The following estimates are consequences of the
low-frequency acoustic kernel bounds in
Lemma \ref{low-Linfty-202512201649}.

\begin{Lemma}\label{Lemma-HallMHD-low-linear}
There exists a constant $\epsilon>0$ such that if
\begin{align*}
\left\|(\varrho_0,u_0,B_0)\right\|_{H^3}
\leq \epsilon,
\qquad
\left\|(\varrho_0,u_0,B_0)\right\|_{L^1}<\infty,
\end{align*}
then, for $t\geq0$, the low-frequency linear solutions satisfy
\begin{align}
\|\varrho_{l,1}(t)\|_{L^\infty}
&\lesssim
(1+t)^{-2}
\left(
\|\varrho_0\|_{L^1}
+\|u_0\|_{L^1}
\right),
\label{HallMHD-low-linear-density}
\\
\|u_{c,l,1}(t)\|_{L^\infty}
&\lesssim
(1+t)^{-2}
\left(
\|\varrho_0\|_{L^1}
+\|u_0\|_{L^1}
\right).
\label{HallMHD-low-linear-uc}
\end{align}
\end{Lemma}

\begin{proof}
Let $r=|\xi|$ and $\kappa=2\mu+\nu$. For convenience, we introduce
\begin{align*}
Q(\xi,t)
=
\frac{e^{\lambda_1(\xi)t}-e^{\lambda_2(\xi)t}}
{\lambda_1(\xi)-\lambda_2(\xi)}.
\end{align*}
By the definitions of the acoustic kernels in Lemma
\ref{Lemma-HallMHD-5.3}, we have
\begin{align}\label{HallMHD-acoustic-kernel-identities1}
K_{11}(\xi,t)
&=
\frac{\lambda_1(\xi)e^{\lambda_2(\xi)t}
-\lambda_2(\xi)e^{\lambda_1(\xi)t}}
{\lambda_1(\xi)-\lambda_2(\xi)},
\nonumber\\
K_{12}(\xi,t)&=-rQ(\xi,t),
\qquad
K_{21}(\xi,t)=rQ(\xi,t),
\nonumber\\
K_{22}(\xi,t)&=K_{11}(\xi,t)-\kappa r^2Q(\xi,t).
\end{align}

We first establish several kernel estimates that will be used below. By Lemma \ref{low-Linfty-202512201649}, taking $j=0$ and $\alpha=0$ in its second inequality, and $j=0$ and $|\alpha|=1$ in its first inequality, respectively, we obtain
\begin{align}
\left\|\mathcal F^{-1}
\left[\widehat{\varphi}_1(\xi)K_{11}(\xi,t)\widehat\psi(\xi)\right]
\right\|_{L^\infty}
&\lesssim (1+t)^{-2},
\nonumber\\
\left\|\mathcal F^{-1}
\left[\widehat{\varphi}_1(\xi)rQ(\xi,t)\widehat\psi(\xi)\right]
\right\|_{L^\infty}
&\lesssim (1+t)^{-2}.
\label{HallMHD-kernel-basic-estimates}
\end{align}
Here and below, $\widehat\psi(\xi)$ denotes a smooth angular multiplier of the form $\widetilde\psi(\xi/|\xi|)$, with $\widetilde\psi\in C^\infty(S^2)$. Moreover, using the last identity in \eqref{HallMHD-acoustic-kernel-identities}, together with the second inequality of Lemma \ref{low-Linfty-202512201649} for $K_{11}$ and the first inequality for $r^2Q$, we further obtain
\begin{align}\label{HallMHD-kernel-K22}
\left\|\mathcal F^{-1}
\left[\widehat{\varphi}_1(\xi)K_{22}(\xi,t)\widehat\psi(\xi)\right]
\right\|_{L^\infty}
\lesssim (1+t)^{-2}.
\end{align}
Indeed, the contribution of $r^2Q$ is bounded by $(1+t)^{-5/2}$, which is stronger than the required decay rate.

We now estimate the density component. Recalling the Fourier representation of the low-frequency linear solution, we have
\begin{align*}
\varrho_{l,1}(t)
=
\mathcal F^{-1}\left[
\widehat{\varphi}_1(\xi)
\left(
K_{11}(\xi,t)\widehat{\varrho_0}(\xi)
+
K_{12}(\xi,t)a_0(\xi)
\right)
\right],
\end{align*}
where
\begin{align*}
a_0(\xi)
=
\frac{i\xi}{|\xi|}\cdot\widehat u_0(\xi).
\end{align*}
Since $K_{12}=-rQ$, the multiplier associated with the second term consists of $rQ$ and the smooth angular multiplier $i\xi/|\xi|$. Applying \eqref{HallMHD-kernel-basic-estimates} to the two terms separately, together with the standard Fourier convolution estimate, yields
\begin{align*}
\|\varrho_{l,1}(t)\|_{L^\infty}
\lesssim
(1+t)^{-2}\|\varrho_0\|_{L^1}
+(1+t)^{-2}\|u_0\|_{L^1}
\lesssim
(1+t)^{-2}
\left(
\|\varrho_0\|_{L^1}
+\|u_0\|_{L^1}
\right).
\end{align*}
This proves \eqref{HallMHD-low-linear-density}.

It remains to estimate the curl-free velocity component. From its Fourier representation, we have
\begin{align*}
u_{c,l,1}(t)
=
-\mathcal F^{-1}\left[
\widehat{\varphi}_1(\xi)\frac{i\xi}{|\xi|}
\left(
K_{21}(\xi,t)\widehat{\varrho_0}(\xi)
+
K_{22}(\xi,t)a_0(\xi)
\right)
\right].
\end{align*}
The multiplier $i\xi/|\xi|$ is smooth on $S^2$. Since $K_{21}=rQ$, the first term can be estimated by \eqref{HallMHD-kernel-basic-estimates}, while the second term is controlled by \eqref{HallMHD-kernel-K22}. Consequently,
\begin{align*}
\|u_{c,l,1}(t)\|_{L^\infty}
\lesssim
(1+t)^{-2}\|\varrho_0\|_{L^1}
+(1+t)^{-2}\|u_0\|_{L^1}
\lesssim
(1+t)^{-2}
\left(
\|\varrho_0\|_{L^1}
+\|u_0\|_{L^1}
\right).
\end{align*}
Thus, \eqref{HallMHD-low-linear-uc} follows, and the proof is complete.
\end{proof}

We now turn to the nonlinear contributions. The main
difficulty lies in estimating the time convolutions
generated by the Duhamel terms. To this end, we first
derive suitable $L^1$-bounds for the nonlinear terms
$N_1$ and $N_2$.

By Lemma \ref{Proposition-HallMHD-L2}, we have
the following decay estimates:
\begin{align}\label{HallMHD-L2-decay-for-nonlinear}
\|\nabla^k\mathcal U(t)\|_{L^2}
\lesssim
(1+t)^{-\frac34-\frac{k}{2}}
\left(
\|(\varrho_0,u_0,B_0)\|_{L^1}
+\|(\varrho_0,u_0,B_0)\|_{H^3}
\right),
\qquad k=0,1,2.
\end{align}

\begin{Lemma}\label{Lemma-HallMHD-low-nonlinear}
There exists a constant $\epsilon>0$ such that if
\begin{align*}
\left\|(\varrho_0,u_0,B_0)\right\|_{H^3}
\leq \epsilon,
\qquad
\left\|(\varrho_0,u_0,B_0)\right\|_{L^1}<\infty,
\end{align*}
then, for $t\geq0$, the following estimates hold:
\begin{align}
\|\varrho_{N,1}(t)\|_{L^\infty}
&\lesssim
(1+t)^{-2}
\left(
\|(\varrho_0,u_0,B_0)\|_{L^1}
+\|(\varrho_0,u_0,B_0)\|_{H^3}
\right),
\label{HallMHD-low-nonlinear-density}
\\
\|u_{c,N,1}(t)\|_{L^\infty}
&\lesssim
(1+t)^{-2}
\left(
\|(\varrho_0,u_0,B_0)\|_{L^1}
+\|(\varrho_0,u_0,B_0)\|_{H^3}
\right).
\label{HallMHD-low-nonlinear-uc}
\end{align}
\end{Lemma}

\begin{proof}
We divide the proof into several steps.

\medskip
\noindent
\textbf{Step 1. $L^1$-estimates for the nonlinear terms.}

We first estimate $N_1$ and $N_2$ in $L^1$.
By the definition of $N_1$ in
\eqref{eq:HallMHD-velocity-nonlinearities}, we have
\begin{align*}
N_1
=-\operatorname{div}(\varrho u)
=-u\cdot\nabla\varrho-\varrho\operatorname{div}u.
\end{align*}
Consequently, H\"older's inequality gives
\begin{align}\label{HallMHD-N1-L1-estimate}
\|N_1(t)\|_{L^1}
\lesssim
\|\varrho(t)\|_{L^2}\|\nabla u(t)\|_{L^2}
+\|u(t)\|_{L^2}\|\nabla\varrho(t)\|_{L^2}.
\end{align}

We next turn to the estimate of $N_2$. By the
smallness assumption on the initial data in
$H^3(\mathbb R^3)$ and the global energy estimate,
Sobolev's embedding yields
\[
\sup_{t\geq0}\|\varrho(t)\|_{L^\infty}
\leq C\delta_0,
\]
where $\delta_0$ is sufficiently small. In particular,
$1+\varrho$ is uniformly bounded away from zero.
Furthermore, since $P\in C^2$ and $P'(1)=1$, we have
\begin{align*}
\left|\frac{1}{1+\varrho}-1\right|
+
\left|1-\frac{P'(1+\varrho)}{1+\varrho}\right|
\lesssim |\varrho|.
\end{align*}
Consequently, recalling the definition of $N_2$
in \eqref{eq:HallMHD-velocity-nonlinearities},
H\"older's inequality gives
\begin{align*}
\|N_2(t)\|_{L^1}
\lesssim{}&
\|u(t)\|_{L^2}\|\nabla u(t)\|_{L^2}
+\|\varrho(t)\|_{L^2}\|\nabla^2u(t)\|_{L^2}\\
&+\|\varrho(t)\|_{L^2}\|\nabla\varrho(t)\|_{L^2}
+\|B(t)\|_{L^2}\|\nabla B(t)\|_{L^2}.
\end{align*}
Here, for the magnetic contribution, we have used
the uniform bound on $(1+\varrho)^{-1}$ and the
estimate
\begin{align*}
\left\|
\frac{(\nabla\times B)\times B}{1+\varrho}
\right\|_{L^1}
\lesssim
\|\nabla\times B\|_{L^2}\|B\|_{L^2}
\lesssim
\|\nabla B\|_{L^2}\|B\|_{L^2}.
\end{align*}

By Lemma \ref{Proposition-HallMHD-L2}, we have
\begin{align*}
\|\nabla^k(\varrho,u,B)(t)\|_{L^2}
\lesssim
(1+t)^{-\frac34-\frac{k}{2}}
\left(
\|(\varrho_0,u_0,B_0)\|_{L^1}
+\|(\varrho_0,u_0,B_0)\|_{H^3}
\right),
\qquad k=0,1,2.
\end{align*}
Substituting these decay estimates into
\eqref{HallMHD-N1-L1-estimate} and the preceding
estimate for $N_2$, we obtain
\begin{align*}
\|N_1(t)\|_{L^1}
&\lesssim
(1+t)^{-2}
\left(
\|(\varrho_0,u_0,B_0)\|_{L^1}
+\|(\varrho_0,u_0,B_0)\|_{H^3}
\right),
\\
\|N_2(t)\|_{L^1}
&\lesssim
(1+t)^{-2}
\left(
\|(\varrho_0,u_0,B_0)\|_{L^1}
+\|(\varrho_0,u_0,B_0)\|_{H^3}
\right).
\end{align*}
In the second estimate, we have used the fact that
the term involving $\|\varrho\|_{L^2}\|\nabla^2u\|_{L^2}$
decays even faster, at the rate $(1+t)^{-5/2}$.

Recalling the smallness assumption in Lemma
\ref{Proposition-HallMHD-L2}, one factor of the
initial-data norm can be absorbed into the implicit
constant. Therefore,
\begin{align}\label{HallMHD-L1-nonlinear-estimate}
\|N_1(t)\|_{L^1}
+\|N_2(t)\|_{L^1}
\lesssim
(1+t)^{-2}
\left(
\|(\varrho_0,u_0,B_0)\|_{L^1}
+\|(\varrho_0,u_0,B_0)\|_{H^3}
\right).
\end{align}

\medskip
\noindent
\textbf{Step 2. Low-frequency acoustic kernel estimates.}

We now recall the acoustic kernels introduced in
Lemma \ref{Lemma-HallMHD-5.3}. Set
\begin{align*}
r=|\xi|,
\qquad
Q(\xi,t)
=
\frac{e^{\lambda_+(\xi)t}
-e^{\lambda_-(\xi)t}}
{\lambda_+(\xi)-\lambda_-(\xi)}.
\end{align*}
By the definitions of $K_{ij}$, we have
\begin{align}\label{HallMHD-acoustic-kernel-identities}
K_{12}(\xi,t)&=-rQ(\xi,t),
\nonumber\\
K_{21}(\xi,t)&=rQ(\xi,t),
\nonumber\\
K_{22}(\xi,t)&=K_{11}(\xi,t)-\kappa r^2Q(\xi,t),
\end{align}
where $\kappa=2\mu+\nu$.

We claim that, for any $f\in L^1(\mathbb R^3)$
and any smooth angular multiplier
$m\in C^\infty(S^2)$, the following estimates hold:
\begin{align}\label{HallMHD-low-acoustic-kernel-estimates}
\left\|
\mathcal F^{-1}
\left[
\widehat{\varphi}_1 K_{11}
m\left(\frac{\xi}{|\xi|}\right)\widehat f
\right]
\right\|_{L^\infty}
&\lesssim
(1+t)^{-2}\|f\|_{L^1},
\nonumber\\
\left\|
\mathcal F^{-1}
\left[
\widehat{\varphi}_1 rQ
m\left(\frac{\xi}{|\xi|}\right)\widehat f
\right]
\right\|_{L^\infty}
&\lesssim
(1+t)^{-2}\|f\|_{L^1},
\nonumber\\
\left\|
\mathcal F^{-1}
\left[
\widehat{\varphi}_1 K_{22}
m\left(\frac{\xi}{|\xi|}\right)\widehat f
\right]
\right\|_{L^\infty}
&\lesssim
(1+t)^{-2}\|f\|_{L^1}.
\end{align}

Indeed, the first inequality follows directly from
the second estimate in Lemma
\ref{low-Linfty-202512201649} by taking $j=0$
and $|\alpha|=0$, together with the convolution
inequality. For the second inequality, we use the
first estimate in the same lemma with $j=0$
and $|\alpha|=1$, since multiplication by $r$
corresponds to one spatial derivative, up to a
smooth angular multiplier.

Finally, by \eqref{HallMHD-acoustic-kernel-identities},
\begin{align*}
K_{22}=K_{11}-\kappa r^2Q.
\end{align*}
The estimate for the second term follows from the
first inequality in Lemma
\ref{low-Linfty-202512201649} with $j=0$
and $|\alpha|=2$. Its decay rate is
$(1+t)^{-5/2}$, which is stronger than the required
$(1+t)^{-2}$. This proves all the estimates in
\eqref{HallMHD-low-acoustic-kernel-estimates}.

\medskip
\noindent
\textbf{Step 3. Estimate for the nonlinear density component.}

We first consider $\varrho_{N,1}$. By the
Duhamel representation in
\eqref{eq:HallMHD-low-frequency-components}, we have
\begin{align*}
\varrho_{N,1}(t)
=
\mathcal F^{-1}
\left[
\widehat{\varphi}_1(\xi)
\int_0^t
\left(
K_{11}(\xi,t-s)\widehat{N_1}(\xi,s)
+
K_{12}(\xi,t-s)b_2(\xi,s)
\right)\,ds
\right],
\end{align*}
where $b_2$ denotes the longitudinal Fourier
component of $N_2$. In particular, its modulus is
bounded by $|\widehat{N_2}|$.

Applying the kernel estimates
\eqref{HallMHD-low-acoustic-kernel-estimates}
and using the convolution inequality, we obtain
\begin{align*}
\|\varrho_{N,1}(t)\|_{L^\infty}
\lesssim
\int_0^t
(1+t-s)^{-2}
\left(
\|N_1(s)\|_{L^1}
+\|N_2(s)\|_{L^1}
\right)\,ds.
\end{align*}
It then follows from
\eqref{HallMHD-L1-nonlinear-estimate} that
\begin{align*}
\|\varrho_{N,1}(t)\|_{L^\infty}
\lesssim
\left(
\|(\varrho_0,u_0,B_0)\|_{L^1}
+\|(\varrho_0,u_0,B_0)\|_{H^3}
\right)
\int_0^t
(1+t-s)^{-2}(1+s)^{-2}\,ds.
\end{align*}
By Lemma \ref{ele}, taking $a=b=2$, we have
\begin{align*}
\int_0^t
(1+t-s)^{-2}(1+s)^{-2}\,ds
\lesssim
(1+t)^{-2}.
\end{align*}
Consequently, we obtain
\begin{align*}
\|\varrho_{N,1}(t)\|_{L^\infty}
\lesssim
(1+t)^{-2}
\left(
\|(\varrho_0,u_0,B_0)\|_{L^1}
+\|(\varrho_0,u_0,B_0)\|_{H^3}
\right).
\end{align*}

\medskip
\noindent
\textbf{Step 4. Estimate for the curl-free velocity component.}

It remains to estimate $u_{c,N,1}$. Recalling
its Duhamel representation in
\eqref{eq:HallMHD-low-frequency-components}, we have
\begin{align*}
u_{c,N,1}(t)
=
-\mathcal F^{-1}
\left[
\widehat{\varphi}_1(\xi)
\frac{i\xi}{|\xi|}
\int_0^t
\left(
K_{21}(\xi,t-s)\widehat{N_1}(\xi,s)
+
K_{22}(\xi,t-s)b_2(\xi,s)
\right)\,ds
\right].
\end{align*}
Notice that the multiplier $i\xi/|\xi|$ is a smooth
function of the angular variable on $S^2$.
Therefore, the kernel estimates
\eqref{HallMHD-low-acoustic-kernel-estimates}
apply to both terms in the above representation.
In particular, we obtain
\begin{align*}
\|u_{c,N,1}(t)\|_{L^\infty}
\lesssim
\int_0^t
(1+t-s)^{-2}
\left(
\|N_1(s)\|_{L^1}
+\|N_2(s)\|_{L^1}
\right)\,ds.
\end{align*}
Using \eqref{HallMHD-L1-nonlinear-estimate}
and the time-convolution estimate established
in Step 3, we arrive at
\begin{align*}
\|u_{c,N,1}(t)\|_{L^\infty}
\lesssim
(1+t)^{-2}
\left(
\|(\varrho_0,u_0,B_0)\|_{L^1}
+\|(\varrho_0,u_0,B_0)\|_{H^3}
\right).
\end{align*}
This establishes \eqref{HallMHD-low-nonlinear-uc}
and completes the proof.
\end{proof}

Combining the estimates for the linear and nonlinear
contributions, we obtain the desired $L^\infty$-decay
estimates for the low-frequency parts of the density
and the curl-free velocity component.

\begin{Lemma}\label{Lemma-HallMHD-low-total}
There exists a constant $\epsilon>0$ such that if
\begin{align*}
\left\|(\varrho_0,u_0,B_0)\right\|_{H^3}
\leq \epsilon,
\qquad
\left\|(\varrho_0,u_0,B_0)\right\|_{L^1}<\infty,
\end{align*} the following estimates
hold for all $t\geq0$:
\begin{align}
\|\varrho_1(t)\|_{L^\infty}
&\lesssim
(1+t)^{-2}
\left(
\|(\varrho_0,u_0,B_0)\|_{L^1}
+\|(\varrho_0,u_0,B_0)\|_{H^3}
\right),
\label{HallMHD-low-total-density}
\\
\|u_{c,1}(t)\|_{L^\infty}
&\lesssim
(1+t)^{-2}
\left(
\|(\varrho_0,u_0,B_0)\|_{L^1}
+\|(\varrho_0,u_0,B_0)\|_{H^3}
\right).
\label{HallMHD-low-total-uc}
\end{align}
\end{Lemma}

\begin{proof}
Using the decompositions
\begin{align*}
\varrho_1(t)
&= \varrho_{l,1}(t) + \varrho_{N,1}(t), \\
u_{c,1}(t)
&= u_{c,l,1}(t) + u_{c,N,1}(t),
\end{align*}
and applying the triangle inequality, we obtain
\begin{align*}
\|\varrho_1(t)\|_{L^\infty}
&\leq \|\varrho_{l,1}(t)\|_{L^\infty}
    + \|\varrho_{N,1}(t)\|_{L^\infty}, \\
\|u_{c,1}(t)\|_{L^\infty}
&\leq \|u_{c,l,1}(t)\|_{L^\infty}
    + \|u_{c,N,1}(t)\|_{L^\infty}.
\end{align*}
The desired estimates then follow immediately from
Lemmas \ref{Lemma-HallMHD-low-linear} and
\ref{Lemma-HallMHD-low-nonlinear}.
This completes the proof.
\end{proof}

We next investigate the high-frequency component of the solution.
Recall that the frequency localization operator
$P_\infty$ is defined in
\eqref{eq:HallMHD-frequency-projectors}.
We introduce
\begin{align*}
\mathcal U_\infty
=(\varrho_\infty,u_\infty,B_\infty)
:=P_\infty(\varrho,u,B),
\end{align*}
and define
\begin{align*}
N_{j,\infty}:=P_\infty N_j,
\qquad j=1,2,3.
\end{align*}
Applying $P_\infty$ to
\eqref{eq:HallMHD-abstract-system}, we obtain
\begin{align}\label{eq:HallMHD-high-frequency-system}
\left\{
\begin{array}{lll}
\partial_t\varrho_\infty
+\operatorname{div}u_\infty=N_{1,\infty},
\\
\partial_tu_\infty
-\mu\Delta u_\infty
-(\mu+\nu)\nabla\operatorname{div}u_\infty
+\nabla\varrho_\infty=N_{2,\infty},
\\
\partial_tB_\infty-\Delta B_\infty=N_{3,\infty},
\\
\operatorname{div}B_\infty=0,
\\
\left.\mathcal U_\infty\right|_{t=0}
=P_\infty\mathcal U_0.
\end{array}
\right.
\end{align}
According to the definition of $N_3$ in
\eqref{eq:HallMHD-velocity-nonlinearities}, we have
\begin{align*}
N_3=\nabla\times\mathscr G_3,
\qquad
\mathscr G_3
=u\times B
-\frac{(\nabla\times B)\times B}{1+\varrho}.
\end{align*}
We further introduce the high-frequency component
\begin{align*}
\mathscr G_{3,\infty}:=P_\infty\mathscr G_3.
\end{align*}
Since the frequency localization operator $P_\infty$
commutes with spatial derivatives, it follows that
\begin{align*}
N_{3,\infty}
=P_\infty N_3
=P_\infty(\nabla\times\mathscr G_3)
=\nabla\times\mathscr G_{3,\infty}.
\end{align*}
This formulation allows us to retain the curl structure
of the Hall term and will be particularly useful in
deriving the magnetic energy estimate.

We are now in a position to establish the following
high-frequency decay estimate.

\begin{Lemma}\label{Lemma-HallMHD-high-frequency}
There exists a constant $\epsilon>0$ such that if
\begin{align*}
\left\|(\varrho_0,u_0,B_0)\right\|_{H^3}
\leq \epsilon,
\qquad
\left\|(\varrho_0,u_0,B_0)\right\|_{L^1}<\infty,
\end{align*}
then, for $t\geq0$, the corresponding global classical solution
$\mathcal U=(\varrho,u,B)$ satisfies
\begin{align}\label{eq:HallMHD-high-frequency-Linfty}
\|\mathcal U_\infty(t)\|_{L^\infty}
\lesssim
(1+t)^{-2}
\left(
\|(\varrho_0,u_0,B_0)\|_{L^1}
+\|(\varrho_0,u_0,B_0)\|_{H^3}
\right).
\end{align}
\end{Lemma}

\begin{proof}
We divide the proof into several steps.

\medskip
\noindent
\textbf{Step 1. Construction of the high-frequency energy functional.}

We first introduce the energy functional
$\mathcal E[\mathcal U_\infty]$ and the corresponding
dissipation functional $\mathcal D[\mathcal U_\infty]$:
\begin{align}\label{eq:HallMHD-high-frequency-energy}
\mathcal E[\mathcal U_\infty]
=
\sum_{|\alpha|\leq2}
\left(
\|\partial_x^\alpha\varrho_\infty\|_{L^2}^2
+\|\partial_x^\alpha u_\infty\|_{L^2}^2
+\|\partial_x^\alpha B_\infty\|_{L^2}^2
\right)
+
2\eta
\sum_{|\alpha|\leq1}
\left(
\nabla\partial_x^\alpha\varrho_\infty,
\partial_x^\alpha u_\infty
\right),
\end{align}
and
\begin{align}\label{eq:HallMHD-high-frequency-dissipation}
\mathcal D[\mathcal U_\infty]
=
\|\nabla u_\infty\|_{H^2}^2
+\|\nabla B_\infty\|_{H^2}^2
+\|\nabla\varrho_\infty\|_{H^1}^2,
\end{align}
where $\eta>0$ is a sufficiently small constant
to be determined later.
By the Cauchy--Schwarz inequality, we have
\begin{align*}
\left|
\sum_{|\alpha|\leq1}
\left(
\nabla\partial_x^\alpha\varrho_\infty,
\partial_x^\alpha u_\infty
\right)
\right|
\lesssim
\|\mathcal U_\infty\|_{H^2}^2.
\end{align*}
Consequently, if $\eta>0$ is sufficiently small, there exist positive constants $d_1$ and $d_2$ such that
\begin{align}\label{eq:HallMHD-high-frequency-energy-equivalence}
d_1\|\mathcal U_\infty\|_{H^2}^2
\leq
\mathcal E[\mathcal U_\infty]
\leq
d_2\|\mathcal U_\infty\|_{H^2}^2.
\end{align}
We next derive the basic energy inequality.
Applying $\partial_x^\alpha$ to the first equation
of \eqref{eq:HallMHD-high-frequency-system} and
taking the $L^2$ inner product with
$\partial_x^\alpha\varrho_\infty$, we obtain
\begin{align}\label{eq:HallMHD-high-frequency-basic-1}
\frac12\frac{\mathrm d}{\mathrm dt}
\|\partial_x^\alpha\varrho_\infty\|_{L^2}^2
-
\left(
\partial_x^\alpha u_\infty,
\nabla\partial_x^\alpha\varrho_\infty
\right)
=
\left(
\partial_x^\alpha N_{1,\infty},
\partial_x^\alpha\varrho_\infty
\right).
\end{align}
Similarly, applying $\partial_x^\alpha$ to the
second equation of \eqref{eq:HallMHD-high-frequency-system},
multiplying both sides by $\partial_x^\alpha u_\infty$,
and integrating over $\mathbb R^3$, we obtain
\begin{align}\label{eq:HallMHD-high-frequency-basic-2}
\frac12\frac{\mathrm d}{\mathrm dt}
\|\partial_x^\alpha u_\infty\|_{L^2}^2
+\mu\|\nabla\partial_x^\alpha u_\infty\|_{L^2}^2
+(\mu+\nu)
\|\operatorname{div}\partial_x^\alpha u_\infty\|_{L^2}^2
+
\left(
\partial_x^\alpha u_\infty,
\nabla\partial_x^\alpha\varrho_\infty
\right)
=
\left(
\partial_x^\alpha u_\infty,
\partial_x^\alpha N_{2,\infty}
\right).
\end{align}
For the magnetic equation, recalling that
$N_{3,\infty}=\nabla\times\mathscr G_{3,\infty}$,
we apply $\partial_x^\alpha$ to the third equation
of \eqref{eq:HallMHD-high-frequency-system},
multiply both sides by $\partial_x^\alpha B_\infty$,
and integrate over $\mathbb R^3$.
Using the identity
\begin{align*}
(\nabla\times F,G)
=(F,\nabla\times G),
\end{align*}
we obtain
\begin{align}\label{eq:HallMHD-high-frequency-basic-3}
\frac12\frac{\mathrm d}{\mathrm dt}
\|\partial_x^\alpha B_\infty\|_{L^2}^2
+\|\nabla\partial_x^\alpha B_\infty\|_{L^2}^2
=
\left(
\partial_x^\alpha\mathscr G_{3,\infty},
\nabla\times\partial_x^\alpha B_\infty
\right).
\end{align}
Adding \eqref{eq:HallMHD-high-frequency-basic-1}-\eqref{eq:HallMHD-high-frequency-basic-3}
for all multi-indices $\alpha$ with $|\alpha|\leq2$,
and using the cancellation of the pressure terms,
we arrive at
\begin{align}\label{eq:HallMHD-high-frequency-basic-energy}
&\frac12\frac{\mathrm d}{\mathrm dt}
\sum_{|\alpha|\leq2}
\left(
\|\partial_x^\alpha\varrho_\infty\|_{L^2}^2
+\|\partial_x^\alpha u_\infty\|_{L^2}^2
+\|\partial_x^\alpha B_\infty\|_{L^2}^2
\right)
+
\mu\|\nabla u_\infty\|_{H^2}^2
+(\mu+\nu)\|\operatorname{div}u_\infty\|_{H^2}^2
+\|\nabla B_\infty\|_{H^2}^2
\nonumber\\
&\leq
\sum_{|\alpha|\leq2}
\left[
\left|
\left(
\partial_x^\alpha N_{1,\infty},
\partial_x^\alpha\varrho_\infty
\right)
\right|
+
\left|
\left(
\partial_x^\alpha u_\infty,
\partial_x^\alpha N_{2,\infty}
\right)
\right|
\right.
\left.
+
\left|
\left(
\partial_x^\alpha\mathscr G_{3,\infty},
\nabla\times\partial_x^\alpha B_\infty
\right)
\right|
\right].
\end{align}

The above energy estimate provides dissipation for the
velocity and magnetic field, but does not directly yield
the dissipation of the density. To recover the missing
dissipation, we further exploit the coupling between
the density and velocity equations.

For this purpose, applying $\nabla\partial_x^\alpha$
to the first equation and $\partial_x^\alpha$ to the
second equation of
\eqref{eq:HallMHD-high-frequency-system},
respectively, and taking the $L^2$ inner products
of the resulting equations with
$\partial_x^\alpha u_\infty$ and
$\nabla\partial_x^\alpha\varrho_\infty$,
respectively, we obtain
\begin{align}\label{eq:HallMHD-high-frequency-cross}
&\frac{\mathrm d}{\mathrm dt}
\left(
\nabla\partial_x^\alpha\varrho_\infty,
\partial_x^\alpha u_\infty
\right)
+\|\nabla\partial_x^\alpha\varrho_\infty\|_{L^2}^2
\nonumber\\
&=
\|\operatorname{div}\partial_x^\alpha u_\infty\|_{L^2}^2
+\mu
\left(
\nabla\partial_x^\alpha\varrho_\infty,
\Delta\partial_x^\alpha u_\infty
\right)
\nonumber\\
&\quad+
(\mu+\nu)
\left(
\nabla\partial_x^\alpha\varrho_\infty,
\nabla\operatorname{div}\partial_x^\alpha u_\infty
\right)
\nonumber\\
&\quad+
\left(
\nabla\partial_x^\alpha N_{1,\infty},
\partial_x^\alpha u_\infty
\right)
+
\left(
\nabla\partial_x^\alpha\varrho_\infty,
\partial_x^\alpha N_{2,\infty}
\right),
\end{align}
for all multi-indices $\alpha$ satisfying $|\alpha|\leq1$.

We next estimate the two viscous terms on the
right-hand side. By the Cauchy--Schwarz and
Young inequalities, together with
\[
\|\Delta\partial_x^\alpha u_\infty\|_{L^2}
+\|\nabla\operatorname{div}\partial_x^\alpha
u_\infty\|_{L^2}
\lesssim
\|\nabla^2\partial_x^\alpha u_\infty\|_{L^2},
\]
we obtain
\begin{align*}
\mu
\left|
\left(
\nabla\partial_x^\alpha\varrho_\infty,
\Delta\partial_x^\alpha u_\infty
\right)
\right|
+
(\mu+\nu)
\left|
\left(
\nabla\partial_x^\alpha\varrho_\infty,
\nabla\operatorname{div}\partial_x^\alpha u_\infty
\right)
\right|
\leq
\frac14
\|\nabla\partial_x^\alpha\varrho_\infty\|_{L^2}^2
+
C\|\nabla^2\partial_x^\alpha u_\infty\|_{L^2}^2.
\end{align*}
Here, $C>0$ is a constant depending on the
viscosity coefficients $\mu$ and $\nu$.

Multiplying \eqref{eq:HallMHD-high-frequency-cross}
by $\eta$, summing over all multi-indices $\alpha$
with $|\alpha|\leq1$, and adding the resulting
inequality to
\eqref{eq:HallMHD-high-frequency-basic-energy},
we obtain, by choosing $\eta>0$ sufficiently small,
\begin{align}\label{eq:HallMHD-high-frequency-energy-inequality}
\frac{\mathrm d}{\mathrm dt}
\mathcal E[\mathcal U_\infty]
+c_0\mathcal D[\mathcal U_\infty]
\lesssim
\mathfrak R_\infty,
\end{align}
where $c_0>0$ is independent of time, and
\begin{align*}
\mathcal E[\mathcal U_\infty]
=&
\frac12
\sum_{|\alpha|\leq2}
\left(
\|\partial_x^\alpha\varrho_\infty\|_{L^2}^2
+\|\partial_x^\alpha u_\infty\|_{L^2}^2
+\|\partial_x^\alpha B_\infty\|_{L^2}^2
\right)
+
\eta\sum_{|\alpha|\leq1}
\left(
\nabla\partial_x^\alpha\varrho_\infty,
\partial_x^\alpha u_\infty
\right),
\\
\mathcal D[\mathcal U_\infty]
={}&
\|\nabla\varrho_\infty\|_{H^1}^2
+\|\nabla u_\infty\|_{H^2}^2
+\|\nabla B_\infty\|_{H^2}^2.
\end{align*}
Moreover, the energy functional is equivalent to the square of
the $H^2$-norm of $\mathcal U_\infty$ for
sufficiently small $\eta>0$.

Here, the remainder term $\mathfrak R_\infty$
is given by
\begin{align}\label{eq:HallMHD-high-frequency-remainder}
\mathfrak R_\infty
=&
\sum_{|\alpha|\leq2}
\left|
\left(
\partial_x^\alpha N_{1,\infty},
\partial_x^\alpha\varrho_\infty
\right)
\right|
+
\sum_{|\alpha|\leq2}
\left|
\left(
\partial_x^\alpha u_\infty,
\partial_x^\alpha N_{2,\infty}
\right)
\right|
\nonumber\\
&+
\sum_{|\alpha|\leq2}
\left|
\left(
\partial_x^\alpha\mathscr G_{3,\infty},
\nabla\times\partial_x^\alpha B_\infty
\right)
\right|
+
\eta\sum_{|\alpha|\leq1}
\left|
\left(
\nabla\partial_x^\alpha N_{1,\infty},
\partial_x^\alpha u_\infty
\right)
\right|
+
\eta\sum_{|\alpha|\leq1}
\left|
\left(
\nabla\partial_x^\alpha\varrho_\infty,
\partial_x^\alpha N_{2,\infty}
\right)
\right|.
\end{align}

\medskip
\noindent
\textbf{Step 2. Estimate of the nonlinear energy remainder $\mathfrak R_\infty$.}

We now estimate the nonlinear energy remainder
$\mathfrak R_\infty$ defined in
\eqref{eq:HallMHD-high-frequency-remainder}.
More precisely, we shall show that
\begin{align*}
\mathfrak R_\infty
\lesssim
\epsilon_0\mathcal D[\mathcal U_\infty]
+
(1+t)^{-4}
\left(
\|(\varrho_0,u_0,B_0)\|_{L^1}
+
\|(\varrho_0,u_0,B_0)\|_{H^3}
\right)^2.
\end{align*}

We first estimate the term involving $N_{1,\infty}$.
By the Cauchy--Schwarz inequality and Young's inequality,
we have
\begin{align*}
&
\sum_{|\alpha|\leq2}
\left|
\left(
\partial_x^\alpha N_{1,\infty},
\partial_x^\alpha\varrho_\infty
\right)
\right|
\\
&\lesssim
\left(
\sum_{|\alpha|\leq2}
\|\partial_x^\alpha N_{1,\infty}\|_{L^2}
\right)
\left(
\sum_{|\alpha|\leq2}
\|\partial_x^\alpha\varrho_\infty\|_{L^2}
\right)
\\
&\lesssim
\epsilon_0
\sum_{|\alpha|\leq2}
\|\partial_x^\alpha\varrho_\infty\|_{L^2}^2
+
C_{\epsilon_0}
\sum_{|\alpha|\leq2}
\|\partial_x^\alpha N_{1,\infty}\|_{L^2}^2
\\
&\lesssim
\epsilon_0
\|\nabla\varrho_\infty\|_{H^1}^2
+
C_{\epsilon_0}
\|\nabla^2N_{1,\infty}\|_{L^2}^2
\\
&\lesssim
\epsilon_0
\|\nabla\varrho_\infty\|_{H^1}^2
+
C_{\epsilon_0}
\|\nabla^2N_1\|_{L^2}^2
\\
&\lesssim
\epsilon_0
\|\nabla\varrho_\infty\|_{H^1}^2
+
C_{\epsilon_0}
\|\nabla^3(\varrho u)\|_{L^2}^2
\\
&\lesssim
\epsilon_0
\|\nabla\varrho_\infty\|_{H^1}^2
+
C_{\epsilon_0}
\|\nabla^3\varrho\|_{L^2}^2
\|u\|_{L^\infty}^2
+
C_{\epsilon_0}
\|\nabla^3u\|_{L^2}^2
\|\varrho\|_{L^\infty}^2
\\
&\lesssim
\epsilon_0
\|\nabla\varrho_\infty\|_{H^1}^2
+
C_{\epsilon_0}
(1+t)^{\left(-\frac34-\frac22\right)\times2}
(1+t)^{-\frac32\times2}
\left(
\|(\varrho_0,u_0,B_0)\|_{L^1}
+
\|(\varrho_0,u_0,B_0)\|_{H^3}
\right)^4
\\
&\lesssim
\epsilon_0
\|\nabla\varrho_\infty\|_{H^1}^2
+
C_{\epsilon_0}
(1+t)^{-\frac{13}{2}}
\left(
\|(\varrho_0,u_0,B_0)\|_{L^1}
+
\|(\varrho_0,u_0,B_0)\|_{H^3}
\right)^4
\\
&\lesssim
\epsilon_0
\|\nabla\varrho_\infty\|_{H^1}^2
+
C_{\epsilon_0}
(1+t)^{-4}
\left(
\|(\varrho_0,u_0,B_0)\|_{L^1}
+
\|(\varrho_0,u_0,B_0)\|_{H^3}
\right)^2
\\
&\lesssim
\epsilon_0\mathcal D[\mathcal U_\infty]
+
C_{\epsilon_0}
(1+t)^{-4}
\left(
\|(\varrho_0,u_0,B_0)\|_{L^1}
+
\|(\varrho_0,u_0,B_0)\|_{H^3}
\right)^2.
\end{align*}
Here, we have used the high-frequency Poincar\'e
inequality, the boundedness of $P_\infty$ on $L^2$,
the identity $N_1=-\operatorname{div}(\varrho u)$,
and the product estimate in Lemma
\ref{product-202601050837}. The remaining terms in $\mathfrak R_\infty$
can be estimated in a similar manner by using
the product and commutator estimates in
Lemma \ref{product-202601050837}, together with
the previously established decay estimates. Consequently, we obtain
\begin{align*}
\mathfrak R_\infty
\lesssim
\epsilon_0\mathcal D[\mathcal U_\infty]
+
C_{\epsilon_0}
(1+t)^{-4}
\left(
\|(\varrho_0,u_0,B_0)\|_{L^1}
+
\|(\varrho_0,u_0,B_0)\|_{H^3}
\right)^2.
\end{align*}

Substituting the above estimate into
\eqref{eq:HallMHD-high-frequency-energy-inequality},
and choosing $\epsilon_0$ and $\eta_1$
sufficiently small, we obtain
\begin{align}\label{eq:HallMHD-high-frequency-differential}
\frac{\mathrm d}{\mathrm dt}
\mathcal E[\mathcal U_\infty]
+c_1\mathcal D[\mathcal U_\infty]
\lesssim
(1+t)^{-4}
\left(
\|(\varrho_0,u_0,B_0)\|_{L^1}
+
\|(\varrho_0,u_0,B_0)\|_{H^3}
\right)^2,
\end{align}
where $c_1>0$ is independent of time.

\medskip
\noindent
\textbf{Step 3. Closing the energy estimate and obtaining the $L^\infty$-decay.}

By the high-frequency Poincar\'e inequality
,
we have
\begin{align*}
\|\mathcal U_\infty\|_{H^2}^2
\lesssim
\mathcal D[\mathcal U_\infty].
\end{align*}
Combining this estimate with
\eqref{eq:HallMHD-high-frequency-energy-equivalence},
we deduce that
\begin{align*}
\mathcal E[\mathcal U_\infty]
\lesssim
\mathcal D[\mathcal U_\infty].
\end{align*}
Hence, \eqref{eq:HallMHD-high-frequency-differential}
implies
\begin{align}\label{eq:HallMHD-high-frequency-closed}
\frac{\mathrm d}{\mathrm dt}
\mathcal E[\mathcal U_\infty]
+c_2\mathcal E[\mathcal U_\infty]
\lesssim
(1+t)^{-4}
\left(
\|(\varrho_0,u_0,B_0)\|_{L^1}
+\|(\varrho_0,u_0,B_0)\|_{H^3}
\right)^2,
\end{align}
where $c_2>0$ is independent of time.

Applying the integrating-factor method to
\eqref{eq:HallMHD-high-frequency-closed}, we obtain
\begin{align*}
\mathcal E[\mathcal U_\infty](t)
\lesssim
e^{-c_2t}\mathcal E[\mathcal U_\infty](0)
+
\left(
\|(\varrho_0,u_0,B_0)\|_{L^1}
+\|(\varrho_0,u_0,B_0)\|_{H^3}
\right)^2
\int_0^t
e^{-c_2(t-s)}(1+s)^{-4}\,ds.
\end{align*}
We claim that
\begin{align*}
\int_0^t
e^{-c_2(t-s)}(1+s)^{-4}\,ds
\lesssim
(1+t)^{-4}.
\end{align*}
Indeed, splitting the integral into
$[0,t/2]$ and $[t/2,t]$, we have
\begin{align*}
\int_0^{t/2}
e^{-c_2(t-s)}(1+s)^{-4}\,ds
\leq
e^{-\frac{c_2t}{2}}
\int_0^{t/2}(1+s)^{-4}\,ds
\lesssim
(1+t)^{-4},
\end{align*}
while
\begin{align*}
\int_{t/2}^t
e^{-c_2(t-s)}(1+s)^{-4}\,ds
\lesssim
(1+t)^{-4}
\int_{t/2}^t e^{-c_2(t-s)}\,ds
\lesssim
(1+t)^{-4}.
\end{align*}
Moreover, by the energy equivalence and the
boundedness of $P_\infty$ on $H^2$, we have
\begin{align*}
\mathcal E[\mathcal U_\infty](0)
\lesssim
\|\mathcal U_0\|_{H^2}^2
\lesssim
\left(
\|(\varrho_0,u_0,B_0)\|_{L^1}
+\|(\varrho_0,u_0,B_0)\|_{H^3}
\right)^2.
\end{align*}
Therefore,
\begin{align}\label{eq:HallMHD-high-frequency-energy-decay}
\mathcal E[\mathcal U_\infty](t)
\lesssim
(1+t)^{-4}
\left(
\|(\varrho_0,u_0,B_0)\|_{L^1}
+\|(\varrho_0,u_0,B_0)\|_{H^3}
\right)^2.
\end{align}

Finally, using the Sobolev embedding
$H^2(\mathbb R^3)\hookrightarrow L^\infty(\mathbb R^3)$
and \eqref{eq:HallMHD-high-frequency-energy-equivalence},
we arrive at
\begin{align*}
\|\mathcal U_\infty(t)\|_{L^\infty}
\lesssim
\|\mathcal U_\infty(t)\|_{H^2}
\lesssim
\mathcal E[\mathcal U_\infty](t)^{\frac12}
\lesssim
(1+t)^{-2}
\left(
\|(\varrho_0,u_0,B_0)\|_{L^1}
+\|(\varrho_0,u_0,B_0)\|_{H^3}
\right).
\end{align*}
This completes the proof of Lemma
\ref{Lemma-HallMHD-high-frequency}.
\end{proof}

\begin{Remark}\label{rem:alternative-high-frequency-decay}
The high-frequency decay rate in Lemma~\ref{Lemma-HallMHD-high-frequency}
also follows from the highest-order derivative estimate of Sun and Chen.
Indeed, since $\mathcal U_0\in L^1\cap H^3$, the Hardy--Littlewood--Sobolev
inequality and interpolation give
\begin{align*}
\|\mathcal U_0\|_{\dot H^{-1}}
&\lesssim \|\mathcal U_0\|_{L^{6/5}}
\leq \|\mathcal U_0\|_{L^1}^{2/3}\|\mathcal U_0\|_{L^2}^{1/3}.
\end{align*}
Thus, taking $M=3$ and $\alpha=1$ in \cite[Theorem~1.3]{Sun-Chen2024}
for the system without Coulomb force, we obtain
\begin{align*}
\|\nabla^3\mathcal U(t)\|_{L^2}
&\leq C_{\mathcal U_0}(1+t)^{-2},
\end{align*}
where $C_{\mathcal U_0}$ is independent of $t$.

Since the symbol of $P_\infty$ vanishes for $|\xi|\leq M_1/2$,
Plancherel's theorem yields
\begin{align*}
\|\mathcal U_\infty(t)\|_{H^2}
&=\|P_\infty\mathcal U(t)\|_{H^2}
\lesssim \|\nabla^3\mathcal U(t)\|_{L^2}.
\end{align*}
The Sobolev embedding $H^2(\mathbb R^3)\hookrightarrow L^\infty(\mathbb R^3)$
therefore gives
\begin{align*}
\|\mathcal U_\infty(t)\|_{L^\infty}
&\lesssim \|\mathcal U_\infty(t)\|_{H^2}
\leq C_{\mathcal U_0}(1+t)^{-2}.
\end{align*}
A related observation is due to Sun, Guo, and Wang
\cite{Sun-Guo-Wang2022}. Their Theorem~1.1 establishes the
$L^2$ decay estimates for spatial derivatives of orders $k=0,1,2$
in the $H^2$ setting. In the discussion following (1.3) on p.~2,
they also note that their argument extends to $k=3$ for $H^3$ data.
For the density and velocity, the extension they describe gives
\begin{align*}
\|\nabla^3(\varrho,u)(t)\|_{L^2}
&\leq C(1+t)^{-9/4}.
\end{align*}
Together with the third-order estimate for $B$ in
\cite[Theorem~1.3]{Gao-Yao2016}, this would yield the stronger
high-frequency rate $(1+t)^{-9/4}$ by the same cutoff argument.
The rate $(1+t)^{-2}$ required in
Lemma~\ref{Lemma-HallMHD-high-frequency} already follows from
\cite[Theorem~1.3]{Sun-Chen2024}.
\end{Remark}

We first investigate the divergence-free velocity component
and the magnetic field. A key observation is that, after
applying the Helmholtz projection, the equation for the
divergence-free velocity component takes the form of a
forced heat equation, while the magnetic equation is
already in this form. Consequently, their
$L^\infty$-decay estimates can be derived directly from
the heat semigroup, without resorting to an additional
low- and high-frequency decomposition.

Applying the Helmholtz projection $\mathcal P$ to the
velocity equation in \eqref{eq:HallMHD-abstract-system},
and recalling that $\mathcal P$ annihilates gradient fields
and commutes with spatial derivatives, we obtain
\begin{align}\label{eq:HallMHD-solenoidal-heat-equation}
\partial_tu_s-\mu\Delta u_s
=\mathcal P N_2,
\qquad
\operatorname{div}u_s=0,
\end{align}
where $u_s=\mathcal Pu$ denotes the divergence-free
component of the velocity field.

On the other hand, by the definition of $N_3$ in
\eqref{eq:HallMHD-velocity-nonlinearities}, the magnetic
equation can be written as
\begin{align}\label{eq:HallMHD-magnetic-heat-equation}
\partial_tB-\Delta B=N_3,
\qquad
\operatorname{div}B=0,
\end{align}
with
\begin{align*}
N_3
=
\nabla\times\left(
u\times B
-\frac{(\nabla\times B)\times B}{1+\varrho}
\right).
\end{align*}

We first recall some heat-kernel estimates that will
be used repeatedly in the sequel. For any fixed
$a>0$, $\tau>0$, and $f\in L^1(\mathbb R^3)
\cap L^2(\mathbb R^3)$, we have
\begin{align}\label{eq:HallMHD-full-heat-kernel}
\|e^{a\tau\Delta}\mathcal P f\|_{L^\infty}
&\lesssim
\tau^{-\frac32}\|f\|_{L^1},
\nonumber\\
\|e^{a\tau\Delta}\mathcal P f\|_{L^\infty}
&\lesssim
\tau^{-\frac34}\|f\|_{L^2},
\nonumber\\
\|e^{\tau\Delta}f\|_{L^\infty}
&\lesssim
\tau^{-\frac32}\|f\|_{L^1},
\nonumber\\
\|e^{\tau\Delta}f\|_{L^\infty}
&\lesssim
\tau^{-\frac34}\|f\|_{L^2}.
\end{align}
Here, the implicit constants in the first two
inequalities may depend on $a$.

To establish the first two estimates, we observe
that the Fourier symbol of the Helmholtz projection
$\mathcal P$ is given by
\[
\widehat{\mathcal P}(\xi)
=
I-\frac{\xi\otimes\xi}{|\xi|^2},
\qquad \xi\neq0.
\]
Consequently, the operator $e^{a\tau\Delta}\mathcal P$
is represented by convolution with a matrix-valued
kernel $K_a(x,\tau)$. By the scaling properties of
the heat semigroup, this kernel satisfies
\[
K_a(x,\tau)
=
(a\tau)^{-\frac32}
K_1\left(\frac{x}{\sqrt{a\tau}}\right),
\]
where $K_1$ denotes the convolution kernel at unit
time. Moreover, since its Fourier transform is
\[
\widehat K_1(\xi)
=
e^{-|\xi|^2}
\left(
I-\frac{\xi\otimes\xi}{|\xi|^2}
\right),
\]
we have
\[
K_1\in L^\infty(\mathbb R^3)
\cap L^2(\mathbb R^3).
\]
It follows from the above scaling relation that
\[
\|K_a(\cdot,\tau)\|_{L^\infty}
\lesssim
\tau^{-\frac32},
\qquad
\|K_a(\cdot,\tau)\|_{L^2}
\lesssim
\tau^{-\frac34}.
\]
Therefore, Young's convolution inequality yields
\begin{align*}
\|e^{a\tau\Delta}\mathcal P f\|_{L^\infty}
\lesssim
\|K_a(\cdot,\tau)\|_{L^\infty}
\|f\|_{L^1}
\lesssim
\tau^{-\frac32}\|f\|_{L^1},
\end{align*}
and
\begin{align*}
\|e^{a\tau\Delta}\mathcal P f\|_{L^\infty}
\lesssim
\|K_a(\cdot,\tau)\|_{L^2}
\|f\|_{L^2}
\lesssim
\tau^{-\frac34}\|f\|_{L^2}.
\end{align*}

The last two inequalities in
\eqref{eq:HallMHD-full-heat-kernel}
follow directly from the standard heat-kernel
estimates in $\mathbb R^3$. Indeed, the heat kernel
\[
G(\tau,x)
=
(4\pi\tau)^{-\frac32}
\exp\left(-\frac{|x|^2}{4\tau}\right)
\]
satisfies
\[
\|G(\tau,\cdot)\|_{L^\infty}
\lesssim\tau^{-\frac32},
\qquad
\|G(\tau,\cdot)\|_{L^2}
\lesssim\tau^{-\frac34}.
\]
Applying Young's convolution inequality once again,
we obtain
\begin{align*}
\|e^{\tau\Delta}f\|_{L^\infty}
&\lesssim
\|G(\tau,\cdot)\|_{L^\infty}
\|f\|_{L^1}
\lesssim
\tau^{-\frac32}\|f\|_{L^1},
\\
\|e^{\tau\Delta}f\|_{L^\infty}
&\lesssim
\|G(\tau,\cdot)\|_{L^2}
\|f\|_{L^2}
\lesssim
\tau^{-\frac34}\|f\|_{L^2}.
\end{align*}
This completes the proof of
\eqref{eq:HallMHD-full-heat-kernel}.

We next establish suitable decay estimates for the
nonlinear terms $N_2$ and $N_3$. Throughout the
following estimates, we repeatedly use the
$L^2$-decay estimates provided by
Lemma \ref{Proposition-HallMHD-L2}. More
precisely, we have
\begin{align}\label{eq:HallMHD-solenoidal-L2-decay}
\|\nabla^k(\varrho,u)(t)\|_{L^2}
&\lesssim
(1+t)^{-\frac34-\frac{k}{2}}
\left(
\|(\varrho_0,u_0,B_0)\|_{L^1}
+\|(\varrho_0,u_0,B_0)\|_{H^3}
\right),
\qquad k=0,1,2,
\nonumber\\
\|\nabla^kB(t)\|_{L^2}
&\lesssim
(1+t)^{-\frac34-\frac{k}{2}}
\left(
\|(\varrho_0,u_0,B_0)\|_{L^1}
+\|(\varrho_0,u_0,B_0)\|_{H^3}
\right),
\qquad k=0,1,2,3.
\end{align}

By the Gagliardo-Nirenberg inequality in Lemma \ref{A1-N-202512221945}, we obtain, for each $f\in\{\varrho,u,B\}$,
\begin{align}\label{eq:HallMHD-global-Linfty-preliminary}
\|f(t)\|_{L^\infty}
\lesssim
\|f(t)\|_{L^2}^{\frac14}
\|\nabla^2f(t)\|_{L^2}^{\frac34}
\lesssim
(1+t)^{-\frac32}
\left(
\|(\varrho_0,u_0,B_0)\|_{L^1}
+\|(\varrho_0,u_0,B_0)\|_{H^3}
\right).
\end{align}
Similarly, applying the Gagliardo-Nirenberg
inequality in Lemma \ref{A1-N-202512221945} to
$\nabla B$ and using the corresponding $L^2$-decay
estimates, we obtain
\begin{align}\label{eq:HallMHD-gradient-B-Linfty}
\|\nabla B(t)\|_{L^\infty}
\lesssim
\|\nabla B(t)\|_{L^2}^{\frac14}
\|\nabla^3B(t)\|_{L^2}^{\frac34}
\lesssim
(1+t)^{-2}
\left(
\|(\varrho_0,u_0,B_0)\|_{L^1}
+\|(\varrho_0,u_0,B_0)\|_{H^3}
\right).
\end{align}

We first derive the $L^1$ and $L^2$ estimates
for $N_2$. Recalling its definition in
\eqref{eq:HallMHD-velocity-nonlinearities}, we have
\begin{align*}
N_2=-u\cdot\nabla u
+\mu\left(\frac{1}{1+\varrho}-1\right)\Delta u
+(\mu+\nu)\left(\frac{1}{1+\varrho}-1\right)
\nabla\operatorname{div}u
+\left(1-\frac{P'(1+\varrho)}{1+\varrho}\right)
\nabla\varrho
+\frac{(\nabla\times B)\times B}{1+\varrho}.
\end{align*}
Since $P'(1)=1$ and the density fluctuation
$\varrho$ is sufficiently small, the smoothness
of the pressure function yields
\begin{align*}
\left|\frac{1}{1+\varrho}-1\right|
+
\left|1-\frac{P'(1+\varrho)}{1+\varrho}\right|
\lesssim |\varrho|,
\qquad
\left|\frac{1}{1+\varrho}\right|\lesssim1.
\end{align*}
It follows from H\"older's inequality that
\begin{align*}
\|N_2(t)\|_{L^1}
\lesssim{}&
\|u(t)\|_{L^2}\|\nabla u(t)\|_{L^2}
+\|\varrho(t)\|_{L^2}\|\nabla^2u(t)\|_{L^2}
\\
&+\|\varrho(t)\|_{L^2}\|\nabla\varrho(t)\|_{L^2}
+\|B(t)\|_{L^2}\|\nabla B(t)\|_{L^2}.
\end{align*}
Consequently, we obtain
\begin{align}\label{eq:HallMHD-N2-L1-estimate}
\|N_2(t)\|_{L^1}
\lesssim
(1+t)^{-2}
\left(
\|(\varrho_0,u_0,B_0)\|_{L^1}
+\|(\varrho_0,u_0,B_0)\|_{H^3}
\right).
\end{align}
Next, using the $L^\infty$-decay estimate
\eqref{eq:HallMHD-global-Linfty-preliminary}
and H\"older's inequality, we obtain
\begin{align*}
\|N_2(t)\|_{L^2}
\lesssim{}&
\|u(t)\|_{L^\infty}\|\nabla u(t)\|_{L^2}
+\|\varrho(t)\|_{L^\infty}
\|\nabla^2u(t)\|_{L^2}
\\
&+\|\varrho(t)\|_{L^\infty}
\|\nabla\varrho(t)\|_{L^2}
+\|B(t)\|_{L^\infty}
\|\nabla B(t)\|_{L^2}.
\end{align*}
Therefore, by virtue of
\eqref{eq:HallMHD-solenoidal-L2-decay} and
\eqref{eq:HallMHD-global-Linfty-preliminary},
we deduce that
\begin{align}\label{eq:HallMHD-N2-L2-estimate}
\|N_2(t)\|_{L^2}
\lesssim
(1+t)^{-\frac{11}{4}}
\left(
\|(\varrho_0,u_0,B_0)\|_{L^1}
+\|(\varrho_0,u_0,B_0)\|_{H^3}
\right).
\end{align}

We now estimate the nonlinear term $N_3$. We first
consider the ideal part of $N_3$. Using
$\operatorname{div}B=0$ and the identity
\[
\nabla\times(u\times B)
=
(B\cdot\nabla)u
-(u\cdot\nabla)B
-B\operatorname{div}u,
\]
we obtain
\begin{align*}
\|\nabla\times(u\times B)(t)\|_{L^1}
&\lesssim
\|B(t)\|_{L^2}\|\nabla u(t)\|_{L^2}
+\|u(t)\|_{L^2}\|\nabla B(t)\|_{L^2}
\\
&\lesssim
(1+t)^{-2}
\left(
\|(\varrho_0,u_0,B_0)\|_{L^1}
+\|(\varrho_0,u_0,B_0)\|_{H^3}
\right).
\end{align*}
Similarly, by H\"older's inequality and
\eqref{eq:HallMHD-global-Linfty-preliminary}, we have
\begin{align*}
\|\nabla\times(u\times B)(t)\|_{L^2}
&\lesssim
\|B(t)\|_{L^\infty}\|\nabla u(t)\|_{L^2}
+\|u(t)\|_{L^\infty}\|\nabla B(t)\|_{L^2}
\\
&\lesssim
(1+t)^{-\frac{11}{4}}
\left(
\|(\varrho_0,u_0,B_0)\|_{L^1}
+\|(\varrho_0,u_0,B_0)\|_{H^3}
\right).
\end{align*}
We next consider the Hall contribution. By the
product rule, the boundedness of $(1+\varrho)^{-1}$,
and the condition $\operatorname{div}B=0$, we obtain
\begin{align*}
\left\|
\nabla\times
\left(
\frac{(\nabla\times B)\times B}{1+\varrho}
\right)(t)
\right\|_{L^1}
&\lesssim
\|B(t)\|_{L^2}\|\nabla^2B(t)\|_{L^2}
+\|\nabla B(t)\|_{L^2}^2
+
\|B(t)\|_{L^\infty}
\|\nabla\varrho(t)\|_{L^2}
\|\nabla B(t)\|_{L^2}
\\
&\lesssim
(1+t)^{-\frac52}
\left(
\|(\varrho_0,u_0,B_0)\|_{L^1}
+\|(\varrho_0,u_0,B_0)\|_{H^3}
\right).
\end{align*}
For the $L^2$-estimate, similarly, we have
\begin{align*}
\left\|
\nabla\times
\left(
\frac{(\nabla\times B)\times B}{1+\varrho}
\right)(t)
\right\|_{L^2}
&\lesssim
\|B(t)\|_{L^\infty}
\|\nabla^2B(t)\|_{L^2}
+\|\nabla B(t)\|_{L^\infty}
\|\nabla B(t)\|_{L^2}
+
\|B(t)\|_{L^\infty}
\|\nabla\varrho(t)\|_{L^2}
\|\nabla B(t)\|_{L^\infty}
\\
&\lesssim
(1+t)^{-\frac{13}{4}}
\left(
\|(\varrho_0,u_0,B_0)\|_{L^1}
+\|(\varrho_0,u_0,B_0)\|_{H^3}
\right).
\end{align*}

Combining the estimates for the ideal and Hall
contributions, and using the smallness assumption
on the initial data, we conclude that
\begin{align}\label{eq:HallMHD-N3-L1-L2-new1}
\|N_3(t)\|_{L^1}
&\lesssim
(1+t)^{-2}
\left(
\|(\varrho_0,u_0,B_0)\|_{L^1}
+\|(\varrho_0,u_0,B_0)\|_{H^3}
\right),
\nonumber\\
\|N_3(t)\|_{L^2}
&\lesssim
(1+t)^{-\frac{11}{4}}
\left(
\|(\varrho_0,u_0,B_0)\|_{L^1}
+\|(\varrho_0,u_0,B_0)\|_{H^3}
\right).
\end{align}

We are now in a position to establish the
$L^\infty$-decay estimates for $u_s$ and $B$.

\begin{Lemma}\label{Lemma-HallMHD-solenoidal-magnetic}
There exists a constant $\epsilon>0$ such that if
\begin{align*}
\left\|(\varrho_0,u_0,B_0)\right\|_{H^3}
\leq \epsilon,
\qquad
\left\|(\varrho_0,u_0,B_0)\right\|_{L^1}<\infty,
\end{align*}
then, for $t\geq0$, the following estimates hold:
\begin{align}\label{eq:HallMHD-solenoidal-magnetic-total}
\|u_s(t)\|_{L^\infty}
&\lesssim
(1+t)^{-\frac32}
\left(
\|\mathcal U_0\|_{L^1}
+\|\mathcal U_0\|_{H^3}
\right),
\nonumber\\
\|B(t)\|_{L^\infty}
&\lesssim
(1+t)^{-\frac32}
\left(
\|\mathcal U_0\|_{L^1}
+\|\mathcal U_0\|_{H^3}
\right).
\end{align}
\end{Lemma}

\begin{proof}
We divide the proof into the estimates for the
linear and nonlinear contributions.

\medskip
\noindent
\textbf{Step 1. Estimates for the linear contributions.}

By the heat semigroup representation, the linear
solutions associated with
\eqref{eq:HallMHD-solenoidal-heat-equation} and
\eqref{eq:HallMHD-magnetic-heat-equation} are
\begin{align*}
u_{s,l}(t)
&=e^{\mu t\Delta}\mathcal P u_0,
\\
B_l(t)
&=e^{t\Delta}B_0.
\end{align*}
For $t\geq1$, applying the heat-kernel estimates,
we obtain
\begin{align*}
\|u_{s,l}(t)\|_{L^\infty}
&\lesssim
t^{-\frac32}\|u_0\|_{L^1},
\\
\|B_l(t)\|_{L^\infty}
&\lesssim
t^{-\frac32}\|B_0\|_{L^1}.
\end{align*}
For $0\leq t\leq1$, the Sobolev embedding
$H^2(\mathbb R^3)\hookrightarrow L^\infty(\mathbb R^3)$
and the boundedness of the heat semigroup on $H^2$
yield
\begin{align*}
\|u_{s,l}(t)\|_{L^\infty}
+\|B_l(t)\|_{L^\infty}
\lesssim
\|(\varrho_0,u_0,B_0)\|_{H^3}.
\end{align*}
Since $(1+t)^{-\frac32}$ is uniformly bounded
away from zero on $[0,1]$, combining the above
estimate with the corresponding large-time estimates,
we obtain
\begin{align}\label{eq:HallMHD-linear-heat-decay}
\|u_{s,l}(t)\|_{L^\infty}
+\|B_l(t)\|_{L^\infty}
\lesssim
(1+t)^{-\frac32}
\left(
\|(\varrho_0,u_0,B_0)\|_{L^1}
+\|(\varrho_0,u_0,B_0)\|_{H^3}
\right).
\end{align}

\medskip
\noindent
\textbf{Step 2. Estimate of the nonlinear solenoidal velocity.}

By the Duhamel formula associated with
\eqref{eq:HallMHD-solenoidal-heat-equation}, we have
\begin{align*}
u_{s,N}(t)
=
\int_0^t
e^{\mu(t-s)\Delta}\mathcal P N_2(s)\,ds.
\end{align*}
Splitting the time integral into $[0,t/2]$ and
$[t/2,t]$, and applying the heat-kernel estimates
in \eqref{eq:HallMHD-full-heat-kernel}, we obtain
\begin{align*}
\|u_{s,N}(t)\|_{L^\infty}
\lesssim{}&
\int_0^{t/2}
(t-s)^{-\frac32}
\|N_2(s)\|_{L^1}\,ds
+
\int_{t/2}^t
(t-s)^{-\frac34}
\|N_2(s)\|_{L^2}\,ds.
\end{align*}
This decomposition allows us to use the
$L^1$-to-$L^\infty$ estimate away from the
time singularity and the $L^2$-to-$L^\infty$
estimate near $s=t$.

For the first integral, by
\eqref{eq:HallMHD-N2-L1-estimate} and
$t-s\geq t/2$, we have, for $t\geq1$,
\begin{align*}
&\int_0^{t/2}
(t-s)^{-\frac32}\|N_2(s)\|_{L^1}\,ds
\\
&\lesssim
(1+t)^{-\frac32}
\left(
\|(\varrho_0,u_0,B_0)\|_{L^1}
+\|(\varrho_0,u_0,B_0)\|_{H^3}
\right)
\int_0^{t/2}(1+s)^{-2}\,ds
\\
&\lesssim
(1+t)^{-\frac32}
\left(
\|(\varrho_0,u_0,B_0)\|_{L^1}
+\|(\varrho_0,u_0,B_0)\|_{H^3}
\right).
\end{align*}
For the second integral, using
\eqref{eq:HallMHD-N2-L2-estimate}, we obtain
\begin{align*}
&\int_{t/2}^t
(t-s)^{-\frac34}\|N_2(s)\|_{L^2}\,ds
\\
&\lesssim
(1+t)^{-\frac{11}{4}}
\left(
\|(\varrho_0,u_0,B_0)\|_{L^1}
+\|(\varrho_0,u_0,B_0)\|_{H^3}
\right)
\int_{t/2}^t(t-s)^{-\frac34}\,ds
\\
&\lesssim
(1+t)^{-\frac52}
\left(
\|(\varrho_0,u_0,B_0)\|_{L^1}
+\|(\varrho_0,u_0,B_0)\|_{H^3}
\right)
\\
&\lesssim
(1+t)^{-\frac32}
\left(
\|(\varrho_0,u_0,B_0)\|_{L^1}
+\|(\varrho_0,u_0,B_0)\|_{H^3}
\right).
\end{align*}
For $0\leq t\leq1$, the $L^2$-to-$L^\infty$
heat-kernel estimate directly gives
\begin{align*}
\|u_{s,N}(t)\|_{L^\infty}
\lesssim
\int_0^t(t-s)^{-\frac34}\|N_2(s)\|_{L^2}\,ds
\lesssim
\left(
\|(\varrho_0,u_0,B_0)\|_{L^1}
+\|(\varrho_0,u_0,B_0)\|_{H^3}
\right).
\end{align*}
Combining the above estimates, we conclude that
\begin{align}\label{eq:HallMHD-nonlinear-solenoidal}
\|u_{s,N}(t)\|_{L^\infty}
\lesssim
(1+t)^{-\frac32}
\left(
\|(\varrho_0,u_0,B_0)\|_{L^1}
+\|(\varrho_0,u_0,B_0)\|_{H^3}
\right).
\end{align}

\medskip
\noindent
\textbf{Step 3. Estimate of the nonlinear magnetic field.}

By the Duhamel formula for
\eqref{eq:HallMHD-magnetic-heat-equation}, we have
\begin{align*}
B_N(t)
=
\int_0^t e^{(t-s)\Delta}N_3(s)\,ds.
\end{align*}
Splitting the time integral into $[0,t/2]$ and
$[t/2,t]$, and applying the heat-kernel estimates
in \eqref{eq:HallMHD-full-heat-kernel}, we obtain
\begin{align*}
\|B_N(t)\|_{L^\infty}
\lesssim
\int_0^{t/2}
(t-s)^{-\frac32}
\|N_3(s)\|_{L^1}\,ds
+
\int_{t/2}^t
(t-s)^{-\frac34}
\|N_3(s)\|_{L^2}\,ds.
\end{align*}

For the first integral, by
\eqref{eq:HallMHD-N3-L1-L2-new} and
$t-s\geq t/2$, we have, for $t\geq2$,
\begin{align*}
&\int_0^{t/2}
(t-s)^{-\frac32}\|N_3(s)\|_{L^1}\,ds
\\
&\lesssim
(1+t)^{-\frac32}
\left(
\|(\varrho_0,u_0,B_0)\|_{L^1}
+\|(\varrho_0,u_0,B_0)\|_{H^3}
\right)
\int_0^{t/2}(1+s)^{-2}\,ds
\\
&\lesssim
(1+t)^{-\frac32}
\left(
\|(\varrho_0,u_0,B_0)\|_{L^1}
+\|(\varrho_0,u_0,B_0)\|_{H^3}
\right).
\end{align*}

For the second integral, using
\eqref{eq:HallMHD-N3-L1-L2-new}, we obtain
\begin{align*}
&\int_{t/2}^t
(t-s)^{-\frac34}\|N_3(s)\|_{L^2}\,ds
\\
&\lesssim
(1+t)^{-\frac{11}{4}}
\left(
\|(\varrho_0,u_0,B_0)\|_{L^1}
+\|(\varrho_0,u_0,B_0)\|_{H^3}
\right)
\int_{t/2}^t(t-s)^{-\frac34}\,ds
\\
&\lesssim
(1+t)^{-\frac52}
\left(
\|(\varrho_0,u_0,B_0)\|_{L^1}
+\|(\varrho_0,u_0,B_0)\|_{H^3}
\right).
\end{align*}
Combining the above estimates, we conclude that
\begin{align}\label{eq:HallMHD-nonlinear-magnetic}
\|B_N(t)\|_{L^\infty}
\lesssim
(1+t)^{-\frac32}
\left(
\|(\varrho_0,u_0,B_0)\|_{L^1}
+\|(\varrho_0,u_0,B_0)\|_{H^3}
\right).
\end{align}

\medskip
\noindent
\textbf{Step 4. Conclusion.}

The preceding estimates hold for $t\geq2$.
For $0\leq t\leq2$, the global $H^3$-energy
estimate in Proposition \ref{Proposition-1.1}
yields
\begin{align*}
\sup_{0\leq t\leq2}
\|(\varrho,u,B)(t)\|_{H^3}
\lesssim
\|(\varrho_0,u_0,B_0)\|_{H^3}.
\end{align*}
Since the Helmholtz projection $\mathcal P$
is bounded on $H^2(\mathbb R^3)$, the Sobolev
embedding $H^2(\mathbb R^3)\hookrightarrow
L^\infty(\mathbb R^3)$ gives
\begin{align*}
\|u_s(t)\|_{L^\infty}
+\|B(t)\|_{L^\infty}
\lesssim
\|(\varrho_0,u_0,B_0)\|_{H^3},
\qquad 0\leq t\leq2.
\end{align*}
Consequently, the desired decay estimates also
hold on this bounded time interval.

Finally, recalling the decompositions
$u_s=u_{s,l}+u_{s,N}$ and $B=B_l+B_N$,
and combining
\eqref{eq:HallMHD-linear-heat-decay},
\eqref{eq:HallMHD-nonlinear-solenoidal}, and
\eqref{eq:HallMHD-nonlinear-magnetic}, we arrive at
\begin{align*}
\|u_s(t)\|_{L^\infty}
+\|B(t)\|_{L^\infty}
\lesssim
(1+t)^{-\frac32}
\left(
\|(\varrho_0,u_0,B_0)\|_{L^1}
+\|(\varrho_0,u_0,B_0)\|_{H^3}
\right).
\end{align*}
This completes the proof of
Lemma \ref{Lemma-HallMHD-solenoidal-magnetic}.

\end{proof}

We now combine the low- and high-frequency estimates for the density and the curl-free velocity component with the estimates for the divergence-free velocity component and the magnetic field.

\begin{proof}[Proof of Proposition \ref{Proposition-HallMHD-Linfty}]

Recalling the frequency decomposition
$P_1+P_\infty=I$, we write
\[
\varrho=\varrho_1+\varrho_\infty,
\qquad
u_c=u_{c,1}+u_{c,\infty}.
\]

We first consider the density. By Lemma
\ref{Lemma-HallMHD-low-total} and Lemma
\ref{Lemma-HallMHD-high-frequency}, we have
\begin{align*}
\|\varrho(t)\|_{L^\infty}
\leq
\|\varrho_1(t)\|_{L^\infty}
+\|\varrho_\infty(t)\|_{L^\infty}
\lesssim
(1+t)^{-2}
\left(
\|(\varrho_0,u_0,B_0)\|_{L^1}
+\|(\varrho_0,u_0,B_0)\|_{H^3}
\right).
\end{align*}
For the curl-free velocity component, recall that
$u_{c,\infty}=\mathcal Q u_\infty$. Since the
Helmholtz projection $\mathcal Q$ is bounded on
$H^2(\mathbb R^3)$, we obtain
\begin{align*}
\|u_{c,\infty}(t)\|_{L^\infty}
\lesssim
\|u_{c,\infty}(t)\|_{H^2}
\lesssim
\|u_\infty(t)\|_{H^2}
\lesssim
\mathcal E[\mathcal U_\infty](t)^{\frac12}
\lesssim
(1+t)^{-2}
\left(
\|\mathcal U_0\|_{L^1}
+\|\mathcal U_0\|_{H^3}
\right).
\end{align*}
Here we have used the high-frequency energy estimate
established in Lemma
\ref{Lemma-HallMHD-high-frequency}.
Combining this estimate with Lemma
\ref{Lemma-HallMHD-low-total}, we deduce that
\begin{align*}
\|u_c(t)\|_{L^\infty}
\leq
\|u_{c,1}(t)\|_{L^\infty}
+\|u_{c,\infty}(t)\|_{L^\infty}
\lesssim
(1+t)^{-2}
\left(
\|\mathcal U_0\|_{L^1}
+\|\mathcal U_0\|_{H^3}
\right).
\end{align*}
Next, Lemma
\ref{Lemma-HallMHD-solenoidal-magnetic} gives
\begin{align*}
\|u_s(t)\|_{L^\infty}
+\|B(t)\|_{L^\infty}
\lesssim
(1+t)^{-\frac32}
\left(
\|\mathcal U_0\|_{L^1}
+\|\mathcal U_0\|_{H^3}
\right).
\end{align*}
Finally, recalling the Helmholtz decomposition
$u=u_c+u_s$, we obtain
\begin{align*}
\|u(t)\|_{L^\infty}
\leq
\|u_c(t)\|_{L^\infty}
+\|u_s(t)\|_{L^\infty}
\lesssim
(1+t)^{-\frac32}
\left(
\|\mathcal U_0\|_{L^1}
+\|\mathcal U_0\|_{H^3}
\right).
\end{align*}
This completes the proof of Proposition
\ref{Proposition-HallMHD-Linfty}.
\end{proof}

We are now ready to establish the desired $L^p$-decay
estimates for $2\leq p\leq\infty$.

Recall that $\widehat{\mathcal Q}(\xi)$ and
$\widehat{\mathcal P}(\xi)$ are complementary
orthogonal projections. By Plancherel's theorem,
\begin{align*}
\|u_c(t)\|_{L^2}^2
+\|u_s(t)\|_{L^2}^2
=
\|u(t)\|_{L^2}^2.
\end{align*}
In particular,
\[
\|u_c(t)\|_{L^2}
+\|u_s(t)\|_{L^2}
\lesssim \|u(t)\|_{L^2}.
\]

For the density and the curl-free velocity component,
we combine the $L^2$-decay estimates in
Lemma \ref{Proposition-HallMHD-L2} with the corresponding
$L^\infty$-decay estimates in
\eqref{eq:HallMHD-Linfty-decay}. By the interpolation
inequality
\[
\|f(t)\|_{L^p}
\leq
\|f(t)\|_{L^2}^{\frac2p}
\|f(t)\|_{L^\infty}^{1-\frac2p},
\qquad 2\leq p\leq\infty,
\]
we obtain
\begin{align*}
&\|\varrho(t)\|_{L^p}
+\|u_c(t)\|_{L^p}\\
&\quad\lesssim
(1+t)^{-\frac{3}{2p}}
(1+t)^{-2(1-\frac2p)}
\left(
\|\mathcal U_0\|_{L^1}
+\|\mathcal U_0\|_{H^3}
\right)\\
&\quad\lesssim
(1+t)^{
-\frac32(1-\frac1p)
-\frac12(1-\frac2p)}
\left(
\|\mathcal U_0\|_{L^1}
+\|\mathcal U_0\|_{H^3}
\right).
\end{align*}
Similarly, for the divergence-free velocity component
and the magnetic field, we combine their $L^2$-decay
estimates with the $L^\infty$-decay estimates obtained
in Lemma \ref{Lemma-HallMHD-solenoidal-magnetic}.
We obtain
\begin{align*}
&\|u_s(t)\|_{L^p}
+\|B(t)\|_{L^p}\\
&\quad\lesssim
(1+t)^{-\frac{3}{2p}}
(1+t)^{-\frac32(1-\frac2p)}
\left(
\|\mathcal U_0\|_{L^1}
+\|\mathcal U_0\|_{H^3}
\right)\\
&\quad\lesssim
(1+t)^{-\frac32(1-\frac1p)}
\left(
\|\mathcal U_0\|_{L^1}
+\|\mathcal U_0\|_{H^3}
\right).
\end{align*}

Finally, since $u=u_c+u_s$ and the decay rate
of $u_c$ is stronger than the one required for $u$,
we have
\begin{align*}
\|u(t)\|_{L^p}
\leq
\|u_c(t)\|_{L^p}
+\|u_s(t)\|_{L^p}
\lesssim
(1+t)^{-\frac32(1-\frac1p)}
\left(
\|\mathcal U_0\|_{L^1}
+\|\mathcal U_0\|_{H^3}
\right).
\end{align*}

Combining the above estimates, we complete
the proof of Theorem \ref{Theorem-1.1}.

\section{Proof of Theorem \ref{Theorem-1.2}}\label{proof}
The proof is divided into three parts.
We first establish the low-frequency $L^p$ estimates
for the density and velocity in the range $1\leq p<2$,
using the low-frequency $L^1$ estimates and interpolation.
We then estimate their high-frequency parts for $1<p<2$.
Combining these two parts yields the desired estimates for the
density perturbation and the velocity. We then obtain the
estimate for the curl-free component by applying the Helmholtz
projection $\mathcal Q$, and derive the estimate for the
divergence-free component from its heat equation with source term
$\mathcal P N_2$.
Finally, we treat the magnetic field separately
through its heat-semigroup representation and obtain
the corresponding $L^p$ estimates for $1\leq p<2$,
including the endpoint $p=1$.
\subsection{Low-frequency $L^p$ estimates for the density and velocity ($1\leq p<2$)}
In this subsection, we establish the $L^1$-estimates for
the low-frequency components of the density and the
velocity. The proof relies on the $L^1$-bounds for the
associated Green kernels, together with suitable
time-decay estimates for the nonlinear terms. We begin
by collecting several kernel estimates that will play
a crucial role in the subsequent analysis.
\begin{Lemma}\label{lowlemmaL1-202512221537}
Assume that $f\in L^1$, $\alpha \in(\{0\} \cup \mathbb{N})^3$,
$j \in\{0\} \cup \mathbb{N}$,
and $t\geq0$. Then the following estimates hold:
\begin{align}
&\left\|
\partial_t^j\nabla_x^\alpha
\mathcal F^{-1}\left[
\frac{e^{\lambda_1(\xi)t}-e^{\lambda_2(\xi)t}}
{\lambda_1(\xi)-\lambda_2(\xi)}
\widehat{\varphi}_1(\xi)\widehat f(\xi)
\right]\right\|_{L^1}
\lesssim
(1+t)^{1-\frac{j+\alpha}{2}},
\nonumber\\
&\left\|
\partial_t^j\nabla_x^\alpha
\mathcal F^{-1}\left[
\frac{\lambda_1(\xi)e^{\lambda_2(\xi)t}
-\lambda_2(\xi)e^{\lambda_1(\xi)t}}
{\lambda_1(\xi)-\lambda_2(\xi)}
\widehat{\varphi}_1(\xi)\widehat f(\xi)
\right]\right\|_{L^1}
\lesssim
(1+t)^{\frac12-\frac{j+\alpha}{2}},
\nonumber\\
&\left\|
\partial_t^j\nabla_x^\alpha
\mathcal F^{-1}\left[
\left(
\frac{\lambda_1(\xi)e^{\lambda_1(\xi)t}
-\lambda_2(\xi)e^{\lambda_2(\xi)t}}
{\lambda_1(\xi)-\lambda_2(\xi)}
-e^{-\mu|\xi|^2t}
\right)
\frac{\xi\xi^\top}{|\xi|^2}
\widehat{\varphi}_1(\xi)\widehat f(\xi)
\right]\right\|_{L^1}
\lesssim
(1+t)^{\frac12-\frac{j+\alpha}{2}}.
\end{align}
\end{Lemma}
\begin{proof}
Since the eigenvalues $\lambda_1$ and $\lambda_2$ can be
expressed in the form
\begin{align*}
\lambda_{1,2}
=-c_1|\xi|^2
\pm ic_2|\xi|\sqrt{1-c_3|\xi|^2},
\end{align*}
for some positive constants $c_1,c_2,c_3$, the desired
estimates follow from the arguments developed in
\cite[pp.~216]{Shibata2000},
\cite[pp.~216]{Kobayashi-Shibata2002}, and
\cite[Lemma~6.3]{Ishigaki2020}.
\end{proof}
With these kernel estimates at hand, we are now in a position to derive the low-frequency $L^1$-estimates
for the density and the velocity. Recall that the cutoff operator $P_1$ is defined in \eqref{eq:HallMHD-frequency-projectors}. We set
\begin{align*}
\varrho_1=P_1\varrho,
\qquad
u_1=P_1u,
\qquad
B_1=P_1B.
\end{align*}
Moreover, we decompose the low-frequency solution into its linear and nonlinear contributions:
\begin{align*}
\varrho_1
=\varrho_{l,1}+\varrho_{N,1},\quad
u_1=u_{l,1}+u_{N,1}.
\end{align*}

The following lemma gives the desired low-frequency $L^1$-estimates.
\begin{Lemma}\label{Lemma-HallMHD-low-frequency-L1}
There exists a constant $\epsilon>0$ such that if
\begin{align*}
\left\|(\varrho_0,u_0,B_0)\right\|_{H^3}
\leq \epsilon,
\qquad
\left\|(\varrho_0,u_0,B_0)\right\|_{L^1}<\infty,
\end{align*}
then, for all $t\geq0$, we have
\begin{align}\label{eq:HallMHD-low-frequency-L1}
\|\varrho_1(t)\|_{L^1}
&\lesssim
(1+t)^{\frac12}
\left(
\|(\varrho_0,u_0,B_0)\|_{L^1}
+\|(\varrho_0,u_0,B_0)\|_{H^3}
\right),
\nonumber\\
\|u_1(t)\|_{L^1}
&\lesssim
(1+t)^{\frac12}
\left(
\|(\varrho_0,u_0,B_0)\|_{L^1}
+\|(\varrho_0,u_0,B_0)\|_{H^3}
\right).
\end{align}
\end{Lemma}

\begin{proof}
The proof is divided into three steps.

\medskip
\noindent
\textbf{Step 1. Estimates for the linear contributions.}

We first consider the linearized system.  By the Fourier representation of the acoustic semigroup established in Lemma \ref{Lemma-HallMHD-5.3}, the low-frequency density component is given by
\begin{align}
\widehat{\varrho}_{l,1}(\xi,t)
=
\frac{\lambda_1(\xi)e^{\lambda_2(\xi)t}
-\lambda_2(\xi)e^{\lambda_1(\xi)t}}
{\lambda_1(\xi)-\lambda_2(\xi)}
\widehat{\varphi}_1(\xi)
\widehat{\varrho}_0(\xi)
-
i\xi\cdot\widehat u_0(\xi)
\frac{e^{\lambda_1(\xi)t}
-e^{\lambda_2(\xi)t}}
{\lambda_1(\xi)-\lambda_2(\xi)}
\widehat{\varphi}_1(\xi).
\label{eq:HallMHD-low-linear-density-L1}
\end{align}
Similarly, the Fourier representation of the low-frequency velocity component is given by
\begin{align}
\widehat u_{l,1}(\xi,t)
=&
-i\xi
\frac{e^{\lambda_1(\xi)t}
-e^{\lambda_2(\xi)t}}
{\lambda_1(\xi)-\lambda_2(\xi)}
\widehat{\varphi}_1(\xi)
\widehat{\varrho}_0(\xi)
+
e^{-\mu|\xi|^2t}
\widehat{\varphi}_1(\xi)
\widehat u_0(\xi)
\nonumber\\
&+
\left(
\frac{\lambda_1(\xi)e^{\lambda_1(\xi)t}
-\lambda_2(\xi)e^{\lambda_2(\xi)t}}
{\lambda_1(\xi)-\lambda_2(\xi)}
-e^{-\mu|\xi|^2t}
\right)
\frac{\xi\xi^\top}{|\xi|^2}
\widehat{\varphi}_1(\xi)
\widehat u_0(\xi).
\label{eq:HallMHD-low-linear-velocity-L1}
\end{align}
We estimate the terms in \eqref{eq:HallMHD-low-linear-density-L1} one by one.
For the first term, taking $j=0$ and $\alpha=0$ in the second estimate of Lemma \ref{lowlemmaL1-202512221537}, and applying Young's inequality, we obtain
\begin{align*}
\left\|
\mathcal F^{-1}\left[
\frac{\lambda_1e^{\lambda_2t}
-\lambda_2e^{\lambda_1t}}
{\lambda_1-\lambda_2}
\widehat{\varphi}_1
\widehat{\varrho}_0
\right]\right\|_{L^1}
\lesssim
(1+t)^{\frac12}\|\varrho_0\|_{L^1}.
\end{align*}
For the second term, we write
\[
i\xi\cdot\widehat u_0
=\sum_{j=1}^3i\xi_j\widehat u_{0,j}.
\]
Taking $j=0$ and $\alpha=1$ in the first estimate of Lemma \ref{lowlemmaL1-202512221537}, we have
\begin{align*}
\left\|
\mathcal F^{-1}\left[
i\xi_j
\frac{e^{\lambda_1t}-e^{\lambda_2t}}
{\lambda_1-\lambda_2}
\widehat{\varphi}_1
\right]\right\|_{L^1}
\lesssim
(1+t)^{\frac12},
\qquad j=1,2,3.
\end{align*}
Consequently,
\begin{align*}
\left\|
\mathcal F^{-1}\left[
i\xi\cdot\widehat u_0
\frac{e^{\lambda_1t}-e^{\lambda_2t}}
{\lambda_1-\lambda_2}
\widehat{\varphi}_1
\right]\right\|_{L^1}
\lesssim
(1+t)^{\frac12}\|u_0\|_{L^1}.
\end{align*}
Combining the above estimates, we arrive at
\begin{align}
\|\varrho_{l,1}(t)\|_{L^1}
\lesssim
(1+t)^{\frac12}
\left(
\|\varrho_0\|_{L^1}
+\|u_0\|_{L^1}
\right).
\label{eq:HallMHD-low-linear-density-L1-est}
\end{align}

We next estimate the linear velocity component. For the first term in \eqref{eq:HallMHD-low-linear-velocity-L1}, the first estimate of Lemma \ref{lowlemmaL1-202512221537}, with $j=0$ and $\alpha=1$, yields
\begin{align*}
\left\|
\mathcal F^{-1}\left[
i\xi
\frac{e^{\lambda_1t}-e^{\lambda_2t}}
{\lambda_1-\lambda_2}
\widehat{\varphi}_1
\widehat{\varrho}_0
\right]\right\|_{L^1}
\lesssim
(1+t)^{\frac12}\|\varrho_0\|_{L^1}.
\end{align*}
For the second term, since $\widehat{\varphi}_1$ is smooth and compactly supported, its inverse Fourier transform belongs to the Schwartz class. The $L^1$-boundedness of the heat semigroup therefore gives
\begin{align*}
\left\|
\mathcal F^{-1}\left[
e^{-\mu|\xi|^2t}
\widehat{\varphi}_1(\xi)\widehat u_0(\xi)
\right]\right\|_{L^1}
\leq
\left\|
\mathcal F^{-1}\left[
e^{-\mu|\xi|^2t}\widehat{\varphi}_1(\xi)
\right]\right\|_{L^1}
\|u_0\|_{L^1}
\lesssim
\|u_0\|_{L^1}.
\end{align*}
Finally, taking $j=0$ and $\alpha=0$ in the third estimate of Lemma \ref{lowlemmaL1-202512221537}, we obtain
\begin{align*}
\left\|
\mathcal F^{-1}\left[
\left(
\frac{\lambda_1e^{\lambda_1t}
-\lambda_2e^{\lambda_2t}}
{\lambda_1-\lambda_2}
-e^{-\mu|\xi|^2t}
\right)
\frac{\xi\xi^\top}{|\xi|^2}
\widehat{\varphi}_1
\widehat u_0
\right]\right\|_{L^1}
\lesssim
(1+t)^{\frac12}\|u_0\|_{L^1}.
\end{align*}
Combining these three estimates, we obtain
\begin{align}
\|u_{l,1}(t)\|_{L^1}
\lesssim
(1+t)^{\frac12}
\left(
\|\varrho_0\|_{L^1}
+\|u_0\|_{L^1}
\right).
\label{eq:HallMHD-low-linear-velocity-L1-est}
\end{align}
It follows from \eqref{eq:HallMHD-low-linear-density-L1-est} and \eqref{eq:HallMHD-low-linear-velocity-L1-est} that
\begin{align}
\|\varrho_{l,1}(t)\|_{L^1}
+\|u_{l,1}(t)\|_{L^1}
\lesssim
(1+t)^{\frac12}
\left(
\|\varrho_0\|_{L^1}
+\|u_0\|_{L^1}
\right).
\label{eq:HallMHD-low-linear-total-L1}
\end{align}

\medskip
\noindent
\textbf{Step 2. Estimates for the nonlinear contributions.}

We now consider the nonlinear parts. Applying the cutoff operator $P_1$ to the abstract system and using the Fourier representation of the acoustic semigroup, we obtain
\begin{align}
\widehat{\varrho}_{N,1}(\xi,t)
={}&
\int_0^t
\frac{
\lambda_1(\xi)e^{\lambda_2(\xi)(t-s)}
-\lambda_2(\xi)e^{\lambda_1(\xi)(t-s)}
}{
\lambda_1(\xi)-\lambda_2(\xi)
}
\widehat{\varphi}_1(\xi)
\widehat N_1(\xi,s)\,ds
\nonumber\\
&-
\int_0^t
i\xi\cdot\widehat N_2(\xi,s)
\frac{
e^{\lambda_1(\xi)(t-s)}
-e^{\lambda_2(\xi)(t-s)}
}{
\lambda_1(\xi)-\lambda_2(\xi)
}
\widehat{\varphi}_1(\xi)\,ds.
\label{eq:HallMHD-low-nonlinear-density-L1}
\end{align}
Similarly, the full low-frequency velocity component satisfies
\begin{align}
\widehat u_{N,1}(\xi,t)
=&
-\int_0^t
i\xi
\frac{
e^{\lambda_1(\xi)(t-s)}
-e^{\lambda_2(\xi)(t-s)}
}{
\lambda_1(\xi)-\lambda_2(\xi)
}
\widehat{\varphi}_1(\xi)
\widehat N_1(\xi,s)\,ds
+
\int_0^t
e^{-\mu|\xi|^2(t-s)}
\widehat{\varphi}_1(\xi)
\widehat N_2(\xi,s)\,ds
\nonumber\\
&+
\int_0^t
\left(
\frac{
\lambda_1(\xi)e^{\lambda_1(\xi)(t-s)}
-\lambda_2(\xi)e^{\lambda_2(\xi)(t-s)}
}{
\lambda_1(\xi)-\lambda_2(\xi)
}
-e^{-\mu|\xi|^2(t-s)}
\right)
\frac{\xi\xi^\top}{|\xi|^2}
\widehat{\varphi}_1(\xi)
\widehat N_2(\xi,s)\,ds.
\label{eq:HallMHD-low-nonlinear-velocity-L1}
\end{align}

We first estimate the convolution kernels appearing in these representations. By Lemma \ref{lowlemmaL1-202512221537}, taking $j=0$ and $\alpha=0$ in its second estimate, we have
\begin{align}
&\left\|
\mathcal F^{-1}\left[
\frac{
\lambda_1e^{\lambda_2\tau}
-\lambda_2e^{\lambda_1\tau}
}{
\lambda_1-\lambda_2
}
\widehat{\varphi}_1
\right]\right\|_{L^1}
\lesssim
(1+\tau)^{\frac12}.
\label{eq:HallMHD-low-kernel-K11}
\end{align}
Taking $j=0$ and $\alpha=1$ in its first estimate, we also obtain
\begin{align}
&\left\|
\mathcal F^{-1}\left[
i\xi
\frac{
e^{\lambda_1\tau}-e^{\lambda_2\tau}
}{
\lambda_1-\lambda_2
}
\widehat{\varphi}_1
\right]\right\|_{L^1}
\lesssim
(1+\tau)^{\frac12}.
\label{eq:HallMHD-low-kernel-Q}
\end{align}
Moreover, the third estimate of the same lemma gives
\begin{align}
&\left\|
\mathcal F^{-1}\left[
\left(
\frac{
\lambda_1e^{\lambda_1\tau}
-\lambda_2e^{\lambda_2\tau}
}{
\lambda_1-\lambda_2
}
-e^{-\mu|\xi|^2\tau}
\right)
\frac{\xi\xi^\top}{|\xi|^2}
\widehat{\varphi}_1
\right]\right\|_{L^1}
\lesssim
(1+\tau)^{\frac12}.
\label{eq:HallMHD-low-kernel-correction}
\end{align}
Finally, the smoothness and compact support of $\widehat{\varphi}_1$ imply
\begin{align}
\left\|
\mathcal F^{-1}\left[
e^{-\mu|\xi|^2\tau}
\widehat{\varphi}_1(\xi)
\right]\right\|_{L^1}
\lesssim1.
\label{eq:HallMHD-low-kernel-heat}
\end{align}
Applying Young's inequality to \eqref{eq:HallMHD-low-nonlinear-density-L1} and \eqref{eq:HallMHD-low-nonlinear-velocity-L1}, and using \eqref{eq:HallMHD-low-kernel-K11}--\eqref{eq:HallMHD-low-kernel-heat}, we obtain
\begin{align}
&\|\varrho_{N,1}(t)\|_{L^1}
+\|u_{N,1}(t)\|_{L^1}
\nonumber\\
&\quad\lesssim
\int_0^t
(1+t-s)^{\frac12}
\left(
\|N_1(s)\|_{L^1}
+\|N_2(s)\|_{L^1}
\right)\,ds.
\label{eq:HallMHD-low-nonlinear-L1-general}
\end{align}

It remains to estimate the nonlinear terms $N_1$ and $N_2$. Recalling the definition of $N_1$ in \eqref{eq:HallMHD-velocity-nonlinearities}, we have
\[
N_1=-\operatorname{div}(\varrho u).
\]
Therefore, by H\"older's inequality,
\begin{align}
\|N_1(t)\|_{L^1}
\lesssim
\|\varrho(t)\|_{L^2}
\|\nabla u(t)\|_{L^2}
+
\|u(t)\|_{L^2}
\|\nabla\varrho(t)\|_{L^2}.
\label{eq:HallMHD-N1-L1-low}
\end{align}
On the other hand, recalling the expression of $N_2$ in \eqref{eq:HallMHD-velocity-nonlinearities}, we have
\begin{align*}
N_2
=-u\cdot\nabla u
+\mu\left(\frac{1}{1+\varrho}-1\right)\Delta u
+(\mu+\nu)
\left(\frac{1}{1+\varrho}-1\right)
\nabla\operatorname{div}u
+\left(
1-\frac{P'(1+\varrho)}{1+\varrho}
\right)\nabla\varrho
+\frac{(\nabla\times B)\times B}{1+\varrho}.
\end{align*}
Since $P'(1)=1$ and $\varrho$ is sufficiently small, the smoothness of $P$ near $\rho=1$ implies
\begin{align*}
\left|\frac{1}{1+\varrho}-1\right|
+
\left|1-\frac{P'(1+\varrho)}{1+\varrho}\right|
\lesssim|\varrho|.
\end{align*}
Consequently, H\"older's inequality yields
\begin{align}
\|N_2(t)\|_{L^1}
\lesssim
\|u(t)\|_{L^2}
\|\nabla u(t)\|_{L^2}
+
\|\varrho(t)\|_{L^2}
\|\nabla^2u(t)\|_{L^2}
+
\|\varrho(t)\|_{L^2}
\|\nabla\varrho(t)\|_{L^2}
+
\|B(t)\|_{L^2}
\|\nabla B(t)\|_{L^2}.
\label{eq:HallMHD-N2-L1-low}
\end{align}
By Lemma \ref{Proposition-HallMHD-L2}, we have
\begin{align}
&\|\nabla^k(\varrho,u)(t)\|_{L^2}
+\|\nabla^kB(t)\|_{L^2}
\nonumber\\
&\quad\lesssim
(1+t)^{-\frac34-\frac{k}{2}}
\left(
\|(\varrho_0,u_0,B_0)\|_{L^1}
+\|(\varrho_0,u_0,B_0)\|_{H^3}
\right),
\qquad k=0,1,2.
\label{eq:HallMHD-L2-decay-low-L1}
\end{align}
Inserting \eqref{eq:HallMHD-N1-L1-low} and \eqref{eq:HallMHD-N2-L1-low} into
\eqref{eq:HallMHD-low-nonlinear-L1-general}, we obtain
\begin{align}
\|\varrho_{N,1}(t)\|_{L^1}
+\|u_{N,1}(t)\|_{L^1}
\lesssim
\left(
\|(\varrho_0,u_0,B_0)\|_{L^1}
+\|(\varrho_0,u_0,B_0)\|_{H^3}
\right)
\times
\int_0^t
(1+t-s)^{\frac12}(1+s)^{-2}\,ds.
\label{eq:HallMHD-low-nonlinear-L1-convolution}
\end{align}
By Lemma \ref{ele}, taking $a=-\frac12$ and $b=2$, we have
\begin{align}
\int_0^t
(1+t-s)^{\frac12}(1+s)^{-2}\,ds
\lesssim
(1+t)^{\frac12}.
\label{eq:HallMHD-low-time-convolution}
\end{align}
Consequently, combining
\eqref{eq:HallMHD-low-nonlinear-L1-convolution}
and \eqref{eq:HallMHD-low-time-convolution}, we arrive at
\begin{align}
\|\varrho_{N,1}(t)\|_{L^1}
+\|u_{N,1}(t)\|_{L^1}
\lesssim
(1+t)^{\frac12}
\left(
\|(\varrho_0,u_0,B_0)\|_{L^1}
+\|(\varrho_0,u_0,B_0)\|_{H^3}
\right).
\label{eq:HallMHD-low-nonlinear-L1-final}
\end{align}

\medskip
\noindent
\textbf{Step 3. Conclusion.}

Recalling the decompositions
\[
\varrho_1=\varrho_{l,1}+\varrho_{N,1},
\qquad
u_1=u_{l,1}+u_{N,1},
\]
we combine \eqref{eq:HallMHD-low-linear-total-L1} and \eqref{eq:HallMHD-low-nonlinear-L1-final} to obtain
\begin{align*}
\|\varrho_1(t)\|_{L^1}
+\|u_1(t)\|_{L^1}
\lesssim
(1+t)^{\frac12}
\left(
\|(\varrho_0,u_0,B_0)\|_{L^1}
+\|(\varrho_0,u_0,B_0)\|_{H^3}
\right).
\end{align*}
This completes the proof.
\end{proof}

By the interpolation inequality
\[
\|f(t)\|_{L^p}
\leq
\|f(t)\|_{L^1}^{\frac{2}{p}-1}
\|f(t)\|_{L^2}^{2-\frac{2}{p}},
\qquad 1\leq p<2,
\]
we can combine the low-frequency $L^1$-estimates established in Lemma \ref{Lemma-HallMHD-low-frequency-L1} with the corresponding $L^2$-decay estimates to obtain the following low-frequency $L^p$-bounds.

\begin{Lemma}\label{Lemma-HallMHD-low-frequency-Lp}
There exists a constant $\epsilon>0$ such that if
\begin{align*}
\left\|(\varrho_0,u_0,B_0)\right\|_{H^3}
\leq \epsilon,
\qquad
\left\|(\varrho_0,u_0,B_0)\right\|_{L^1}<\infty,
\end{align*}
then, for any $1\leq p<2$ and $t\geq0$, the low-frequency components of the density and velocity satisfy
\begin{align}
\|\varrho_1(t)\|_{L^p}
&\lesssim
(1+t)^{-\frac32\left(1-\frac1p\right)
+\frac12\left(\frac2p-1\right)}
\left(
\|(\varrho_0,u_0,B_0)\|_{L^1}
+\|(\varrho_0,u_0,B_0)\|_{H^3}
\right),
\nonumber\\
\|u_1(t)\|_{L^p}
&\lesssim
(1+t)^{-\frac32\left(1-\frac1p\right)
+\frac12\left(\frac2p-1\right)}
\left(
\|(\varrho_0,u_0,B_0)\|_{L^1}
+\|(\varrho_0,u_0,B_0)\|_{H^3}
\right).
\end{align}
\end{Lemma}

\begin{proof}
By Lemma \ref{Lemma-HallMHD-low-frequency-L1}, we have
\begin{align*}
\|\varrho_1(t)\|_{L^1}
&\lesssim
(1+t)^{\frac12}
\left(
\|(\varrho_0,u_0,B_0)\|_{L^1}
+\|(\varrho_0,u_0,B_0)\|_{H^3}
\right),
\\
\|u_1(t)\|_{L^1}
&\lesssim
(1+t)^{\frac12}
\left(
\|(\varrho_0,u_0,B_0)\|_{L^1}
+\|(\varrho_0,u_0,B_0)\|_{H^3}
\right).
\end{align*}
On the other hand, since the cutoff operator $P_1$ is bounded on $L^2$, it follows from Lemma \ref{Proposition-HallMHD-L2} that
\begin{align*}
\|\varrho_1(t)\|_{L^2}
&\lesssim
(1+t)^{-\frac34}
\left(
\|(\varrho_0,u_0,B_0)\|_{L^1}
+\|(\varrho_0,u_0,B_0)\|_{H^3}
\right),
\\
\|u_1(t)\|_{L^2}
&\lesssim
(1+t)^{-\frac34}
\left(
\|(\varrho_0,u_0,B_0)\|_{L^1}
+\|(\varrho_0,u_0,B_0)\|_{H^3}
\right).
\end{align*}

We first consider the density component. Applying the interpolation inequality, we obtain
\begin{align*}
\|\varrho_1(t)\|_{L^p}
\leq
\|\varrho_1(t)\|_{L^1}^{\frac2p-1}
\|\varrho_1(t)\|_{L^2}^{2-\frac2p}
\lesssim
(1+t)^{
\frac12\left(\frac2p-1\right)
-\frac34\left(2-\frac2p\right)}
\left(
\|(\varrho_0,u_0,B_0)\|_{L^1}
+\|(\varrho_0,u_0,B_0)\|_{H^3}
\right).
\end{align*}
Observing that
\begin{align*}
\frac12\left(\frac2p-1\right)
-\frac34\left(2-\frac2p\right)
=
-\frac32\left(1-\frac1p\right)
+\frac12\left(\frac2p-1\right),
\end{align*}
we arrive at
\begin{align*}
\|\varrho_1(t)\|_{L^p}
\lesssim
(1+t)^{-\frac32\left(1-\frac1p\right)
+\frac12\left(\frac2p-1\right)}
\left(
\|(\varrho_0,u_0,B_0)\|_{L^1}
+\|(\varrho_0,u_0,B_0)\|_{H^3}
\right).
\end{align*}
Similarly, applying the same interpolation inequality to the velocity component, we obtain
\begin{align*}
\|u_1(t)\|_{L^p}
\leq
\|u_1(t)\|_{L^1}^{\frac2p-1}
\|u_1(t)\|_{L^2}^{2-\frac2p}
\lesssim
(1+t)^{-\frac32\left(1-\frac1p\right)
+\frac12\left(\frac2p-1\right)}
\left(
\|(\varrho_0,u_0,B_0)\|_{L^1}
+\|(\varrho_0,u_0,B_0)\|_{H^3}
\right).
\end{align*}
Combining the above estimates completes the proof.
\end{proof}

\subsection{High-frequency $L^p$ estimates for the density and velocity ($1<p<2$)}

We now turn to the high-frequency components of the density and the velocity. In contrast to the low-frequency part, the high-frequency acoustic semigroup enjoys exponential decay in $L^p$. We first recall the following multiplier estimates, which will be used to control the high-frequency density and the curl-free velocity component.

\begin{Lemma}\label{lowlemmaL1-05240930}
Let $1<p<\infty$, $f\in L^p$, $\alpha \in(\{0\} \cup \mathbb{N})^3$,
$j \in\{0\} \cup \mathbb{N}$ and $t\geq0$.
Then the following estimates hold:
\begin{align*}
&
\left\|
\partial_t^j\nabla_x^\alpha
\mathcal F^{-1}
\left[
\frac{e^{\lambda_1(\xi)t}-e^{\lambda_2(\xi)t}}
{\lambda_1(\xi)-\lambda_2(\xi)}
\widehat{\varphi}_\infty(\xi)\widehat f(\xi)
\right]
\right\|_{L^p}
\lesssim
e^{-ct}\|f\|_{L^p},
\qquad j+\alpha=1,
\\
&
\left\|
\mathcal F^{-1}
\left[
\frac{
\lambda_1(\xi)e^{\lambda_2(\xi)t}
-\lambda_2(\xi)e^{\lambda_1(\xi)t}
}{
\lambda_1(\xi)-\lambda_2(\xi)
}
\widehat{\varphi}_\infty(\xi)\widehat f(\xi)
\right]
\right\|_{L^p}
\lesssim
e^{-ct}\|f\|_{L^p}.
\end{align*}
\end{Lemma}

\begin{proof}
The eigenvalues $\lambda_1$ and $\lambda_2$ admit the representation
\begin{align*}
\lambda_{1,2}
=
-c_1|\xi|^2
\pm c_2|\xi|\sqrt{c_3|\xi|^2-1},
\qquad c_1,c_2,c_3>0.
\end{align*}
The desired estimates then follow from
\cite[Theorem 4.1]{Shibata2000} and
\cite[Lemma 6.9]{Ishigaki2020}.
\end{proof}

We apply the above lemma to the high-frequency acoustic system. Recall that
\begin{align*}
a_0(\xi)
=
\frac{i\xi}{|\xi|}\cdot\widehat u_0(\xi),
\quad
b_2(\xi,s)
=
\frac{i\xi}{|\xi|}\cdot\widehat{N_2}(\xi,s).
\end{align*}
Moreover, recalling the definitions of the acoustic kernels, we have
\begin{align*}
K_{11}(\xi,t)
&=
\frac{
\lambda_1(\xi)e^{\lambda_2(\xi)t}
-\lambda_2(\xi)e^{\lambda_1(\xi)t}
}{
\lambda_1(\xi)-\lambda_2(\xi)
},
\\
K_{12}(\xi,t)
&=
-|\xi|
\frac{
e^{\lambda_1(\xi)t}-e^{\lambda_2(\xi)t}
}{
\lambda_1(\xi)-\lambda_2(\xi)
},
\\
K_{21}(\xi,t)
&=
|\xi|
\frac{
e^{\lambda_1(\xi)t}-e^{\lambda_2(\xi)t}
}{
\lambda_1(\xi)-\lambda_2(\xi)
},
\\
K_{22}(\xi,t)
&=
\frac{
\lambda_1(\xi)e^{\lambda_1(\xi)t}
-\lambda_2(\xi)e^{\lambda_2(\xi)t}
}{
\lambda_1(\xi)-\lambda_2(\xi)
}.
\end{align*}

In particular, the first inequality of Lemma \ref{lowlemmaL1-05240930} applies to $K_{12}$, $K_{21}$ and $K_{22}$, whereas the second inequality applies directly to $K_{11}$.

Furthermore, by the boundedness of the Riesz transforms on
$L^p(\mathbb R^3)$ for $1<p<\infty$, we obtain the following
operator estimates:
\begin{align}
&
\left\|
\mathcal F^{-1}
\left[
\widehat{\varphi}_\infty
K_{11}(\xi,t)\widehat f(\xi)
\right]
\right\|_{L^p}
\lesssim
e^{-ct}\|f\|_{L^p},
\nonumber\\
&
\left\|
\mathcal F^{-1}
\left[
\widehat{\varphi}_\infty
K_{12}(\xi,t)
\frac{i\xi}{|\xi|}\cdot\widehat g(\xi)
\right]
\right\|_{L^p}
\lesssim
e^{-ct}\|g\|_{L^p},
\nonumber\\
&
\left\|
\mathcal F^{-1}
\left[
\widehat{\varphi}_\infty
\frac{i\xi}{|\xi|}
K_{21}(\xi,t)\widehat f(\xi)
\right]
\right\|_{L^p}
\lesssim
e^{-ct}\|f\|_{L^p},
\nonumber\\
&
\left\|
\mathcal F^{-1}
\left[
\widehat{\varphi}_\infty
\frac{i\xi}{|\xi|}
K_{22}(\xi,t)
\frac{i\xi}{|\xi|}\cdot\widehat g(\xi)
\right]
\right\|_{L^p}
\lesssim
e^{-ct}\|g\|_{L^p}.
\label{eq:HallMHD-high-frequency-Riesz-Lp}
\end{align}

We are now in a position to establish the high-frequency $L^p$-estimates.
\begin{Lemma}\label{Lemma-HallMHD-high-frequency-Lp}
There exists a constant $\epsilon>0$ such that if
\begin{align*}
\left\|(\varrho_0,u_0,B_0)\right\|_{H^3}
\leq \epsilon,
\qquad
\left\|(\varrho_0,u_0,B_0)\right\|_{L^1}<\infty,
\end{align*}
then, for any $1<p<2$ and $t\geq0$, the high-frequency components satisfy
\begin{align}
\|\varrho_\infty(t)\|_{L^p}
&\lesssim
(1+t)^{-\frac32\left(1-\frac1p\right)
+\frac12\left(\frac2p-1\right)}
\left(
\|(\varrho_0,u_0,B_0)\|_{L^1}
+\|(\varrho_0,u_0,B_0)\|_{H^3}
\right),
\nonumber\\
\|u_{c,\infty}(t)\|_{L^p}
&\lesssim
(1+t)^{-\frac32\left(1-\frac1p\right)
+\frac12\left(\frac2p-1\right)}
\left(
\|(\varrho_0,u_0,B_0)\|_{L^1}
+\|(\varrho_0,u_0,B_0)\|_{H^3}
\right),
\nonumber\\
\|u_{s,\infty}(t)\|_{L^p}
&\lesssim
(1+t)^{-\frac32\left(1-\frac1p\right)
+\frac12\left(\frac2p-1\right)}
\left(
\|(\varrho_0,u_0,B_0)\|_{L^1}
+\|(\varrho_0,u_0,B_0)\|_{H^3}
\right),
\nonumber\\
\|u_\infty(t)\|_{L^p}
&\lesssim
(1+t)^{-\frac32\left(1-\frac1p\right)
+\frac12\left(\frac2p-1\right)}
\left(
\|(\varrho_0,u_0,B_0)\|_{L^1}
+\|(\varrho_0,u_0,B_0)\|_{H^3}
\right).
\end{align}
\end{Lemma}

\begin{proof}
We divide the proof into three steps.

\medskip
\noindent
\textbf{Step 1. Estimates for the nonlinear terms.}

We first derive suitable $L^1$- and $L^2$-bounds for $N_1$ and $N_2$.
By Lemma \ref{Proposition-HallMHD-L2}, we have
\begin{align}\label{eq:HallMHD-high-frequency-Lp-L2}
\|\nabla^k(\varrho,u,B)(t)\|_{L^2}
\lesssim
(1+t)^{-\frac34-\frac{k}{2}}
\left(
\|(\varrho_0,u_0,B_0)\|_{L^1}
+\|(\varrho_0,u_0,B_0)\|_{H^3}
\right),
\quad k=0,1,2.
\end{align}
Moreover, by Proposition \ref{Proposition-HallMHD-Linfty}, we have
\begin{align}\label{eq:HallMHD-high-frequency-Lp-Linfty}
\|\varrho(t)\|_{L^\infty}
&\lesssim
(1+t)^{-2}
\left(
\|(\varrho_0,u_0,B_0)\|_{L^1}
+\|(\varrho_0,u_0,B_0)\|_{H^3}
\right),
\nonumber\\
\|u(t)\|_{L^\infty}
+\|B(t)\|_{L^\infty}
&\lesssim
(1+t)^{-\frac32}
\left(
\|(\varrho_0,u_0,B_0)\|_{L^1}
+\|(\varrho_0,u_0,B_0)\|_{H^3}
\right).
\end{align}
Recall that
\[
N_1=-\operatorname{div}(\varrho u).
\]
By H\"older's inequality, we obtain
\begin{align*}
\|N_1(t)\|_{L^1}
&\lesssim
\|\varrho(t)\|_{L^2}\|\nabla u(t)\|_{L^2}
+\|u(t)\|_{L^2}\|\nabla\varrho(t)\|_{L^2},
\\
\|N_1(t)\|_{L^2}
&\lesssim
\|u(t)\|_{L^\infty}\|\nabla\varrho(t)\|_{L^2}
+\|\varrho(t)\|_{L^\infty}\|\nabla u(t)\|_{L^2}.
\end{align*}
On the other hand, using $P'(1)=1$ and the smallness of $\varrho$, we have
\[
\left|
\frac{1}{1+\varrho}-1
\right|
+
\left|
1-\frac{P'(1+\varrho)}{1+\varrho}
\right|
\lesssim |\varrho|.
\]
Consequently, recalling the definition of $N_2$, we obtain
\begin{align*}
\|N_2(t)\|_{L^1}
\lesssim
\|u(t)\|_{L^2}\|\nabla u(t)\|_{L^2}
+\|\varrho(t)\|_{L^2}\|\nabla^2u(t)\|_{L^2}
+
\|\varrho(t)\|_{L^2}\|\nabla\varrho(t)\|_{L^2}
+\|B(t)\|_{L^2}\|\nabla B(t)\|_{L^2},
\\
\|N_2(t)\|_{L^2}
\lesssim
\|u(t)\|_{L^\infty}\|\nabla u(t)\|_{L^2}
+\|\varrho(t)\|_{L^\infty}\|\nabla^2u(t)\|_{L^2}
+
\|\varrho(t)\|_{L^\infty}\|\nabla\varrho(t)\|_{L^2}
+\|B(t)\|_{L^\infty}\|\nabla B(t)\|_{L^2}.
\end{align*}

Combining the above inequalities with \eqref{eq:HallMHD-high-frequency-Lp-L2} and \eqref{eq:HallMHD-high-frequency-Lp-Linfty}, we deduce that
\begin{align}\label{eq:HallMHD-high-frequency-N12-L1}
\|N_1(t)\|_{L^1}
+\|N_2(t)\|_{L^1}
\lesssim
(1+t)^{-2}
\left(
\|(\varrho_0,u_0,B_0)\|_{L^1}
+\|(\varrho_0,u_0,B_0)\|_{H^3}
\right),
\end{align}
and
\begin{align}\label{eq:HallMHD-high-frequency-N12-L2}
\|N_1(t)\|_{L^2}
+\|N_2(t)\|_{L^2}
\lesssim
(1+t)^{-\frac{11}{4}}
\left(
\|(\varrho_0,u_0,B_0)\|_{L^1}
+\|(\varrho_0,u_0,B_0)\|_{H^3}
\right).
\end{align}

Applying the interpolation inequality
\[
\|f\|_{L^p}
\leq
\|f\|_{L^1}^{\frac2p-1}
\|f\|_{L^2}^{2-\frac2p},
\qquad 1\leq p\leq2,
\]
to $N_1$ and $N_2$, respectively, we obtain
\begin{align}\label{eq:HallMHD-high-frequency-N12-Lp}
\|N_1(t)\|_{L^p}
+\|N_2(t)\|_{L^p}
\lesssim
(1+t)^{-\frac72+\frac{3}{2p}}
\left(
\|(\varrho_0,u_0,B_0)\|_{L^1}
+\|(\varrho_0,u_0,B_0)\|_{H^3}
\right).
\end{align}

\medskip
\noindent
\textbf{Step 2. Estimates for the density and the curl-free velocity component.}

By the Fourier representation of the high-frequency acoustic system, we have
\begin{align*}
\varrho_\infty(t)
&
=
\mathcal F^{-1}\bigg[
\widehat{\varphi}_\infty(\xi)
\bigg(
K_{11}(\xi,t)\widehat{\varrho_0}(\xi)
+K_{12}(\xi,t)a_0(\xi)
\\
&\quad
+\int_0^t
\left(
K_{11}(\xi,t-s)\widehat{N_1}(\xi,s)
+K_{12}(\xi,t-s)b_2(\xi,s)
\right)\,ds
\bigg)
\bigg],
\end{align*}
and
\begin{align*}
u_{c,\infty}(t)
=
&-\mathcal F^{-1}\bigg[
\widehat{\varphi}_\infty(\xi)
\frac{i\xi}{|\xi|}
\bigg(
K_{21}(\xi,t)\widehat{\varrho_0}(\xi)
+K_{22}(\xi,t)a_0(\xi)
\\
&+\int_0^t
\left(
K_{21}(\xi,t-s)\widehat{N_1}(\xi,s)
+K_{22}(\xi,t-s)b_2(\xi,s)
\right)\,ds
\bigg)
\bigg].
\end{align*}
We first estimate the linear contributions. By Lemma \ref{lowlemmaL1-05240930} and the operator
estimates \eqref{eq:HallMHD-high-frequency-Riesz-Lp},
we obtain
\begin{align}
\|\varrho_{\infty,l}(t)\|_{L^p}
+\|u_{c,\infty,l}(t)\|_{L^p}
\lesssim
e^{-ct}
\left(
\|\varrho_0\|_{L^p}
+\|u_0\|_{L^p}
\right).
\label{eq:HallMHD-high-frequency-linear-Lp}
\end{align}
Since $1<p<2$, another application of the interpolation inequality gives
\begin{align*}
\|\varrho_0\|_{L^p}
+\|u_0\|_{L^p}
\lesssim
\left(
\|\varrho_0\|_{L^1}
+\|u_0\|_{L^1}
\right)^{\frac2p-1}
\times
\left(
\|\varrho_0\|_{L^2}
+\|u_0\|_{L^2}
\right)^{2-\frac2p}
\lesssim
\|(\varrho_0,u_0,B_0)\|_{L^1}
+\|(\varrho_0,u_0,B_0)\|_{H^3}.
\end{align*}
Therefore,
\begin{align}\label{eq:HallMHD-high-frequency-acoustic-linear}
\|\varrho_{\infty,l}(t)\|_{L^p}
+\|u_{c,\infty,l}(t)\|_{L^p}
\lesssim
e^{-ct}
\left(
\|(\varrho_0,u_0,B_0)\|_{L^1}
+\|(\varrho_0,u_0,B_0)\|_{H^3}
\right).
\end{align}

We next consider the nonlinear contributions. By the operator estimates obtained above and
\eqref{eq:HallMHD-high-frequency-linear-Lp},
the Duhamel formulas yield
\begin{align*}
\|\varrho_{\infty,N}(t)\|_{L^p}
+\|u_{c,\infty,N}(t)\|_{L^p}
\lesssim
\int_0^t e^{-c(t-s)}
\left(
\|N_1(s)\|_{L^p}
+\|N_2(s)\|_{L^p}
\right)\,ds.
\end{align*}
Substituting \eqref{eq:HallMHD-high-frequency-N12-Lp}, we obtain
\begin{align*}
\|\varrho_{\infty,N}(t)\|_{L^p}
+\|u_{c,\infty,N}(t)\|_{L^p}
\lesssim
\left(
\|(\varrho_0,u_0,B_0)\|_{L^1}
+\|(\varrho_0,u_0,B_0)\|_{H^3}
\right)
\times
\int_0^t
e^{-c(t-s)}
(1+s)^{-\frac72+\frac{3}{2p}}\,ds.
\end{align*}
Since $\frac72-\frac{3}{2p}>0$ for $1<p<2$, we split the time integral into $[0,t/2]$ and $[t/2,t]$. For the first part, we have
\begin{align*}
\int_0^{t/2}
e^{-c(t-s)}
(1+s)^{-\frac72+\frac{3}{2p}}\,ds
\lesssim
e^{-\frac{ct}{2}}
\lesssim
(1+t)^{-\frac72+\frac{3}{2p}}.
\end{align*}
For the second part, we obtain
\begin{align*}
\int_{t/2}^t
e^{-c(t-s)}
(1+s)^{-\frac72+\frac{3}{2p}}\,ds
\lesssim
(1+t)^{-\frac72+\frac{3}{2p}}
\int_{t/2}^t e^{-c(t-s)}\,ds
\lesssim
(1+t)^{-\frac72+\frac{3}{2p}}.
\end{align*}
Consequently,
\begin{align}\label{eq:HallMHD-high-frequency-acoustic-nonlinear}
\|\varrho_{\infty,N}(t)\|_{L^p}
+\|u_{c,\infty,N}(t)\|_{L^p}
\lesssim
(1+t)^{-\frac72+\frac{3}{2p}}
\left(
\|(\varrho_0,u_0,B_0)\|_{L^1}
+\|(\varrho_0,u_0,B_0)\|_{H^3}
\right).
\end{align}
Combining \eqref{eq:HallMHD-high-frequency-acoustic-linear} and \eqref{eq:HallMHD-high-frequency-acoustic-nonlinear}, we arrive at
\begin{align*}
&\|\varrho_\infty(t)\|_{L^p}
+\|u_{c,\infty}(t)\|_{L^p}
\\
&\qquad\lesssim
e^{-ct}
\left(
\|(\varrho_0,u_0,B_0)\|_{L^1}
+\|(\varrho_0,u_0,B_0)\|_{H^3}
\right)
+
(1+t)^{-\frac72+\frac{3}{2p}}
\left(
\|(\varrho_0,u_0,B_0)\|_{L^1}
+\|(\varrho_0,u_0,B_0)\|_{H^3}
\right).
\end{align*}

\medskip
\noindent
\textbf{Step 3. Estimate for the divergence-free velocity component.}

Recall that the divergence-free velocity satisfies
\[
\partial_tu_s-\mu\Delta u_s=\mathcal P N_2.
\]
Applying the cutoff operator $P_\infty$, we obtain
\[
\partial_tu_{s,\infty}-\mu\Delta u_{s,\infty}
=
\mathcal P P_\infty N_2.
\]
By the heat semigroup representation,
\begin{align*}
u_{s,\infty}(t)
=
e^{\mu t\Delta}P_\infty\mathcal P u_0
+
\int_0^t
e^{\mu(t-s)\Delta}P_\infty\mathcal P N_2(s)
\,ds.
\end{align*}
Since the symbol of $P_\infty$ is supported away from the origin, the high-frequency heat semigroup satisfies
\begin{align*}
\|e^{\mu\tau\Delta}P_\infty\mathcal P f\|_{L^p}
\lesssim
e^{-c\tau}\|f\|_{L^p},
\qquad \tau\geq0.
\end{align*}
Here we have also used the boundedness of the Helmholtz projection on $L^p$ for $1<p<\infty$.
It follows that
\begin{align*}
\|u_{s,\infty}(t)\|_{L^p}
\lesssim
e^{-ct}\|u_0\|_{L^p}
+
\int_0^t e^{-c(t-s)}
\|N_2(s)\|_{L^p}\,ds.
\end{align*}
Using \eqref{eq:HallMHD-high-frequency-N12-Lp} and the same time-convolution estimate as in Step 2, we deduce that
\begin{align*}
\|u_{s,\infty}(t)\|_{L^p}
\lesssim
e^{-ct}
\left(
\|(\varrho_0,u_0,B_0)\|_{L^1}
+\|(\varrho_0,u_0,B_0)\|_{H^3}
\right)
+
(1+t)^{-\frac72+\frac{3}{2p}}
\left(
\|(\varrho_0,u_0,B_0)\|_{L^1}
+\|(\varrho_0,u_0,B_0)\|_{H^3}
\right).
\end{align*}
Finally, recalling the Helmholtz decomposition
\[
u_\infty=u_{c,\infty}+u_{s,\infty},
\]
we obtain the same bound for $u_\infty$.

Since
\[
-\frac72+\frac{3}{2p}
<
-\frac32\left(1-\frac1p\right)
+\frac12\left(\frac2p-1\right),
\qquad 1<p<2,
\]
and the initial data are sufficiently small, we conclude that
\begin{align*}
\|\varrho_\infty(t)\|_{L^p}
&\lesssim
(1+t)^{-\frac32\left(1-\frac1p\right)
+\frac12\left(\frac2p-1\right)}
\left(
\|(\varrho_0,u_0,B_0)\|_{L^1}
+\|(\varrho_0,u_0,B_0)\|_{H^3}
\right),
\\
\|u_{c,\infty}(t)\|_{L^p}
&\lesssim
(1+t)^{-\frac32\left(1-\frac1p\right)
+\frac12\left(\frac2p-1\right)}
\left(
\|(\varrho_0,u_0,B_0)\|_{L^1}
+\|(\varrho_0,u_0,B_0)\|_{H^3}
\right),
\\
\|u_{s,\infty}(t)\|_{L^p}
&\lesssim
(1+t)^{-\frac32\left(1-\frac1p\right)
+\frac12\left(\frac2p-1\right)}
\left(
\|(\varrho_0,u_0,B_0)\|_{L^1}
+\|(\varrho_0,u_0,B_0)\|_{H^3}
\right),
\\
\|u_\infty(t)\|_{L^p}
&\lesssim
(1+t)^{-\frac32\left(1-\frac1p\right)
+\frac12\left(\frac2p-1\right)}
\left(
\|(\varrho_0,u_0,B_0)\|_{L^1}
+\|(\varrho_0,u_0,B_0)\|_{H^3}
\right).
\end{align*}
This completes the proof.
\end{proof}

\noindent\textbf{Proof of the density and velocity estimates in Theorem \ref{Theorem-1.2} for $1<p<2$.}

We first combine the low- and high-frequency estimates to obtain
the $L^p$ estimates for the density perturbation and the velocity when $1<p<2$. We then estimate the curl-free and
divergence-free components of the velocity separately.

Recall that the frequency decomposition gives
\begin{align*}
\varrho=\varrho_1+\varrho_\infty,
\qquad
u=u_1+u_\infty,
\end{align*}
where the subscripts $1$ and $\infty$ denote the
low- and high-frequency components, respectively.
We first consider the density. By the triangle
inequality, we have
\begin{align*}
\|\varrho(t)\|_{L^p}
\leq
\|\varrho_1(t)\|_{L^p}
+
\|\varrho_\infty(t)\|_{L^p}.
\end{align*}
Applying Lemmas \ref{Lemma-HallMHD-low-frequency-Lp}
and \ref{Lemma-HallMHD-high-frequency-Lp}, we obtain
\begin{align*}
\|\varrho(t)\|_{L^p}
&\lesssim
(1+t)^{-\frac32\left(1-\frac1p\right)
+\frac12\left(\frac2p-1\right)}
\left(
\|(\varrho_0,u_0,B_0)\|_{L^1}
+
\|(\varrho_0,u_0,B_0)\|_{H^3}
\right).
\end{align*}
Next, we turn to the velocity. Recall that its
high-frequency component admits the Helmholtz
decomposition
\begin{align*}
u_\infty=u_{c,\infty}+u_{s,\infty},
\end{align*}
where $u_{c,\infty}$ and $u_{s,\infty}$ denote the
curl-free and divergence-free components,
respectively. Consequently, by the triangle inequality,
\begin{align*}
\|u(t)\|_{L^p}
&\leq
\|u_1(t)\|_{L^p}
+
\|u_\infty(t)\|_{L^p}
\\
&\leq
\|u_1(t)\|_{L^p}
+
\|u_{c,\infty}(t)\|_{L^p}
+
\|u_{s,\infty}(t)\|_{L^p}.
\end{align*}
It then follows from Lemmas
\ref{Lemma-HallMHD-low-frequency-Lp}
and \ref{Lemma-HallMHD-high-frequency-Lp}
that
\begin{align*}
\|u(t)\|_{L^p}
&\lesssim
(1+t)^{-\frac32\left(1-\frac1p\right)
+\frac12\left(\frac2p-1\right)}
\left(
\|(\varrho_0,u_0,B_0)\|_{L^1}
+
\|(\varrho_0,u_0,B_0)\|_{H^3}
\right).
\end{align*}
Therefore, combining the above estimates, we conclude
that
\begin{align*}
\|\varrho(t)\|_{L^p}
+
\|u(t)\|_{L^p}
\lesssim
(1+t)^{-\frac32\left(1-\frac1p\right)
+\frac12\left(\frac2p-1\right)}
\left(
\|(\varrho_0,u_0,B_0)\|_{L^1}
+
\|(\varrho_0,u_0,B_0)\|_{H^3}
\right),
\end{align*}
for all $1<p<2$ and $t\geq0$.
We next consider the curl-free component of the velocity.
Since $u_c=\mathcal Q u$ and the Helmholtz projection $\mathcal Q$
is bounded on $L^p(\mathbb R^3)$ for $1<p<2$, the preceding
estimate for the velocity gives
\begin{align*}
\|u_c(t)\|_{L^p}
\lesssim \|u(t)\|_{L^p}
\lesssim
(1+t)^{-\frac32\left(1-\frac1p\right)
+\frac12\left(\frac2p-1\right)}
\left(
\|(\varrho_0,u_0,B_0)\|_{L^1}
+\|(\varrho_0,u_0,B_0)\|_{H^3}
\right).
\end{align*}
This proves \eqref{eq:HallMHD-Lp-low-1}.

It remains to estimate the divergence-free component of the velocity.
By \eqref{eq:HallMHD-solenoidal-heat-equation} and Duhamel's formula,
we have
\begin{align*}
u_s(t)
&=\mathcal P e^{\mu t\Delta}u_0
+\int_0^t \mathcal P e^{\mu(t-s)\Delta}N_2(s)\,ds.
\end{align*}
Here we have used the fact that $\mathcal P$ commutes with the
heat semigroup. For convenience, set
$a_p=\frac32(1-\frac1p)$. Since $1<p<2$, we have
$0<a_p<\frac34$. By the boundedness of $\mathcal P$ on $L^p$
and the standard heat-kernel estimate, we obtain
\begin{align*}
\|\mathcal P e^{\mu\tau\Delta}f\|_{L^p}
&\leq C_p\|e^{\mu\tau\Delta}f\|_{L^p}
\leq C_{p,\mu}\tau^{-a_p}\|f\|_{L^1},
\qquad \tau>0.
\end{align*}

Recall that the product estimate preceding
\eqref{eq:HallMHD-N2-L1-estimate}, together with
Proposition~\ref{Proposition-1.1}, yields
\begin{align*}
\|N_2(s)\|_{L^1}
&\lesssim(1+s)^{-2}
\left(
\|(\varrho_0,u_0,B_0)\|_{L^1}
+\|(\varrho_0,u_0,B_0)\|_{H^3}
\right),
\end{align*}
where $\mathcal U_0=(\varrho_0,u_0,B_0)$.
For $t\geq1$, splitting the time integral into $[0,t/2]$
and $[t/2,t]$, we obtain
\begin{align*}
\int_0^t (t-s)^{-a_p}(1+s)^{-2}\,ds
&\lesssim t^{-a_p}\int_0^{t/2}(1+s)^{-2}\,ds
+t^{-2}\int_{t/2}^t(t-s)^{-a_p}\,ds \\
&\lesssim t^{-a_p}+t^{-1-a_p}
\lesssim (1+t)^{-a_p}.
\end{align*}
Applying the heat-kernel estimate to the initial term as well,
we conclude that
\begin{align*}
\|u_s(t)\|_{L^p}
&\lesssim t^{-a_p}\|u_0\|_{L^1}
+(1+t)^{-a_p}
\left(
\|(\varrho_0,u_0,B_0)\|_{L^1}
+\|(\varrho_0,u_0,B_0)\|_{H^3}
\right)\\
&\lesssim
(1+t)^{-a_p}
\left(
\|(\varrho_0,u_0,B_0)\|_{L^1}
+\|(\varrho_0,u_0,B_0)\|_{H^3}
\right)
.
\end{align*}

For $0\leq t\leq1$, interpolation between $L^1$ and $L^2$
gives $u_0\in L^p$. Using the $L^p$-contractivity of the heat
semigroup for the initial term, we obtain
\begin{align*}
\|u_s(t)\|_{L^p}
&\leq C_p\|u_0\|_{L^p}
+C_{p,\mathcal U_0}\int_0^t(t-s)^{-a_p}\,ds
\leq C_{p,\mathcal U_0}
\lesssim
\left(
\|(\varrho_0,u_0,B_0)\|_{L^1}
+\|(\varrho_0,u_0,B_0)\|_{H^3}
\right),
\end{align*}
where we have used $a_p<1$. Combining the estimates for the two
time intervals yields \eqref{eq:HallMHD-us-low-p} for all $t\geq0$.
This completes the proof of the density and velocity
estimates in Theorem \ref{Theorem-1.2} for
$1<p<2$.

\subsection{The $L^p$-estimate for the magnetic field ($1\leq p<2$)}

We finally establish the $L^p$-decay estimates for the magnetic field. In contrast to the acoustic variables, the magnetic field satisfies a heat equation with the nonlinear term $N_3$. We shall derive its $L^p$-decay estimates directly from the heat semigroup.

Recall that, according to our definition of $N_3$, the magnetic equation is given by
\begin{align*}
\partial_tB-\Delta B
=
N_3,
\end{align*}
where
\begin{align*}
N_3
=
\nabla\times\left(
u\times B
-
\frac{(\nabla\times B)\times B}{1+\varrho}
\right).
\end{align*}
We first estimate the nonlinear term $N_3$.
By the previously established decay estimates, we have
\begin{align*}
\|\nabla^k(\varrho,u)(t)\|_{L^2}
&\lesssim
(1+t)^{-\frac34-\frac{k}{2}}
\left(
\|(\varrho_0,u_0,B_0)\|_{L^1}
+\|(\varrho_0,u_0,B_0)\|_{H^3}
\right),
\qquad k=0,1,2,
\\
\|\nabla^k B(t)\|_{L^2}
&\lesssim
(1+t)^{-\frac34-\frac{k}{2}}
\left(
\|(\varrho_0,u_0,B_0)\|_{L^1}
+\|(\varrho_0,u_0,B_0)\|_{H^3}
\right),
\qquad k=0,1,2,3,
\end{align*}
Moreover, the following $L^\infty$-decay estimates hold:
\begin{align*}
\|u(t)\|_{L^\infty}
+\|B(t)\|_{L^\infty}
&\lesssim
(1+t)^{-\frac32}
\left(
\|(\varrho_0,u_0,B_0)\|_{L^1}
+\|(\varrho_0,u_0,B_0)\|_{H^3}
\right),
\\
\|\nabla B(t)\|_{L^\infty}
&\lesssim
(1+t)^{-2}
\left(
\|(\varrho_0,u_0,B_0)\|_{L^1}
+\|(\varrho_0,u_0,B_0)\|_{H^3}
\right).
\end{align*}
We first consider the ideal part of $N_3$. Using $\operatorname{div}B=0$ and the identity
\[
\nabla\times(u\times B)
=
(B\cdot\nabla)u
-(u\cdot\nabla)B
-B\operatorname{div}u,
\]
we obtain
\begin{align*}
\|\nabla\times(u\times B)(t)\|_{L^1}
\lesssim
\|B(t)\|_{L^2}
\|\nabla u(t)\|_{L^2}
+
\|u(t)\|_{L^2}
\|\nabla B(t)\|_{L^2}.
\end{align*}
Consequently,
\begin{align*}
\|\nabla\times(u\times B)(t)\|_{L^1}
\lesssim
(1+t)^{-2}
\left(
\|(\varrho_0,u_0,B_0)\|_{L^1}
+\|(\varrho_0,u_0,B_0)\|_{H^3}
\right).
\end{align*}
Similarly, we have
\begin{align*}
\|\nabla\times(u\times B)(t)\|_{L^2}
\lesssim{}&
\|B(t)\|_{L^\infty}
\|\nabla u(t)\|_{L^2}
+
\|u(t)\|_{L^\infty}
\|\nabla B(t)\|_{L^2}
\\
\lesssim{}&
(1+t)^{-\frac{11}{4}}
\left(
\|(\varrho_0,u_0,B_0)\|_{L^1}
+\|(\varrho_0,u_0,B_0)\|_{H^3}
\right).
\end{align*}
We next consider the Hall contribution. By the product rule and the boundedness of $(1+\varrho)^{-1}$, we have
\begin{align*}
\left\|
\nabla\times
\left(
\frac{(\nabla\times B)\times B}{1+\varrho}
\right)(t)
\right\|_{L^1}
\lesssim
\|B(t)\|_{L^2}
\|\nabla^2B(t)\|_{L^2}
+
\|\nabla B(t)\|_{L^2}^2
+
\|B(t)\|_{L^\infty}
\|\nabla\varrho(t)\|_{L^2}
\|\nabla B(t)\|_{L^2}.
\end{align*}
Using the preceding decay estimates, we obtain
\begin{align*}
\left\|
\nabla\times
\left(
\frac{(\nabla\times B)\times B}{1+\varrho}
\right)(t)
\right\|_{L^1}
\lesssim
(1+t)^{-\frac52}
\left(
\|(\varrho_0,u_0,B_0)\|_{L^1}
+\|(\varrho_0,u_0,B_0)\|_{H^3}
\right).
\end{align*}
For the $L^2$-estimate, we similarly have
\begin{align*}
\left\|
\nabla\times
\left(
\frac{(\nabla\times B)\times B}{1+\varrho}
\right)(t)
\right\|_{L^2}
&\lesssim
\|B(t)\|_{L^\infty}
\|\nabla^2B(t)\|_{L^2}
+
\|\nabla B(t)\|_{L^\infty}
\|\nabla B(t)\|_{L^2}
+
\|B(t)\|_{L^\infty}
\|\nabla\varrho(t)\|_{L^2}
\|\nabla B(t)\|_{L^\infty}
\\
&\lesssim
(1+t)^{-\frac{13}{4}}
\left(
\|(\varrho_0,u_0,B_0)\|_{L^1}
+\|(\varrho_0,u_0,B_0)\|_{H^3}
\right).
\end{align*}
Combining the estimates for the ideal and Hall contributions, we conclude that
\begin{align}
\|N_3(t)\|_{L^1}
&\lesssim
(1+t)^{-2}
\left(
\|(\varrho_0,u_0,B_0)\|_{L^1}
+\|(\varrho_0,u_0,B_0)\|_{H^3}
\right),
\nonumber\\
\|N_3(t)\|_{L^2}
&\lesssim
(1+t)^{-\frac{11}{4}}
\left(
\|(\varrho_0,u_0,B_0)\|_{L^1}
+\|(\varrho_0,u_0,B_0)\|_{H^3}
\right).
\label{eq:HallMHD-N3-L1-L2-new}
\end{align}
Now, applying the interpolation inequality between $L^1$ and $L^2$, we obtain, for $1\leq p<2$,
\begin{align}
\|N_3(t)\|_{L^p}
\lesssim
\|N_3(t)\|_{L^1}^{\frac2p-1}
\|N_3(t)\|_{L^2}^{2-\frac2p}
\lesssim
(1+t)^{-\frac72+\frac{3}{2p}}
\left(
\|(\varrho_0,u_0,B_0)\|_{L^1}
+\|(\varrho_0,u_0,B_0)\|_{H^3}
\right).
\label{eq:HallMHD-N3-Lp-new}
\end{align}

We are now in a position to estimate the magnetic field by means of the heat semigroup.

By the Duhamel formula, we have
\begin{align*}
B(t)
=
e^{t\Delta}B_0
+
\int_0^t e^{(t-s)\Delta}N_3(s)\,ds.
\end{align*}
We first estimate the contribution of the initial data. By the
standard heat semigroup estimates, for $t\geq1$, we have
\begin{align*}
\|e^{t\Delta}B_0\|_{L^p}
\lesssim
t^{-\frac32\left(1-\frac1p\right)}
\|B_0\|_{L^1}
\lesssim
(1+t)^{-\frac32\left(1-\frac1p\right)}
\left(
\|(\varrho_0,u_0,B_0)\|_{L^1}
+\|(\varrho_0,u_0,B_0)\|_{H^3}
\right).
\end{align*}
On the other hand, for $0\leq t\leq1$, the $L^p$-contractivity
of the heat semigroup and the interpolation inequality between
$L^1$ and $L^2$ yield
\begin{align*}
\|e^{t\Delta}B_0\|_{L^p}
&
\leq
\|B_0\|_{L^p}
\lesssim
\|B_0\|_{L^1}^{\frac2p-1}
\|B_0\|_{L^2}^{2-\frac2p}
\lesssim
\|B_0\|_{L^1}
+\|B_0\|_{H^3}
\\
&\lesssim
(1+t)^{-\frac32\left(1-\frac1p\right)}
\left(
\|(\varrho_0,u_0,B_0)\|_{L^1}
+\|(\varrho_0,u_0,B_0)\|_{H^3}
\right).
\end{align*}
Here, we have used the fact that $(1+t)^{-\frac32(1-\frac1p)}$
is bounded from below by a positive constant on $[0,1]$.
Consequently, for all $t\geq0$, we obtain
\begin{align*}
\|e^{t\Delta}B_0\|_{L^p}
\lesssim
(1+t)^{-\frac32\left(1-\frac1p\right)}
\left(
\|(\varrho_0,u_0,B_0)\|_{L^1}
+\|(\varrho_0,u_0,B_0)\|_{H^3}
\right).
\end{align*}

We next estimate the nonlinear contribution in the Duhamel
formula. For $t\geq1$, we divide the time integral into
the two intervals $[0,t/2]$ and $[t/2,t]$.

For the first interval, using the $L^1$-$L^p$ estimate for
the heat semigroup, we obtain
\begin{align*}
\left\|
\int_0^{t/2}
e^{(t-s)\Delta}N_3(s)\,ds
\right\|_{L^p}
\leq
\int_0^{t/2}
\|e^{(t-s)\Delta}N_3(s)\|_{L^p}\,ds
\lesssim
\int_0^{t/2}
(t-s)^{-\frac32\left(1-\frac1p\right)}
\|N_3(s)\|_{L^1}\,ds.
\end{align*}
Since $0\leq s\leq t/2$, we have
\begin{align*}
t-s\geq\frac t2.
\end{align*}
Therefore,
\begin{align*}
(t-s)^{-\frac32\left(1-\frac1p\right)}
\lesssim
(1+t)^{-\frac32\left(1-\frac1p\right)},
\qquad t\geq1.
\end{align*}
Moreover, recalling the previously established $L^1$-decay
estimate for $N_3$, namely,
\begin{align*}
\|N_3(s)\|_{L^1}
\lesssim
(1+s)^{-2}
\left(
\|(\varrho_0,u_0,B_0)\|_{L^1}
+\|(\varrho_0,u_0,B_0)\|_{H^3}
\right),
\end{align*}
we deduce that
\begin{align*}
\left\|
\int_0^{t/2}
e^{(t-s)\Delta}N_3(s)\,ds
\right\|_{L^p}
&\lesssim
(1+t)^{-\frac32\left(1-\frac1p\right)}
\left(
\|(\varrho_0,u_0,B_0)\|_{L^1}
+\|(\varrho_0,u_0,B_0)\|_{H^3}
\right)
\int_0^{t/2}(1+s)^{-2}\,ds
\\
&\lesssim
(1+t)^{-\frac32\left(1-\frac1p\right)}
\left(
\|(\varrho_0,u_0,B_0)\|_{L^1}
+\|(\varrho_0,u_0,B_0)\|_{H^3}
\right).
\end{align*}
In the last inequality, we have used
\begin{align*}
\int_0^{t/2}(1+s)^{-2}\,ds
=
1-\frac{1}{1+t/2}
\leq1.
\end{align*}
We now turn to the second interval $[t/2,t]$.
By the $L^p$-contractivity of the heat semigroup, we have
\begin{align*}
\left\|
\int_{t/2}^t
e^{(t-s)\Delta}N_3(s)\,ds
\right\|_{L^p}
\leq
\int_{t/2}^t
\|e^{(t-s)\Delta}N_3(s)\|_{L^p}\,ds
\leq
\int_{t/2}^t
\|N_3(s)\|_{L^p}\,ds.
\end{align*}
Substituting the previously established estimate
\eqref{eq:HallMHD-N3-Lp-new}, we obtain
\begin{align*}
\left\|
\int_{t/2}^t
e^{(t-s)\Delta}N_3(s)\,ds
\right\|_{L^p}
\lesssim
\left(
\|(\varrho_0,u_0,B_0)\|_{L^1}
+\|(\varrho_0,u_0,B_0)\|_{H^3}
\right)
\int_{t/2}^t
(1+s)^{-\frac72+\frac{3}{2p}}\,ds.
\end{align*}
Since $1\leq p<2$, we have
\begin{align*}
\frac72-\frac{3}{2p}\geq2>1.
\end{align*}
Furthermore, on the interval $[t/2,t]$, we have
\begin{align*}
1+s
\geq
1+\frac t2
\geq
\frac{1+t}{2}.
\end{align*}
Consequently,
\begin{align*}
(1+s)^{-\frac72+\frac{3}{2p}}
\lesssim
(1+t)^{-\frac72+\frac{3}{2p}}.
\end{align*}
It follows that
\begin{align*}
\int_{t/2}^t
(1+s)^{-\frac72+\frac{3}{2p}}\,ds
\lesssim
(1+t)^{-\frac72+\frac{3}{2p}}
\int_{t/2}^t\,ds
=
\frac t2
(1+t)^{-\frac72+\frac{3}{2p}}
\lesssim
(1+t)^{-\frac52+\frac{3}{2p}}.
\end{align*}
Therefore,
\begin{align*}
\left\|
\int_{t/2}^t
e^{(t-s)\Delta}N_3(s)\,ds
\right\|_{L^p}
\lesssim
(1+t)^{-\frac52+\frac{3}{2p}}
\left(
\|(\varrho_0,u_0,B_0)\|_{L^1}
+\|(\varrho_0,u_0,B_0)\|_{H^3}
\right).
\end{align*}
Observing that
\begin{align*}
-\frac52+\frac{3}{2p}
=
-\frac32\left(1-\frac1p\right)-1,
\end{align*}
we further obtain
\begin{align*}
\left\|
\int_{t/2}^t
e^{(t-s)\Delta}N_3(s)\,ds
\right\|_{L^p}
\lesssim
(1+t)^{-\frac32\left(1-\frac1p\right)}
\left(
\|(\varrho_0,u_0,B_0)\|_{L^1}
+\|(\varrho_0,u_0,B_0)\|_{H^3}
\right).
\end{align*}
Combining the estimates on the two time intervals, we conclude
that, for $t\geq1$,
\begin{align*}
\left\|
\int_0^t
e^{(t-s)\Delta}N_3(s)\,ds
\right\|_{L^p}
\lesssim
(1+t)^{-\frac32\left(1-\frac1p\right)}
\left(
\|(\varrho_0,u_0,B_0)\|_{L^1}
+\|(\varrho_0,u_0,B_0)\|_{H^3}
\right).
\end{align*}
For completeness, we also consider the case $0\leq t\leq1$.
By the $L^p$-contractivity of the heat semigroup and
\eqref{eq:HallMHD-N3-Lp-new}, we have
\begin{align*}
\left\|
\int_0^t
e^{(t-s)\Delta}N_3(s)\,ds
\right\|_{L^p}
&\leq
\int_0^t
\|N_3(s)\|_{L^p}\,ds
\\
&\lesssim
\left(
\|(\varrho_0,u_0,B_0)\|_{L^1}
+\|(\varrho_0,u_0,B_0)\|_{H^3}
\right)
\int_0^t
(1+s)^{-\frac72+\frac{3}{2p}}\,ds
\\
&\lesssim
\|(\varrho_0,u_0,B_0)\|_{L^1}
+\|(\varrho_0,u_0,B_0)\|_{H^3}
\\
&\lesssim
(1+t)^{-\frac32\left(1-\frac1p\right)}
\left(
\|(\varrho_0,u_0,B_0)\|_{L^1}
+\|(\varrho_0,u_0,B_0)\|_{H^3}
\right).
\end{align*}
Here, we have used $0\leq t\leq1$ and the fact that
$(1+t)^{-\frac32(1-\frac1p)}$ is uniformly bounded
away from zero on this interval.

Finally, combining the estimate for the initial term with
the above estimates for the Duhamel integral, we obtain
\begin{align*}
\|B(t)\|_{L^p}
\lesssim
(1+t)^{-\frac32\left(1-\frac1p\right)}
\left(
\|(\varrho_0,u_0,B_0)\|_{L^1}
+\|(\varrho_0,u_0,B_0)\|_{H^3}
\right),
\qquad 1\leq p<2.
\end{align*}
This completes the proof of the $L^p$-decay estimate for the
magnetic field in Theorem \ref{Theorem-1.2}.

\appendix
\renewcommand{\appendixname}{Appendix~\Alph{section}}

%%%%%%%%%%%%%%%%%%%%%%%%%%%%%%%%%%%%%%%%%%%%%%%
\section{Auxiliary lemmas}\label{appendix}
%%%%%%%%%%%%%%%%%%%%%%%%%%%%%%%%%%%%%%%%%%%%%%%

We begin by recalling several fundamental inequalities
that will be frequently used throughout the paper.
The first one is the Gagliardo--Nirenberg--Sobolev
inequality, which provides a useful interpolation
estimate between different Sobolev norms.
\begin{Lemma}\label{A1-N-202512221945}
Let $0 \leq \gamma, \alpha \leq \beta$. Then we have
\begin{align*}
\|\nabla^\gamma f\|_{L^p} \lesssim\|\nabla^\alpha f\|_{L^q}^{1-\sigma}\|\nabla^\beta f\|_{L^r}^\sigma,
\end{align*}
where $0 \leq \sigma \leq 1$ and $\gamma$ satisfy
\begin{align*}
\frac{\gamma}{3}-\frac{1}{p}=\bigg(\frac{\alpha}{3}-\frac{1}{q}\bigg)(1-\sigma)+\bigg(\frac{\beta}{3}-\frac{1}{r}\bigg) \sigma .
\end{align*}
Here, when $p=\infty$, we require that $0<\sigma<1$.
\end{Lemma}
\begin{proof}
We refer to Theorem 1.1 (p. 125) of \cite{Nirenberg1959}.
\end{proof}
In addition to the interpolation inequality above,
we shall frequently use product and commutator
estimates in Sobolev spaces. These estimates play
an important role in controlling the nonlinear
terms arising in the higher-order energy estimates.
\begin{Lemma}\label{product-202601050837}
Let $\alpha \geqslant 0$ and $\beta \geqslant 1$ be integers. Then it holds that
\begin{align*}
\|\nabla^\alpha (g h )\|_{L^{p_0}} \leqslant C (\|g\|_{L^{p_1}}\|\nabla^\alpha h\|_{L^{p_2}}+\|\nabla^\alpha g\|_{L^{p_3}}\|h\|_{L^{p_4}} )
\end{align*}
and
\begin{align*}
\|\nabla^\beta (g h )-g \nabla^\beta h\|_{L^{p_0}} \leqslant C\big(\|\nabla g\|_{L^{p_1}}\|\nabla^{\beta-1} h\|_{L^{p_2}}+\|\nabla^\beta g\|_{L^{p_3}}\|h\|_{L^{p_4}}\big)
\end{align*}
for some constant $C>0$ depending only on $n$. Here, the exponents $p_0,p_1,p_2,p_3,p_4\in[1,\infty]$ satisfy
\begin{align*}
\frac{1}{p_0}=\frac{1}{p_1}+\frac{1}{p_2}=\frac{1}{p_3}+\frac{1}{p_4}.
\end{align*}
\end{Lemma}

\begin{proof}
See \cite[Lemma 3.1]{Ju2004} and \cite[Lemma 3.4, p. 129]{Majda-Bertozzi2002}.
\end{proof}
Finally, we recall a time-convolution estimate used to control the integrals in the Duhamel formulas.
\begin{Lemma}\label{ele}
The following estimate holds whenever $\max \{a, b\}>1$:
\begin{align*}
\int_0^t(1+t-\tau)^{-a}(1+\tau)^{-b} \,d\tau
\lesssim
(1+t)^{-\min \{a, b\}}, \quad t \geq 0.
\end{align*}
\end{Lemma}
\begin{proof}
We refer the reader to \cite{Duan-Ukai-Yang-Zhao2007} and \cite[Lemma 2.2, p. 11200]{Ishigaki2020}.
\end{proof}

\section*{Acknowledgements}

This work was partially supported by National Key R\&D Program of China (No. 2021YFA1002900) and Guangdong Provincial Key Laboratory of Applied Mathematics and Artificial Intelligence (No. 2026B1212020015).

\bigskip

{\bf Data Availability:} No data was used for the research described in the article.

\bigskip

{\bf Conflict of Interest:} The authors declare that they have no conflict of interest.

%%\begin{thebibliography}{99}
%%\end{thebibliography}

%\bibliography{bib}

\begin{thebibliography}{10}

\bibitem{Acheritogaray-Degond-Frouvelle-Liu2011}
M.~Acheritogaray, P.~Degond, A.~Frouvelle, and J.~G. Liu.
\newblock Kinetic formulation and global existence for the
  {H}all-{M}agneto-hydrodynamics system.
\newblock {\em Kinet. Relat. Models}, 4(4):901--918, 2011.

\bibitem{Balbus-Terquem2001}
S.~A. Balbus and C.~Terquem.
\newblock Linear analysis of the {Hall} effect in protostellar disks.
\newblock {\em Astrophys. J.}, 552(1):235--247, 2001.

\bibitem{Chen-Tan2010}
Q.~Chen and Z.~Tan.
\newblock Global existence and convergence rates of smooth solutions for the
  compressible magnetohydrodynamic equations.
\newblock {\em Nonlinear Anal.}, 72(12):4438--4451, 2010.

\bibitem{Duan-Ukai-Yang-Zhao2007}
R.~J. Duan, S.~Ukai, T.~Yang, and H.~J. Zhao.
\newblock Optimal convergence rates for the compressible {N}avier-{S}tokes
  equations with potential forces.
\newblock {\em Math. Models Methods Appl. Sci.}, 17(5):737--758, 2007.

\bibitem{Fan-Alsaedi-Hayat-Nakamura-Zhou2015}
J.~S. Fan, A.~Alsaedi, T.~Hayat, G.~Nakamura, and Y.~Zhou.
\newblock On strong solutions to the compressible {H}all-magnetohydrodynamic
  system.
\newblock {\em Nonlinear Anal. Real World Appl.}, 22:423--434, 2015.

\bibitem{Gao-Lyu-Yao2025}
J.~C. Gao, Z.~Y. Lyu, and Z.~A. Yao.
\newblock Lower bound and space-time decay rates of higher order derivatives of
  solution for the compressible {N}avier-{S}tokes and {H}all-{MHD} equations.
\newblock {\em J. Differential Equations}, 419:418--459, 2025.

\bibitem{Gao-Yao2016}
J.~C. Gao and Z.~A. Yao.
\newblock Global existence and optimal decay rates of solutions for
  compressible {H}all-{MHD} equations.
\newblock {\em Discrete Contin. Dyn. Syst.}, 36(6):3077--3106, 2016.

\bibitem{Gurtin1981}
M.~E. Gurtin.
\newblock {\em An introduction to continuum mechanics}, volume 158 of {\em
  Mathematics in Science and Engineering}.
\newblock Academic Press, Inc. [Harcourt Brace Jovanovich, Publishers], New
  York-London, 1981.

\bibitem{Hoff-Zumbrun1995}
D.~Hoff and K.~Zumbrun.
\newblock Multi-dimensional diffusion waves for the {N}avier-{S}tokes equations
  of compressible flow.
\newblock {\em Indiana Univ. Math. J.}, 44(2):603--676, 1995.

\bibitem{Hoff-Zumbrun1997}
D.~Hoff and K.~Zumbrun.
\newblock Pointwise decay estimates for multidimensional {N}avier-{S}tokes
  diffusion waves.
\newblock {\em Z. Angew. Math. Phys.}, 48(4):597--614, 1997.

\bibitem{Homann-Grauer2005}
H.~Homann and R.~Grauer.
\newblock Bifurcation analysis of magnetic reconnection in
  {H}all-{MHD}-systems.
\newblock {\em Phys. D}, 208(1-2):59--72, 2005.

\bibitem{Ishigaki2020}
Y.~Ishigaki.
\newblock Diffusion wave phenomena and {$L^p$} decay estimates of solutions of
  compressible viscoelastic system.
\newblock {\em J. Differential Equations}, 269(12):11195--11230, 2020.

\bibitem{Ju2004}
N.~Ju.
\newblock Existence and uniqueness of the solution to the dissipative 2{D}
  quasi-geostrophic equations in the {S}obolev space.
\newblock {\em Comm. Math. Phys.}, 251(2):365--376, 2004.

\bibitem{Kawashima-Shizuta1986}
S.~Kawashima and Y.~Shizuta.
\newblock Magnetohydrodynamic approximation of the complete equations for an
  electromagnetic fluid. {II}.
\newblock {\em Proc. Japan Acad. Ser. A Math. Sci.}, 62(5):181--184, 1986.

\bibitem{Kobayashi-Shibata2002}
T.~Kobayashi and Y.~Shibata.
\newblock Remark on the rate of decay of solutions to linearized compressible
  {N}avier-{S}tokes equations.
\newblock {\em Pacific J. Math.}, 207(1):199--234, 2002.

\bibitem{Larson1995}
R.~G. Larson.
\newblock {\em The Structure and Rheology of Complex Fluids}.
\newblock Oxford University Press, New York, 1995.

\bibitem{Li-Yu2011}
F.~C. Li and H.~J. Yu.
\newblock Optimal decay rate of classical solutions to the compressible
  magnetohydrodynamic equations.
\newblock {\em Proc. Roy. Soc. Edinburgh Sect. A}, 141(1):109--126, 2011.

\bibitem{Majda-Bertozzi2002}
A.~J. Majda and A.~L. Bertozzi.
\newblock {\em Vorticity and incompressible flow}, volume~27 of {\em Cambridge
  Texts in Applied Mathematics}.
\newblock Cambridge University Press, Cambridge, 2002.

\bibitem{Nirenberg1959}
L.~Nirenberg.
\newblock On elliptic partial differential equations.
\newblock {\em Ann. Scuola Norm. Sup. Pisa Cl. Sci. (3)}, 13:115--162, 1959.

\bibitem{Shibata2000}
Y.~Shibata.
\newblock On the rate of decay of solutions to linear viscoelastic equation.
\newblock {\em Math. Methods Appl. Sci.}, 23(3):203--226, 2000.

\bibitem{Sun-Guo-Wang2022}
R.~Sun, Y.~T. Guo, and W.~W. Wang.
\newblock Temporal decay for the highest-order derivatives of solutions of the
  compressible {H}all-magnetohydrodynamic equations.
\newblock {\em Bound. Value Probl.}, pages Paper No. 76, 26, 2022.

\bibitem{Sun-Chen2024}
T.~T. Sun and F.~Chen.
\newblock Decay rates of the highest order spatial derivatives for solutions of
  compressible {H}all {MHD} system with or without {C}oulomb force.
\newblock {\em J. Math. Anal. Appl.}, 533(1):Paper No. 128021, 19, 2024.

\bibitem{Wang-Wang2015}
Y.~Z. Wang and K.~Y. Wang.
\newblock Long time behavior of solutions to the compressible {MHD} system in
  multi-dimensions.
\newblock {\em J. Math. Anal. Appl.}, 429(2):1033--1058, 2015.

\bibitem{Wardle2004}
M.~Wardle.
\newblock Star formation and the {Hall} effect.
\newblock {\em Astrophys. Space Sci.}, 292(1--4):317--323, 2004.

\bibitem{Zhou2015}
F.~Zhou.
\newblock Pointwise estimate of solutions to the three-dimensional compressible
  magnetohydrodynamic equations.
\newblock {\em Wuhan Univ. J. Nat. Sci.}, 20(3):185--192, 2015.

\end{thebibliography}

\end{document}